\documentclass[letterpaper]{article} \PassOptionsToPackage{table}{xcolor}
\usepackage[preprint]{aaai2027}  \usepackage[hyphens]{url}  \usepackage{graphicx} \usepackage{multirow}
\usepackage{amsmath,amsthm,amssymb,amsfonts}
\usepackage{mathtools}
   \usepackage{natbib}  \usepackage{caption}   \usepackage{algorithm}
\usepackage{algorithmic}

\usepackage{newfloat}
\usepackage{listings}
\DeclareCaptionStyle{ruled}{labelfont=normalfont,labelsep=colon,strut=off} 
\floatstyle{ruled}
\newfloat{listing}{tb}{lst}{}
\floatname{listing}{Listing}

\usepackage{booktabs}

\newcommand{\R}{\mathbb{R}}

\newcommand{\st}{\mathrm{s.t.}}
\newcommand{\Acal}{\mathcal{A}}
\newcommand{\Jcal}{\mathcal{J}}

\newcommand{\Tcal}{\mathcal{T}}

\newcommand{\Mcal}{\mathcal{M}}

\newcommand{\Xcal}{\mathcal{X}}

\newcommand{\Ocal}{\mathcal{O}}

\newtheorem{theorem}{\bf Theorem}
\newtheorem{assumption}{\bf Assumption}
\newtheorem{definition}{\bf Definition}
\newtheorem{proposition}{\bf Proposition}

\newcolumntype{C}[1]{>{\centering\arraybackslash}m{#1}}
\newcolumntype{L}[1]{>{\raggedright\arraybackslash}m{#1}}
\title{Local Correction Mitigates Neural Constructive Suboptimality in Flexible Job-Shop Scheduling}
\author{
    Haijun Zou\textsuperscript{\rm 1,2}\equalcontrib, Ruisong Zhou\textsuperscript{\rm 3}\equalcontrib, Zaiwen Wen\textsuperscript{\rm 4}\corresponding
}
\affiliations{
    \textsuperscript{\rm 1}Academy
of Mathematics and Systems Science, Chinese Academy of Sciences \\
    \textsuperscript{\rm 2}University of Chinese Academy of Sciences \\
        \textsuperscript{\rm 3}School of Mathematical Sciences, Peking University\\
        \textsuperscript{\rm 4}Beijing International Center for Mathematical Research, Peking University\\

zouhaijun24@mails.ucas.ac.cn, ruisongzhou@stu.pku.edu.cn, wenzw@pku.edu.cn
}

\newcommand{\KL}{\operatorname{KL}}
\newcommand{\ind}{\mathbb{I}}
\DeclareMathOperator{\logit}{logit}
\newtheorem{lemma}{\bf Lemma}[section]
\newtheorem{corollary}{\bf Corollary}[section]
\newtheorem{remark}{\bf Remark}[section]

\copyrightyear{2027}

\begin{document}

\maketitle

\begin{abstract}
Neural constructive methods have shown considerable promise for solving the flexible job-shop scheduling problem, yet they still frequently produce suboptimal schedules, and the origins of such constructive suboptimality remain underexplored. By analyzing the construction process through a potential function, we find that a trained model preserves future optimal reachability at most steps, whereas only a small number require correction. Motivated by this observation, we propose LoCo, a local correction framework that draws global solution-quality information from potential values to provide local guidance for training and generation, thereby mitigating constructive suboptimality in existing neural schedulers. By formulating a local correction training objective induced by potential values, LoCo fine-tunes the trained model with process-level supervision signals to rectify its own suboptimal decisions. During generation, LoCo additionally couples a verifier with a complementary refiner for selective correction of decisions proposed by the fine-tuned model that may impair solution quality. Experiments show that LoCo consistently improves different state-of-the-art neural constructive backbones across various evaluation scenarios.

\end{abstract}

\section{Introduction}
The flexible job-shop scheduling problem (FJSP) is a typical combinatorial optimization problem that frequently arises in smart manufacturing~\cite{Brucker1990,alma9954157308776,tamssaouet2022multiobjective}, intelligent transportation~\cite{satunin2014multi} and healthcare operations~\cite{burdett2018integrated}. Its NP-hardness poses significant computational complexity challenges for exact methods, including mixed-integer programming~\cite{berrada1986branch} and constraint programming~\cite{meng2020mixed}. Metaheuristics offer a practical alternative by producing high-quality solutions more rapidly. Nevertheless, they often remain computationally intensive and difficult to implement~\cite{rooyani2019efficient}. Priority dispatch rules (PDRs) enable real-time scheduling but they usually fall short in solution quality~\cite{haupt1989survey}.

Recent advances in machine learning have demonstrated impressive capabilities for tackling scheduling problems~\cite{ZhangL2D,iklassov2023study,zhang2024L2S,li2025LRHO,wang2026MIStar,choi2026towards,zhou2026learning}. As one prevalent paradigm among them, neural constructive methods employ a parameterized policy to assign an operation to a machine at each decision step, progressively extending partial schedules to complete ones~\cite{lei2022MPGN,zhao2025DOAGNN}. These methods provide an appealing balance between solution quality and computational efficiency. HGNN~\cite{song2022flexible} represents an early influential work within this paradigm, where a heterogeneous graph neural network is designed to capture the disjunctive graph information of the scheduling state. Subsequent methods such as DANIEL~\cite{wang2023flexible} and ReSched~\cite{xiao2026resched} further improve the model architecture for better state representation, leading to superior performance.

Despite these advances, constructive methods often generate suboptimal schedules and how such constructive suboptimality arises remains insufficiently understood. To address this gap, we analyze the construction process by introducing a potential function for partial schedules, defined as the optimal objective value attainable among all their feasible complete extensions. 
An increase in this value after a local decision indicates that the decision has degraded the best reachable extension and introduced suboptimality into the construction process. Our empirical analysis reveals that a trained  model preserves the potential value at most steps, while causing pronounced increases at only few steps. This observation motivates a philosophy for improving constructive schedulers: preserve the learned constructive prior at reliable steps and correct only the few decisions that impair future optimal reachability. Realizing this philosophy calls for local correction in both training and generation, with process-level signals refining the learned decision rule and selective intervention addressing the remaining suboptimal decisions during construction.

However, existing training paradigms do not directly provide such local correction signals. Reinforcement learning (RL) with terminal rewards optimizes the policy according to the objective value of the complete schedule, which makes the feedback long range and difficult to attribute precisely to individual construction decisions~\cite{de2026literature}. Reward shaping alleviates the sparse feedback issue by manually designing step-wise rewards, but these rewards typically depend on heuristic evaluations and may introduce extra biased local signals~\cite{xu2025learn}. Another class of methods, including behavior cloning~\cite{echeverria2025leveraging} and self-labeling~\cite{pirnay2024selfimprovement,corsini2024selflabeling}, provides step-wise labels from reference trajectories obtained either from external solvers or from model-generated solutions. These labels are useful for imitation, yet they usually describe only one reference path and cannot fully capture the coexistence of multiple equally optimal choices at the same construction state. As a result, they may introduce asymmetry into the supervision and pose additional challenges for learning.

Regarding decision correction mechanisms during generation, there have been some explorations in the broader field of neural combinatorial optimization. Sun et al.~(\citeyear{sun2024learning}) introduce a regret mechanism that enables a constructive solver to retract a previous decision and produce a new one using the same model. More recently,~\citet{li2026lmask} propose a lazy masking mechanism that adjusts feasibility masks with backtracking to handle complex constraints. Other works perform tree search to evaluate candidate decisions proposed by the neural network, thereby rectifying possibly incorrect decisions during construction~\cite{fu2021generalize,choo2022simulationguided,pan2026beyond}. Taken together, these studies show that corrective mechanisms can improve neural construction, but they leave unresolved how to determine whether the decisions actually compromise future solution quality.

Motivated by these insights, we propose LoCo, a local correction framework that systematically mitigates constructive suboptimality in existing neural schedulers from both the training and generation aspects. The core idea is to use the global optimality information contained in potential gaps as local guidance for schedule construction. Notably, our framework is model-agnostic and can be seamlessly integrated into  existing neural constructive schedulers. Our contributions are summarized as follows.

1) We provide a potential-based process analysis of neural schedule construction in FJSP, offering a fine-grained characterization of where final suboptimality emerges during construction.

2) We propose a training paradigm that uses process-level supervision from potential gaps to fine-tune a trained constructive scheduler for self-correction. By converting potential gaps into a target distribution over feasible actions, this supervision compares actions by their effect on future optimality reachability. 

3) We design a guarded generation mechanism that couples verification with complementary refinement to correct suboptimal decisions that remain after training. The verifier identifies proposals that may compromise future solution quality, while the refiner provides complementary decisions when such proposals are rejected. 

4) We validate LoCo across in-distribution, cross-scale, and structurally diverse benchmark evaluations, showing consistent improvements when applied to different neural constructive backbones.

\section{Background}
\subsection{Flexible Job Shop Scheduling Problem}
In the FJSP, a set $\Jcal$ of jobs has to be processed on a set $\Mcal$ of machines in the shop. Each job $j\in\Jcal$ consists of an ordered sequence of operations $(O_{1j},\dots,O_{n_j,j})$, where $O_{i+1,j}$ can only start after its predecessor $O_{ij}$ is completed. Let $\Ocal$ denote the set of all operations. Each operation $O_{ij}\in\Ocal$ has a subset $\Mcal_{ij}\subset\Mcal$ of machines that can process it. The processing time is machine-dependent and we denote by $p_{ijk}$ the processing time of operation $O_{ij}$  when processed on machine $M_k$.  Each machine can only process one operation at the same time. 

A solution to the FJSP is a schedule that specifies the machine assignment and the start time for every operation. Formally, we represent a schedule as a product map $x=(\mu,\nu)$ where $\mu:\Ocal\to\Mcal$ indicates the machine assignment and $\nu:\Ocal\to\R_{\geq0}$ gives the start time. For a subset $\mathcal{U}\subset \Ocal$ of operations, a partial schedule is written as $x_{\mathcal{U}}$. As mentioned earlier, a feasible schedule must satisfy operation-machine compatibility, job precedence, and machine disjunction. We denote by $\Xcal$ the set of all feasible schedules. The objective is to minimize the makespan, defined as the latest completion time. The FJSP can therefore be formulated as
\begin{equation}\label{eq:FJSP}
    \min_{x=(\mu,\nu)\in\Xcal}\;f(x):=\max_{O_{ij}\in\Ocal}\{\nu(O_{ij})+p_{ij,\mu(O_{ij})}\}. 
\end{equation}
\subsection{Neural Constructive Scheduling}
Starting from an empty partial schedule, constructive scheduling methods build a complete schedule through a sequence of local decisions. At each step, an available operation is assigned to a compatible machine, progressively extending the partial schedule until all operations have been scheduled. This sequential construction can be formulated as a Markov decision process (MDP).  A state $s$ represents the instance information and the current construction status, which primarily consists of the partial schedule generated so far and may include information derived from it. A feasible action $a\in\mathcal{A}(s)$ corresponds to a compatible operation-machine pair whose selection yields a feasible extension of the current partial schedule. A deterministic transition function $\mathcal{T}$ maps each state-action pair $(s,a)$ to the successor state $\mathcal{T}(s,a)$ by appending the selected operation to its assigned machine, with its start time set to the earliest time allowed by job precedence and machine availability.

Neural constructive schedulers parameterize the decision rule in the MDP by a policy $\pi_{\theta}$, which maps each state $s$ to a probability distribution $\pi_{\theta}(\cdot\mid s)$ supported on $\mathcal{A}(s)$.  RL methods train this policy by defining a reward signal and optimizing the expected return. A sparse reward is usually assigned only after a complete schedule has been constructed, for example as the negative makespan. Alternatively, reward shaping can provide denser feedback by measuring the improvement of a heuristic estimate, such as a lower bound of the final makespan, after each decision. The policy is then trained by standard policy-gradient algorithms~\cite{sutton2018reinforcement,schulman2017proximal}. 

\begin{figure*}[!t]
    \centering
    \includegraphics[width=\textwidth]{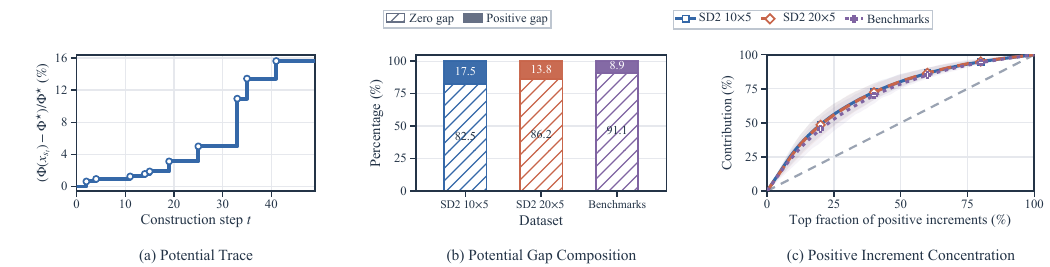}
    \caption{Potential-based statistics of neural schedule construction on different FJSP datasets. Full dataset specifications are provided in Section 5.1. (a) Relative potential suboptimality $(\Phi(x_{s_t})-\Phi^\star)/\Phi^\star$ along a representative construction trajectory. (b) Percentages of selected decisions with zero and positive potential gaps. (c) Cumulative contribution of positive potential increments after sorting them in descending order within each instance; the solid line denotes the across-instance mean, the shaded region marks the interquartile range, and the dashed diagonal line represents equal positive increments.}
    \label{fig:prestudy-summary}
\end{figure*}
\section{Process Probing of Solution Suboptimality}\label{sec:process-probing}
In this section, we investigate how suboptimality emerges during schedule construction. To this end, we introduce a potential function for partial schedules and use it to identify the decision-level origins of the final optimality gap.
\subsection{Potential Function}
To analyze suboptimality at the process level, we
define the potential function for partial schedules as:
\begin{equation*}
    \Phi(x_{\mathcal{U}})=\min\{f(x): x\in\mathcal{X}, x_{\mathcal{U}}\preceq x\},
    \label{eq:restricted_optimal_value}
\end{equation*}
where $x_{\mathcal U}\preceq x$ means that $x|_{\mathcal U}=x_{\mathcal U}$ and $\nu(O)\leq\nu(O')$ for all $O\in\mathcal U$ and $O'\in\mathcal O\setminus\mathcal U$ with $\mu(O)=\mu(O')$.
That is, $\Phi(x_{\mathcal{U}})$ is the best objective value among all feasible complete schedules that extend the prescribed partial schedule $x_{\mathcal{U}}$ without insertion into existing machine schedules. In particular, $\Phi^\star:=\Phi(x_{\emptyset})$ is the global optimal value.

The potential function allows us to formalize whether a  decision is correct at a given construction state. Given a state $s$, with a little abuse of notation, let  $x_s$ denote the partial schedule carried by $s$. For an action $a\in\mathcal{A}(s)$, define its potential gap as 
\begin{equation*}
    \Delta(s,a)
    :=
    \frac{\Phi(x_{\Tcal(s,a)})-\min_{b\in\mathcal{A}(s)}\Phi(x_{\Tcal(s,b)})}{\min_{b\in\mathcal{A}(s)}\Phi(x_{\Tcal(s,b)})}.
    \label{eq:local_regret}
\end{equation*}
Hence $\Delta(s,a)\ge 0$, and we identify actions with zero potential gaps as local optimal actions at state $s$, which constitute the optimal action set    $\mathcal{A}^{\star}(s):=\{a\in\mathcal{A}(s):\Delta(s,a)=0\}$.

The potential function further enables a telescoping decomposition of the absolute optimality gap of a constructed schedule along its construction rollout. Let $x$ be a complete schedule constructed by a rollout $\omega=(s_0,a_0,\dots,s_T)$, where $s_0$ carries the empty schedule and $x=x_{s_T}$. Then
\begin{equation}\label{eq:gap-decomposition}
f(x)-\Phi^\star
=
\Phi(x_{s_T})-\Phi(x_{s_0})
=
\sum_{t=0}^{T-1} J_t,
\end{equation}
where $J_t:=\Phi(x_{s_{t+1}})-\Phi(x_{s_t})$ is the potential increment at step $t$. Consequently, if every selected action yields a zero potential increment, then $x$ is globally optimal.

\subsection{Empirical Analysis of Potential Increments}
The decomposition in~\eqref{eq:gap-decomposition} localizes the contribution of each construction decision to the final optimality gap. On this basis, we analyze the construction processes of a trained scheduler from three perspectives: the evolution of relative potential suboptimality along a  trajectory, the empirical distribution of potential gaps for selected actions, and the concentration of positive potential increments. The experimental settings are detailed in Appendix B.3.  As illustrated in Figure~\ref{fig:prestudy-summary}(a), only a small fraction of construction steps exhibit positive potential increments. The statistical results in Figure~\ref{fig:prestudy-summary}(b)  support this observation, showing that more than $80\%$ local decisions made by the model preserve the potential. Figure~\ref{fig:prestudy-summary}(c) further shows that positive potential increments are  concentrated, with the largest 50\% accounting for approximately 80\% of the total potential increases. 

Taken together, these results indicate that the trained scheduler preserves the best attainable objective value at most steps, with potential increases arising from only a small number of decisions. This observed pattern points to a local correction view of neural schedule construction. Under this view, the trained policy already provides a useful constructive prior at most rollout states, making it a natural basis for correction. The key is therefore to correct the few decisions that may lead to avoidable increases in the potential value. 

\section{Local Correction Framework}

Building on the preceding process-level analysis, we propose LoCo, a local correction framework centered around a reference policy. LoCo realizes local correction through process supervision derived from the global solution-quality information contained in potential values.
It first constructs a supervision dataset with potential gaps as labels, and then applies this supervision during both training and generation. During training, potential-induced process supervision (PIPS) guides the reference policy toward actions with smaller gaps while preserving reliable decisions. During generation, guarded generation with complementary refinement (GGCR) evaluates each proposed action using a verifier and invokes a complementary refiner when the proposal is likely to incur avoidable potential increases. 

\subsection{Potential-Gap Process Supervision Dataset}
\label{subsec:process-supervision-dataset}
To support local correction during both training and generation, we construct a process-level supervision dataset $\mathcal{D}_{\mathrm{proc}}=\{(s,\{\Delta(s,a):a\in\mathcal{A}(s)\}):s\in\mathcal{S}\}$. Each state \(s\in\mathcal{S}\) is labeled with the potential gaps of its feasible actions, quantifying their future optimal reachability. In this way, $\mathcal{D}_{\mathrm{proc}}$ makes global solution-quality information directly available for local correction, offering more comprehensive supervision than standard imitation datasets, which typically label only the action taken at each state.

To collect the scheduling states, we first generate a set of problem instances and roll out the base policy $\pi_{\mathrm{ref}}$ to obtain a trajectory for each problem instance. The states along each trajectory are then labeled using an exact solver, which computes the potential gaps for feasible actions. However, labeling every state may exceed a practical computational budget. To address this, we adopt a tail-labeling strategy: given a time budget, we traverse each trajectory backward from the terminal state and compute the potential gaps of feasible actions at each visited state until the budget is exhausted. This strategy exploits the fact that the restricted subproblems associated with later states in the trajectory are smaller and typically easier to solve, keeping labeling costs manageable (see Appendix B.3 for detailed statistics). 

\subsection{Training-Level Correction with PIPS}
\label{subsec:pips}

For training-level local correction, we propose PIPS, a process supervision method that fine-tunes the reference policy $\pi_{\mathrm{ref}}$ into a corrected policy $\pi_\theta$ using the potential gaps in $\mathcal D_{\mathrm{proc}}$. When formulating the training problem for local correction, the objective should remain consistent with the original optimization problem~\eqref{eq:FJSP}. By the decomposition in Eq.~\eqref{eq:gap-decomposition}, this consistency amounts to requiring the corrected policy to preserve the potential value at each state $s$. Motivated by this requirement, we consider the following soft target distribution induced by potential gaps:  
\begin{equation*}
   \rho_\tau(a\mid s)
=
\frac{
\exp(-\Delta(s,a)/\tau)
}{
\sum_{b\in\mathcal A(s)}
\exp(-\Delta(s,b)/\tau)
},
\qquad
a\in\mathcal A(s), 
\end{equation*}
where $\tau>0$ controls the concentration of the target. This target favors actions with smaller potential gaps while retaining comparable alternatives, thereby providing graded supervision beyond one-hot action labels. 

 When aligning the policy with this soft target, we distinguish two types of states in $\mathcal{S}$ to account for differences in the local reliability of $\pi_{\mathrm{ref}}$. Let $\mathcal S^+$ denote states where the action chosen by $\pi_{\mathrm{ref}}$ is already locally optimal, and let $\mathcal S^-$ denote states where alternatives with lower gaps exist.  As observed in Section~\ref{sec:process-probing}, states in $\mathcal{S}^-$ are far fewer than those in $\mathcal{S}^+$, yet they are precisely the states at which the behavior of $\pi_{\mathrm{ref}}$ requires local correction. To prevent these states from being overwhelmed during alignment, we downweight the states in $\mathcal{S}^+$ and define the following gap alignment loss:
$$
\mathcal L_{\mathrm{gap}}(\theta):=
\frac{1}{Z_w}
\sum_{s\in\mathcal S}
w(s)
D_{\mathrm{KL}}
\left(
\rho_\tau(\cdot\mid s)
\;\Vert\;
\pi_\theta(\cdot\mid s)
\right),
$$
where
$
w(s)
= \alpha_+\cdot\mathbb{I}\{s\in\mathcal{S}^+\} + \mathbb{I}\{s\in\mathcal{S}^-\}$ and $Z_w=\sum_{s\in\mathcal S}w(s)$.
The coefficient $\alpha_+\in[0,1]$ controls the degree to which states in $\mathcal{S}^+$
 are downweighted. To preserve the reliable constructive prior, we additionally introduce an anchor term that keeps $\pi_{\theta}$ close to $\pi_{\mathrm{ref}}$ on $s\in\mathcal{S}^+$:
$$
\mathcal L_{\mathrm{anc}}(\theta):=
\frac{1}{|\mathcal S^+|}
\sum_{s\in\mathcal S^+}
D_{\mathrm{KL}}
\left(
\pi_{\mathrm{ref}}(\cdot\mid s)
\;\Vert\;
\pi_\theta(\cdot\mid s)
\right).
$$
The final PIPS objective is
\begin{equation}\label{eq:PIPS}
   \min_{\theta}\quad \mathcal L_{\mathrm{PIPS}}(\theta)
:=
\mathcal L_{\mathrm{gap}}(\theta)
+
\beta\mathcal L_{\mathrm{anc}}(\theta),
\end{equation}
where $\beta>0$ controls the strength of preservation.

The need for such process-level supervision can be understood from an optimization perspective. Trajectory-level policy learning has to discover local optimal actions through sampled rollouts, which can be inefficient when those actions initially receive little probability mass. The following theorem formalizes this bottleneck in a two-stage model and highlights the advantage of PIPS in this regime through a comparison of the two methods' gradient dynamics. The precise assumptions and proof are provided in Appendix D.

\begin{theorem}
\label{thm:rare-corrective-action}
Consider the two-stage model in Appendix~D, and suppose that the
conditions stated there hold. Let $q_0$ denote the initial conditional probability
of selecting the local optimal action, and let $\bar q$ be any target
level in the range specified there.
Define $T_{\mathrm{PG}}(\bar q)$ and $T_{\mathrm{PIPS}}(\bar q)$ as
the first times at which the local optimal
action probability reaches $\bar q$ under the
continuous-time exact gradient dynamics of policy gradient and PIPS, respectively. For sufficiently small
$q_0$,
\begin{equation*}
  T_{\mathrm{PG}}(\bar q)
  \ge
  \exp\!\left(
    \Omega\!\left(\frac{1}{q_0}\right)
  \right),
  \qquad
  T_{\mathrm{PIPS}}(\bar q)
  =
  \Theta\!\left(
    \log\frac{1}{q_0}
  \right).
\end{equation*}
The same conclusions hold for the number of discrete-time exact
gradient updates required in each case.
\end{theorem}
Thus, when the local optimal action is initially rare, policy gradient
may require time exponential in $1/q_0$, whereas PIPS requires only
logarithmic time.
\begin{table*}[!ht]
\centering
\begingroup
\fontsize{9}{10}\selectfont
\setlength{\tabcolsep}{1.42pt}
\renewcommand{\arraystretch}{0.95}
\begin{tabular}{cl*{6}{cc}}
\toprule
\multirow{3}{*}{Mode}
& \multirow{3}{*}{Method}
& \multicolumn{6}{c}{SD1}
& \multicolumn{6}{c}{SD2} \\
\cmidrule(lr){3-8}\cmidrule(lr){9-14}
&
& \multicolumn{2}{c}{$10\times 5$}
& \multicolumn{2}{c}{$20\times 5$}
& \multicolumn{2}{c}{$15\times 10$}
& \multicolumn{2}{c}{$10\times 5$}
& \multicolumn{2}{c}{$20\times 5$}
& \multicolumn{2}{c}{$15\times 10$} \\
\cmidrule(lr){3-4}
\cmidrule(lr){5-6}
\cmidrule(lr){7-8}
\cmidrule(lr){9-10}
\cmidrule(lr){11-12}
\cmidrule(lr){13-14}
&
& Gap & Time
& Gap & Time
& Gap & Time
& Gap & Time
& Gap & Time
& Gap & Time \\
\midrule

& CP-SAT
& 0.00 & 1745
& 0.02 & 1800
& 0.03 & 1696
& 0.00 & 203
& 0.03 & 1800
& 0.00 & 1450 \\

\midrule

& Top-PDR
& 17.58 & 0.04
& 11.54 & 0.07
& 19.44 & 0.13
& 70.01 & 0.03
& 71.37 & 0.08
& 121.45 & 0.13 \\

\midrule

& HGNN
& 16.03 & 0.03
& 12.29 & 0.03
& 16.36 & 0.05
& 66.96 & 0.03
& 71.20 & 0.03
& 116.44 & 0.05 \\

& BC
& 9.64 & 0.01
& 3.27 & 0.01
& 12.72 & 0.01
& 36.41 & 0.01
& 19.09 & 0.02
& 98.43 & 0.01 \\

& SLIM
& 11.76 & 0.03
& 3.63 & 0.02
& 10.76 & 0.02
& 23.68 & 0.01
& 9.23 & 0.02
& 56.38 & 0.02 \\

\cmidrule{2-14}

& DANIEL
& 10.82 & 0.02
& 4.89 & 0.03
& 11.59 & 0.02
& 25.18 & 0.03
& 11.62 & 0.02
& 56.87 & 0.03 \\

\rowcolor{black!10}[\dimexpr\tabcolsep+0.25pt\relax][\tabcolsep]
\cellcolor{white} & LoCo$_{\mathrm{D}}$
& 7.17~($\downarrow 34\%$) & 0.01
& 2.20~($\downarrow 55\%$) & 0.02
& 8.40~($\downarrow 28\%$) & 0.03
& 18.37~($\downarrow 27\%$) & 0.01
& 6.39~($\downarrow 45\%$) & 0.02
& 48.08~($\downarrow 15\%$) & 0.03 \\

\cmidrule{2-14}

& ReSched
& 11.12 & 0.03
& 5.96 & 0.05
& 6.97 & 0.10
& 16.89 & 0.02
& 10.24 & 0.02
& 17.96 & 0.03 \\

\rowcolor{black!10}[\dimexpr\tabcolsep+0.25pt\relax][\tabcolsep]
\cellcolor{white} \multirow{-7}{*}{\rotatebox[origin=c]{90}{Greedy}} & LoCo$_{\mathrm{R}}$
& 8.17~($\downarrow 27\%$) & 0.04
& 4.31~($\downarrow 28\%$) & 0.09
& 6.05~($\downarrow 13\%$) & 0.16
& 11.33~($\downarrow 33\%$) & 0.02
& 6.83~($\downarrow 33\%$) & 0.04
& 14.96~($\downarrow 17\%$) & 0.06 \\

\midrule

& HGNN
& 9.72 & 0.61
& 10.28 & 1.21
& 11.85 & 2.00
& 45.40 & 0.60
& 61.04 & 1.30
& 101.12 & 2.07 \\

& BC
& 6.57 & 0.32
& 2.59 & 0.60
& 10.38 & 0.92
& 27.87 & 0.31
& 12.36 & 0.61
& 86.30 & 0.92 \\

& SLIM
& 6.82 & 0.31
& 1.65 & 0.59
& 5.48 & 0.89
& 9.54 & 0.31
& 2.64 & 0.60
& 37.30 & 0.90 \\

\cmidrule{2-14}

& DANIEL
& 5.32 & 0.31
& 2.46 & 0.62
& 6.28 & 0.92
& 11.52 & 0.34
& 4.48 & 0.61
& 38.04 & 1.09 \\

\rowcolor{black!10}[\dimexpr\tabcolsep+0.25pt\relax][\tabcolsep]
\cellcolor{white} & LoCo$_{\mathrm{D}}$
& 3.19~($\downarrow 40\%$) & 0.10
& 0.82~($\downarrow 67\%$) & 0.22
& 4.04~($\downarrow 36\%$) & 0.39
& 8.92~($\downarrow 23\%$) & 0.10
& 2.35~($\downarrow 48\%$) & 0.22
& 35.44~($\downarrow 7\%$) & 0.39 \\

\cmidrule{2-14}

& ReSched
& 4.83 & 0.21
& 3.58 & 0.72
& 2.83 & 1.74
& 6.83 & 0.36
& 3.93 & 1.01
& 9.85 & 1.95 \\

\rowcolor{black!10}[\dimexpr\tabcolsep+0.25pt\relax][\tabcolsep]
\cellcolor{white} \multirow{-7}{*}{\rotatebox[origin=c]{90}{Sampling}} & LoCo$_{\mathrm{R}}$
& 3.77~($\downarrow 22\%$) & 0.37
& 2.35~($\downarrow 34\%$) & 0.82
& 2.31~($\downarrow 18\%$) & 1.67
& 5.26~($\downarrow 23\%$) & 0.34
& 3.09~($\downarrow 21\%$) & 0.75
& 8.95~($\downarrow 9\%$) & 1.57 \\

\bottomrule
\end{tabular}
\endgroup
\caption{In-distribution evaluation results on SD1 and SD2. Gap is reported in \%, Time in seconds, and parenthesized values denote the relative gap reduction over the corresponding backbone.}
\label{tab:in_distribution_evaluation}
\end{table*}

\subsection{Generation-Level Correction with GGCR}
\label{subsec:ggcr}
For generation-level local correction, we introduce GGCR for the policy $\pi_{\theta}$, obtained by fine-tuning $\pi_{\mathrm{ref}}$ with PIPS, to address the few proposals that may still increase the potential value during generation.  The generation procedure is summarized in Algorithm~\ref{alg:ggcr}. At each  state $s_t$, the proposal policy $\pi_{\theta}$ selects an action $a_t$, and a verifier $q_{\phi}$ evaluates whether the proposal satisfies the criterion $q_{\phi}(s_t,a_t)\geq \lambda$. A proposal that satisfies this criterion is retained, whereas one that does not is replaced by an action selected by a complementary refiner $\kappa_{\psi}$. GGCR thus achieves selective correction by replacing only proposals that fail verification.
\begin{algorithm}[t]
\caption{GGCR}
\label{alg:ggcr}
\begin{algorithmic}[1]
\STATE {\bfseries Input:} the proposal policy $\pi_\theta$, verifier $q_\phi$, refiner $\kappa_{\psi}$, threshold $\lambda$.
\STATE Initialize state $s_0$ with the empty partial schedule.
\FOR{$t=0,\ldots,T-1$}
    \STATE Choose a proposal $a_t$ according to $\pi_\theta(\cdot\mid s_t)$.
    
    \IF{$q_\phi(s_t,a_t) < \lambda$}
         \STATE Select $\tilde a_t$ from $\kappa_\psi(\cdot\mid s_t)$ and set $a_t\leftarrow\tilde a_t$.
    \ENDIF
    \STATE Update $s_{t+1}\leftarrow \mathcal T(s_t,a_t)$.
\ENDFOR
\STATE {\bfseries Output:} complete schedule carried by $s_T$.
\end{algorithmic}
\end{algorithm}

The verifier $q_{\phi}$ determines whether each proposal is sufficiently reliable to retain. Given a proposal $a$ at state $s$, $q_{\phi}(s,a)$ estimates the probability that the resulting potential increase remains within a prescribed tolerance $\varepsilon>0$.  The verifier is parameterized by a multi-layer perceptron (MLP):
$$
q_\phi(s,a)
=
\sigma\left(
\mathrm{MLP}_\phi
\left(
[\mathbf u(s,a),\mathbf v(s,a;\pi_\theta)]
\right)
\right).
$$
Here, $\sigma(\cdot)$ is the sigmoid function, $\mathbf u(s,a)$ encodes local scheduling information induced by the partial schedule and the candidate action, and $\mathbf v(s,a;\pi_\theta)$ contains confidence information from the proposal policy. More details of these features are provided in Appendix B. Training $q_{\phi}$ is formulated as a binary classification problem. To form the training dataset $\mathcal{D}_{\mathrm{ver}}$, at each state $s\in\mathcal{S}$, we select actions $a$ with relatively high probability under $\pi_{\theta}(\cdot\mid s)$ and assign labels $y=\mathbb I\{\Delta(s,a)\leq\varepsilon\}$. Training on this subset of $\mathcal{A}(s)$ focuses the verifier on
proposals that it is more likely to evaluate during generation. 
The resulting training problem is:
\begin{equation*}
    \min_{\phi}\mathcal L_{\mathrm{ver}}(\phi):=\frac{1}{|\mathcal{D}_{\mathrm{ver}}|}\sum_{(s,a,y)\in\mathcal{D}_{\mathrm{ver}}} w(y)\ell_{\mathrm{BCE}}\left(q_\phi(s,a),y\right),
\end{equation*}
where $\ell_{\mathrm{BCE}}$ is the standard binary cross entropy loss and the class weight $w(y)$ compensates for class imbalance.

When a proposal is rejected by the verifier, the refiner $\kappa_{\psi}$  is invoked to propose an alternative action for local correction. The refiner is trained to complement $\pi_{\theta}$, with greater emphasis on states where proposals from $\pi_{\theta}$
are more likely to increase the potential value. It follows the same potential-induced training formulation as~\eqref{eq:PIPS}, with greater relative weight assigned to $\mathcal{S}^-$ 
 and a smaller anchor coefficient $\beta_r$,  where $0<\beta_r<\beta$. 
These adjustments place greater emphasis on correction states and less emphasis on preserving $\pi_{\mathrm{ref}}$, thereby encouraging the refiner to complement $\pi_{\theta}$.

\begin{table*}[!ht]
\centering
\begingroup
\fontsize{9}{10}\selectfont
\setlength{\tabcolsep}{1.26pt}
\renewcommand{\arraystretch}{0.95}
\begin{tabular}{cl*{6}{cc}}
\toprule
\multirow{3}{*}{Mode}
& \multirow{3}{*}{Method}
& \multicolumn{6}{c}{SD1}
& \multicolumn{6}{c}{SD2} \\
\cmidrule(lr){3-8}\cmidrule(lr){9-14}
&
& \multicolumn{2}{c}{$20\times 10$}
& \multicolumn{2}{c}{$30\times 10$}
& \multicolumn{2}{c}{$40\times 10$}
& \multicolumn{2}{c}{$20\times 10$}
& \multicolumn{2}{c}{$30\times 10$}
& \multicolumn{2}{c}{$40\times 10$} \\
\cmidrule(lr){3-4}
\cmidrule(lr){5-6}
\cmidrule(lr){7-8}
\cmidrule(lr){9-10}
\cmidrule(lr){11-12}
\cmidrule(lr){13-14}
&
& Gap & Time
& Gap & Time
& Gap & Time
& Gap & Time
& Gap & Time
& Gap & Time \\
\midrule

& CP-SAT
& 3.27 & 1800
& 0.68 & 1772
& 0.94 & 1769
& 0.00 & 1791
& 0.54 & 1800
& 11.80 & 1800 \\

\midrule

& Top-PDR
& 13.88 & 0.16
& 14.72 & 0.25
& 14.43 & 0.39
& 124.98 & 0.18
& 124.07 & 0.28
& 128.77 & 0.39 \\

\midrule

& HGNN
& 14.29 & 0.07
& 15.40 & 0.10
& 15.27 & 0.16
& 125.69 & 0.07
& 124.57 & 0.12
& 129.20 & 0.18 \\

& BC
& 11.05 & 0.02
& 6.45 & 0.02
& 3.56 & 0.03
& 80.89 & 0.02
& 80.18 & 0.02
& 81.01 & 0.03 \\

& SLIM
& 8.34 & 0.05
& 8.18 & 0.04
& 7.05 & 0.05
& 31.34 & 0.03
& 13.23 & 0.04
& 7.79 & 0.05 \\

\cmidrule{2-14}

& DANIEL
& 6.74 & 0.03
& 5.70 & 0.05
& 4.49 & 0.07
& 35.30 & 0.03
& 15.48 & 0.04
& 9.93 & 0.07 \\

\rowcolor{black!10}[\dimexpr\tabcolsep+0.25pt\relax][\tabcolsep]
\cellcolor{white} & LoCo$_{\mathrm{D}}$
& 2.34~($\downarrow 65\%$) & 0.04
& 1.53~($\downarrow 73\%$) & 0.05
& 1.08~($\downarrow 76\%$) & 0.06
& 25.76~($\downarrow 27\%$) & 0.03
& 8.64~($\downarrow 44\%$) & 0.04
& 5.00~($\downarrow 50\%$) & 0.05 \\

\cmidrule{2-14}

& ReSched
& 4.30 & 0.10
& 4.18 & 0.22
& 3.59 & 0.30
& 17.57 & 0.04
& 9.49 & 0.10
& 6.93 & 0.21 \\

\rowcolor{black!10}[\dimexpr\tabcolsep+0.25pt\relax][\tabcolsep]
\cellcolor{white} \multirow{-7}{*}{\rotatebox[origin=c]{90}{Greedy}} & LoCo$_{\mathrm{R}}$
& 3.33~($\downarrow 23\%$) & 0.22
& 3.65~($\downarrow 13\%$) & 0.53
& 3.42~($\downarrow 5\%$) & 0.79
& 13.31~($\downarrow 24\%$) & 0.09
& 6.29~($\downarrow 34\%$) & 0.21
& 4.19~($\downarrow 40\%$) & 0.42 \\

\midrule

& HGNN
& 11.31 & 2.95
& 13.15 & 5.69
& 13.32 & 9.73
& 108.01 & 3.00
& 110.08 & 5.69
& 116.27 & 9.69 \\

& BC
& 8.46 & 1.21
& 3.13 & 1.83
& 2.21 & 2.44
& 54.28 & 1.26
& 62.89 & 1.83
& 65.17 & 2.52 \\

& SLIM
& 7.57 & 1.24
& 6.59 & 1.90
& 5.99 & 2.48
& 20.79 & 1.21
& 8.09 & 1.86
& 5.57 & 2.47 \\

\cmidrule{2-14}

& DANIEL
& 4.60 & 1.31
& 4.96 & 2.01
& 4.57 & 2.70
& 23.24 & 1.22
& 9.87 & 2.02
& 6.40 & 2.56 \\

\rowcolor{black!10}[\dimexpr\tabcolsep+0.25pt\relax][\tabcolsep]
\cellcolor{white} & LoCo$_{\mathrm{D}}$
& 0.01~($\downarrow 100\%$) & 0.63
& 0.31~($\downarrow 94\%$) & 1.23
& 0.18~($\downarrow 96\%$) & 2.00
& 16.34~($\downarrow 30\%$) & 0.61
& 3.23~($\downarrow 67\%$) & 1.21
& 0.95~($\downarrow 85\%$) & 2.01 \\

\cmidrule{2-14}

& ReSched
& 2.87 & 3.39
& 4.14 & 9.12
& 4.59 & 19.31
& 9.51 & 3.55
& 4.03 & 10.70
& 3.49 & 20.36 \\

\rowcolor{black!10}[\dimexpr\tabcolsep+0.25pt\relax][\tabcolsep]
\cellcolor{white} \multirow{-7}{*}{\rotatebox[origin=c]{90}{Sampling}} & LoCo$_{\mathrm{R}}$
& 1.44~($\downarrow 50\%$) & 2.77
& 2.38~($\downarrow 43\%$) & 5.60
& 2.21~($\downarrow 52\%$) & 10.19
& 7.41~($\downarrow 22\%$) & 2.77
& 1.30~($\downarrow 68\%$) & 5.60
& 0.19~($\downarrow 94\%$) & 10.22 \\

\bottomrule
\end{tabular}
\endgroup
\caption{Cross-scale generalization results on SD1 and SD2. Gap is reported in \%, Time in seconds, and parenthesized values denote the relative gap reduction over the corresponding backbone.}
\label{tab:cross_scale_evaluation}
\end{table*}

\begin{table*}[!ht]
\centering
\begingroup
\fontsize{9}{10}\selectfont
\setlength{\tabcolsep}{2.85pt}
\renewcommand{\arraystretch}{0.95}
\begin{tabular}{cl*{8}{cc}}
\toprule
\multirow{2}{*}{Mode} & \multirow{2}{*}{Method}
& \multicolumn{2}{c}{Brandimarte}
& \multicolumn{2}{c}{Hurink (edata)}
& \multicolumn{2}{c}{Hurink (rdata)}
& \multicolumn{2}{c}{Hurink (vdata)}
& \multicolumn{2}{c}{Behnke}
& \multicolumn{2}{c}{Chambers}
& \multicolumn{2}{c}{Kacem}
& \multicolumn{2}{c}{Paulli} \\
\cmidrule(lr){3-4}\cmidrule(lr){5-6}\cmidrule(lr){7-8}\cmidrule(lr){9-10}\cmidrule(lr){11-12}\cmidrule(lr){13-14}\cmidrule(lr){15-16}\cmidrule(lr){17-18}
& & Gap & Time & Gap & Time & Gap & Time & Gap & Time & Gap & Time & Gap & Time & Gap & Time & Gap & Time \\
\midrule
& CP-SAT & 0.90 & 364 & 0.03 & 192 & 0.23 & 651 & 0.06 & 603 & 2.65 & 1016 & 0.00 & 16 & 0.00 & 4 & 1.33 & 1602 \\
\midrule
 & HGNN & 28.13 & 0.24 & 15.79 & 0.08 & 11.61 & 0.08 & 4.36 & 0.08 & 60.46 & 0.32 & 14.01 & 0.53 & 163.31 & 0.09 & 10.15 & 0.15 \\
& DOAGNN & 32.39 & 0.72 & 15.91 & 0.79 & 12.12 & 0.79 & 4.25 & 0.79 & 62.16 & 1.14 & 16.62 & 1.17 & 179.22 & 0.16 & 10.14 & 1.53 \\
& BC & 14.01 & 0.71 & 16.47 & 0.76 & 12.18 & 0.76 & 4.79 & 0.76 & 19.81 & 1.16 & 15.24 & 1.15 & 64.94 & 0.16 & 13.53 & 1.48 \\
& SLIM & 16.57 & 0.71 & 15.58 & 0.75 & 12.27 & 0.75 & 3.07 & 0.75 & 25.56 & 1.15 & 19.23 & 1.14 & 71.43 & 0.16 & 8.42 & 1.46 \\
\cmidrule{2-18}
& DANIEL & 14.60 & 0.81 & 16.72 & 0.81 & 11.79 & 0.81 & 3.38 & 0.81 & 23.25 & 1.32 & 19.86 & 1.26 & 55.19 & 0.18 & 9.16 & 1.61 \\
\rowcolor{black!10}[\dimexpr\tabcolsep+0.25pt\relax][\tabcolsep]
\cellcolor{white} & LoCo$_{\mathrm{D}}$ & {13.71} & 0.71 & 13.57 & 0.76 & {11.57} & 0.79 & {2.77} & 0.76 & 18.84 & 1.21 & 13.75 & 1.14 & 46.10 & 0.16 & 8.39 & 1.48 \\
\cmidrule{2-18}
& ReSched & 10.16 & 0.84 & 15.99 & 0.55 & 11.10 & 0.67 & 3.48 & 0.65 & 22.00 & 1.33 & 16.63 & 0.81 & 58.44 & 0.15 & 9.78 & 1.60 \\
\rowcolor{black!10}[\dimexpr\tabcolsep+0.25pt\relax][\tabcolsep]
\cellcolor{white} \multirow{-8}{*}{\rotatebox[origin=c]{90}{Greedy}} & LoCo$_{\mathrm{R}}$ & 8.35 & 1.62 & 14.39 & 0.50 & 9.11 & 0.59 & 2.63 & 0.47 & 19.42 & 1.03 & 15.98 & 1.57 & 54.87 & 0.48 & 9.62 & 0.67 \\
\midrule
 & HGNN & 19.22 & 2.11 & 8.42 & 2.58 & 6.57 & 2.36 & 1.35 & 2.53 & 46.91 & 5.90 & 9.08 & 3.58 & 120.13 & 0.46 & 6.99 & 5.80 \\
& DOAGNN & 18.90 & 5.70 & 8.61 & 6.14 & 6.25 & 6.10 & 1.25 & 6.03 & 47.16 & 12.57 & 11.18 & 9.41 & 114.29 & 1.21 & 6.77 & 11.99 \\
& BC & 9.38 & 0.87 & 8.99 & 0.92 & 7.60 & 0.92 & 1.49 & 0.93 & 16.81 & 1.76 & 11.11 & 1.38 & 33.44 & 0.20 & 9.33 & 1.80 \\
& SLIM & 11.69 & 0.87 & 9.04 & 0.92 & 5.56 & 0.92 & 0.85 & 0.92 & 18.32 & 1.75 & 11.54 & 1.38 & 55.19 & 0.20 & 6.37 & 1.80 \\
\cmidrule{2-18}
& DANIEL & 8.51 & 0.88 & 9.14 & 1.14 & 5.67 & 1.10 & 0.77 & 1.08 & 18.39 & 1.86 & 11.52 & 1.55 & 27.60 & 0.23 & 6.35 & 1.90 \\
\rowcolor{black!10}[\dimexpr\tabcolsep+0.25pt\relax][\tabcolsep]
\cellcolor{white} & LoCo$_{\mathrm{D}}$ & {6.59} & 0.86 & 7.66 & 0.93 & {5.02} & 0.91 & 0.69 & 0.90 & 12.44 & 1.81 & 8.99 & 1.34 & 10.39 & 0.22 & 5.49 & 1.81 \\
\cmidrule{2-18}
& ReSched & 6.31 & 2.68 & 8.89 & 2.58 & 5.61 & 2.60 & 1.11 & 2.56 & 24.35 & 13.90 & 11.12 & 4.86 & 49.03 & 0.45 & 7.09 & 8.74 \\
\rowcolor{black!10}[\dimexpr\tabcolsep+0.25pt\relax][\tabcolsep]
\cellcolor{white} \multirow{-8}{*}{\rotatebox[origin=c]{90}{Sampling}} & LoCo$_{\mathrm{R}}$ & 5.54 & 2.97 & {8.02} & 2.05 & 4.75 & 2.06 & 0.77 & 2.10 & 15.29 & 10.06 & 10.16 & 4.26 & 30.84 & 0.64 & 6.40 & 5.91 \\
\bottomrule
\end{tabular}
\endgroup
\caption{Evaluation on standard FJSP benchmark instances. Gap is reported in \% and Time is reported in seconds.}
\label{tab:benchmark_results}
\end{table*}
\section{Experiments}
\begin{figure*}[!t]
    \centering
    \includegraphics[width=\textwidth]{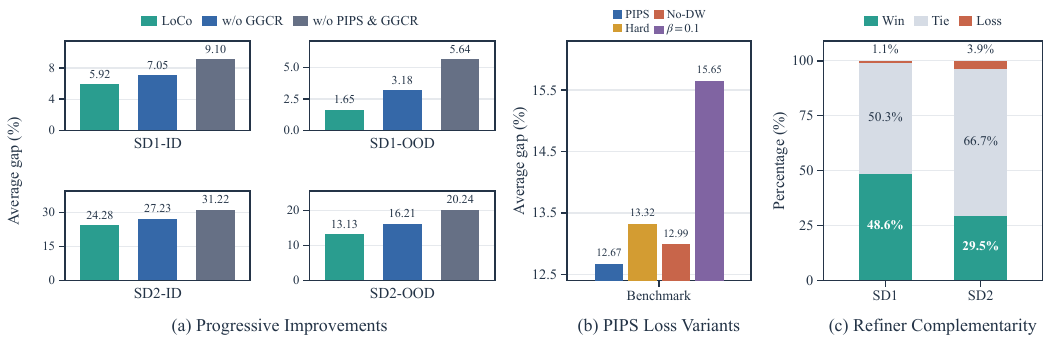}
    \caption{Ablation results for DANIEL under greedy decoding. (a) Effect of sequentially removing GGCR and PIPS on in-distribution (ID) and out-of-distribution (OOD) instances. (b) Results for different PIPS formulations on benchmark instances. \texttt{Hard} replaces $\rho_{\tau}$ with a uniform distribution over $\mathcal{A}^{\star}(s)$; \texttt{No-DW} assigns equal weights to all labeled states. (c) Win, tie, and loss percentages of the complementary refiner at states where the proposal is not locally optimal, as determined by CP-SAT.}
    \label{fig:ablation-summary}
\end{figure*}
\subsection{Experimental Setup}
All experiments are conducted on a workstation with NVIDIA GeForce RTX 4090 GPUs (24 GB) and Intel Xeon Platinum 8458P CPUs (512 GB). The evaluation covers both synthetic instances and standard benchmark instances. For synthetic instances, we use SD1 and SD2, two widely adopted dataset families with six problem sizes and 100 instances per size. SD1 allows jobs to have different numbers of operations, whereas SD2 sets the number of operations per job equal to the number of machines and allows larger variations in processing times. For benchmark instances, we consider not only the commonly used instance sets introduced by~\citet{brandimarte1993routing} and Hurink et al.~(\citeyear{hurink1994tabu}), but also those introduced by~\citet{behnke},~\citet{chambers}, Kacem et al.~(\citeyear{KACEM2002245}), and~\citet{dauzereperes1994solving}, yielding diverse evaluation scenarios.   

We compare LoCo with three groups of baselines. (i) A strong constraint programming solver, CP-SAT~\cite{da2019industrial} from OR-Tools. (ii) Classical priority dispatching rules (PDRs), including FIFO, SPT, MORNR, and MWKR. For each dataset, we report the best result among these four rules as Top-PDR.  (iii) Neural constructive methods, including HGNN~\cite{song2022flexible}, DOAGNN~\citep{zhao2025DOAGNN}, DANIEL~\citep{wang2023flexible} and ReSched~\citep{xiao2026resched}. We apply LoCo to the two state-of-the-art methods, DANIEL and ReSched, to assess its effectiveness across different backbones, termed as LoCo$_{\mathrm{D}}$ and LoCo$_{\mathrm{R}}$, respectively. We further compare two alternative training paradigms on the DANIEL architecture, BC~\cite{echeverria2025leveraging} and SLIM~\cite{corsini2024selflabeling}. To control for additional computational costs, both baselines are given budgets comparable to that of LoCo\(_{\mathrm{D}}\), accounting for both supervision generation and model training. Neural methods are evaluated under both greedy and sampling modes, with 100 solutions sampled per instance in the latter. We report the average runtime and the relative gap to the best known solution, with the reference makespan taken as the best result across all methods for synthetic instances and the benchmark value otherwise. Further details about the datasets and implementation are available in Appendix B. 

\subsection{Main Benchmark Results}

The in-distribution results are presented in Table~\ref{tab:in_distribution_evaluation}.  Overall, neural constructive methods achieve a favorable trade-off between solution quality and computational efficiency. They can, within seconds, generate solutions that are substantially better than those obtained by PDRs and competitive on several datasets with the reference solutions obtained by CP-SAT under a time limit of 1800 seconds. Our method further narrows the gaps of state-of-the-art neural constructive methods, yielding median relative gap reductions of 35\% over DANIEL and 23\% over ReSched. Notably, on SD1 20x5, LoCo$_{\mathrm{D}}$ reduces the DANIEL gap by more than half.  Moreover, for every in-distribution dataset, at least one LoCo variant yields the strongest performance among neural constructive methods, outperforming HGNN, BC, and SLIM.

The improvement becomes more pronounced under cross-scale generalization in Table~\ref{tab:cross_scale_evaluation}, with median relative gap reductions of 70\% over DANIEL and 37\% over ReSched. Importantly, LoCo can deliver substantial gains even when the base model is already highly competitive. For example, on SD2 40 × 10 under sampling mode, ReSched achieves a gap of 3.49\%, which LoCo$_{\mathrm{R}}$ further reduces to 0.19\%. The benefit also persists across the structurally diverse benchmark families in Table~\ref{tab:benchmark_results}. This effect is especially clear on Behnke and Chambers, where DANIEL underperforms competing neural constructive methods before correction but outperforms all of them after LoCo is applied, with relative gap reductions of 19\% and 31\%, respectively, in greedy mode.  Together, these results demonstrate that LoCo generalizes across both problem scales and  distributions. 

\subsection{Ablation Study}
We conduct ablation studies to assess the contributions of PIPS and GGCR. The results in Figure~\ref{fig:ablation-summary}(a) show that PIPS consistently reduces the gap, with GGCR providing further improvements.  Different variants of PIPS training loss are compared in Figure~\ref{fig:ablation-summary}(b). It can be observed that replacing the soft potential target with a hard target or omitting the downweighting of reliable states $s\in\mathcal{S}^+$ in $\mathcal{L}_{\mathrm{gap}}$ leads to modest degradation. A small anchor coefficient $\beta$ causes a substantially larger performance drop during PIPS fine-tuning. Despite this degradation, such a coefficient is used to train the refiner because it places greater emphasis on alignment with the soft target and promotes complementarity with the proposal policy. This complementarity is validated in Figure~\ref{fig:ablation-summary}(c), where the refiner matches or improves upon the proposal policy in 98.9\% of SD1 cases and 96.1\% of SD2 cases when the latter is incorrect.

Beyond the ablations above, further experimental analyses are presented in Appendix C. In Appendix C.1, we assess sensitivity to the target sharpness parameter $\tau$ and the anchor coefficient $\beta$. In Appendix C.2, we show that simply extending the training time of the original RL method does not recover the improvement achieved by PIPS within the considered training budgets. In Appendix C.3, we investigate strategies for reducing labeling costs of the process supervision dataset. In Appendix C.4, we analyze the impact of tail-labeling bias on early-stage correction and that of distribution shift after PIPS on the effectiveness of  GGCR.

\section{Conclusion}
In this paper, we propose LoCo, a local correction framework for mitigating constructive suboptimality in neural methods for the FJSP. The framework is motivated by the observation that only a few decisions made by a trained policy impair future optimal reachability, and its realization relies on global solution-quality information contained in potential values as process-level supervision for training and generation. LoCo fine-tunes the trained policy with a local correction objective to rectify its own suboptimal decisions, and then employs a verifier with a complementary refiner to perform selective correction during construction. Experiments on synthetic and standard FJSP benchmarks show that LoCo consistently improves existing neural constructive methods. 
\section*{Acknowledgments}
The computational resources were supported by the Center for Intelligent Computing and Song-Shan Lake HPC Center (SSL-HPC) in Great Bay University, Dongguan, China. This work was supported in part by  National Key Research and Development Program of China under the grant number 2024YFA1012900, and the National Natural Science Foundation of China under the grant numbers 12331010 and 12288101. We also thank the anonymous reviewers for their valuable feedback.

\bibliography{ref}

@inproceedings{ZhangL2D,
 author = {Zhang, Cong and Song, Wen and Cao, Zhiguang and Zhang, Jie and Tan, Puay Siew and Chi, Xu},
 booktitle = {Advances in Neural Information Processing Systems},
 pages = {1621--1632},
 publisher = {Curran Associates, Inc.},
 title = {Learning to Dispatch for Job Shop Scheduling via Deep Reinforcement Learning},
 volume = {33},
 year = {2020}
}

@inproceedings{iklassov2023study,
  title={On the Study of Curriculum Learning for Inferring Dispatching Policies on the Job Shop Scheduling.},
  author={Iklassov, Zangir and Medvedev, Dmitrii and De Retana, Ruben Solozabal Ochoa and Takac, Martin},
  booktitle={IJCAI},
  pages={5350--5358},
  year={2023}
}

@inproceedings{
li2025LRHO,
title={Learning-Guided Rolling Horizon Optimization for Long-Horizon Flexible Job-Shop Scheduling},
author={Sirui Li and Wenbin Ouyang and Yining Ma and Cathy Wu},
booktitle={The Thirteenth International Conference on Learning Representations},
year={2025}}

@inproceedings{choi2026towards,
  title={Towards Generalizable Multi-Policy Optimization with Self-Evolution for Job Scheduling},
  author={Choi, Inguk and Shin, Woo-Jin and Cho, Sang-Hyun and Kim, Hyun-Jung},
  booktitle={Advances in Neural Information Processing Systems},
  volume={38},
  pages={24569--24616},
  year={2025}
}

@inproceedings{
wang2026MIStar,
title={Learning Memory-Enhanced Improvement Heuristics for Flexible Job Shop Scheduling},
author={Jiaqi Wang and Zhiguang Cao and Peng Zhao and Rui Cao and Yubin Xiao and Yuan Jiang and You Zhou},
booktitle={The Thirty-ninth Annual Conference on Neural Information Processing Systems},
year={2025}
}

@inproceedings{
zhang2024L2S,
title={Deep Reinforcement Learning Guided Improvement Heuristic for Job Shop Scheduling},
author={Cong Zhang and Zhiguang Cao and Wen Song and Yaoxin Wu and Jie Zhang},
booktitle={The Twelfth International Conference on Learning Representations},
year={2024}}

@inproceedings{
zhao2025DOAGNN,
title={Dual Operation Aggregation Graph Neural Networks for Solving Flexible Job-Shop Scheduling Problem with Reinforcement Learning},
author={Peng Zhao and You Zhou and Di Wang and Zhiguang Cao and Yubin Xiao and Xuan Wu and Yuanshu Li and Hongjia Liu and Wei Du and Yuan Jiang and Liupu Wang},
booktitle={Proceedings of the ACM on Web Conference 2025},
  pages={4089--4100},

year={2025},
}

@article{lei2022MPGN,
  title={A multi-action deep reinforcement learning framework for flexible Job-shop scheduling problem},
  author={Lei, Kun and Guo, Peng and Zhao, Wenchao and Wang, Yi and Qian, Linmao and Meng, Xiangyin and Tang, Liansheng},
  journal={Expert Systems with Applications},
  volume={205},
  pages={117796},
  year={2022},
  publisher={Elsevier}
}

@article{
pirnay2024selfimprovement,
title={Self-Improvement for Neural Combinatorial Optimization: Sample Without Replacement, but Improvement},
author={Jonathan Pirnay and Dominik G. Grimm},
journal={Transactions on Machine Learning Research},
issn={2835-8856},
year={2024}}

@inproceedings{
corsini2024selflabeling,
title={Self-Labeling the Job Shop Scheduling Problem},
author={Andrea Corsini and Angelo Porrello and Simone Calderara and Mauro Dell'Amico},
booktitle={The Thirty-eighth Annual Conference on Neural Information Processing Systems},
year={2024}}

@article{echeverria2025leveraging,
  title={Leveraging constraint programming in a deep learning approach for dynamically solving the flexible job-shop scheduling problem},
  author={Echeverria, Imanol and Murua, Maialen and Santana, Roberto},
  journal={Expert Systems with Applications},
  volume={265},
  pages={125895},
  year={2025},
  publisher={Elsevier}
}

@article{wang2023flexible,
  title={Flexible job shop scheduling via dual attention network-based reinforcement learning},
  author={Wang, Runqing and Wang, Gang and Sun, Jian and Deng, Fang and Chen, Jie},
  journal={IEEE Transactions on Neural Networks and Learning Systems},
  volume={35},
  number={3},
  pages={3091--3102},
  year={2024},
  publisher={IEEE}
}

@inproceedings{
xiao2026resched,
title={{RESCHED}: Rethinking Flexible Job Shop Scheduling from a Transformer-based Architecture with Simplified States},
author={Xiangjie Xiao and Cong Zhang and Wen Song and Zhiguang Cao},
booktitle={The Fourteenth International Conference on Learning Representations},
year={2026},
}

@article{song2022flexible,
  title={Flexible job-shop scheduling via graph neural network and deep reinforcement learning},
  author={Song, Wen and Chen, Xinyang and Li, Qiqiang and Cao, Zhiguang},
  journal={IEEE Transactions on Industrial Informatics},
  volume={19},
  number={2},
  pages={1600--1610},
  year={2023},
  publisher={IEEE}
}

@inproceedings{
pan2026beyond,
title={Beyond the Heatmap: A Rigorous Evaluation of Component Impact in {MCTS}-Based {TSP} Solvers},
author={Xuanhao Pan and Chenguang Wang and Chaolong Ying and Ye XUE and Tianshu Yu},
booktitle={The Fourteenth International Conference on Learning Representations},
year={2026},
}

@inproceedings{fu2021generalize,
  title={Generalize a small pre-trained model to arbitrarily large tsp instances},
  author={Fu, Zhang-Hua and Qiu, Kai-Bin and Zha, Hongyuan},
  booktitle={Proceedings of the AAAI conference on artificial intelligence},
  volume={35},
  pages={7474--7482},
  year={2021}
}

@inproceedings{
choo2022simulationguided,
title={Simulation-guided Beam Search for Neural Combinatorial Optimization},
author={Jinho Choo and Yeong-Dae Kwon and Jihoon Kim and Jeongwoo Jae and Andr{\'e} Hottung and Kevin Tierney and Youngjune Gwon},
booktitle={Advances in Neural Information Processing Systems},
editor={Alice H. Oh and Alekh Agarwal and Danielle Belgrave and Kyunghyun Cho},
year={2022}}

@inproceedings{sun2024learning,
  title={Learning encodings for constructive neural combinatorial optimization needs to regret},
  author={Sun, Rui and Zheng, Zhi and Wang, Zhenkun},
  booktitle={Proceedings of the AAAI Conference on Artificial Intelligence},
  volume={38},
  pages={20803--20811},
  year={2024}
}

@inproceedings{
li2026lmask,
title={{LM}ask: Learn to Solve Constrained Routing Problems with Lazy Masking},
author={Tianyou Li and Haijun Zou and Jiayuan Wu and Zaiwen Wen},
booktitle={The Fourteenth International Conference on Learning Representations},
year={2026},
}

@article{rooyani2019efficient,
  title={An efficient two-stage genetic algorithm for flexible job-shop scheduling},
  author={Rooyani, Danial and Defersha, Fantahun M},
  journal={Ifac-Papersonline},
  volume={52},
  number={13},
  pages={2519--2524},
  year={2019},
  publisher={Elsevier}
}

@article{haupt1989survey,
  title={A survey of priority rule-based scheduling},
  author={Haupt, Reinhard},
  journal={Operations-Research-Spektrum},
  volume={11},
  number={1},
  pages={3--16},
  year={1989},
  publisher={Springer}
}

@article{meng2020mixed,
  title={Mixed-integer linear programming and constraint programming formulations for solving distributed flexible job shop scheduling problem},
  author={Meng, Leilei and Zhang, Chaoyong and Ren, Yaping and Zhang, Biao and Lv, Chang},
  journal={Computers \& industrial engineering},
  volume={142},
  pages={106347},
  year={2020},
  publisher={Elsevier}
}

@article{satunin2014multi,
  title={A multi-agent approach to intelligent transportation systems modeling with combinatorial auctions},
  author={Satunin, Sergey and Babkin, Eduard},
  journal={Expert Systems with Applications},
  volume={41},
  number={15},
  pages={6622--6633},
  year={2014},
  publisher={Elsevier}
}

@book{alma9954157308776,
author = {Pinedo, Michael L.},
address = {New York, NY},
booktitle = {Scheduling Theory, Algorithms, and Systems},
edition = {3rd ed. 2008.},
publisher = {Springer New York},
title = {Scheduling Theory, Algorithms, and Systems },
year = {2008},
}

@article{berrada1986branch,
  title={A branch and bound approach for machine load balancing in flexible manufacturing systems},
  author={Berrada, Mohammed and Stecke, Kathryn E},
  journal={Management science},
  volume={32},
  number={10},
  pages={1316--1335},
  year={1986},
  publisher={INFORMS}
}

@article{burdett2018integrated,
  title={An integrated approach for scheduling health care activities in a hospital},
  author={Burdett, Robert L and Kozan, Erhan},
  journal={European Journal of Operational Research},
  volume={264},
  number={2},
  pages={756--773},
  year={2018},
  publisher={Elsevier}
}

@article{tamssaouet2022multiobjective,
  title={Multiobjective optimization for complex flexible job-shop scheduling problems},
  author={Tamssaouet, Karim and Dauz{\`e}re-P{\'e}r{\`e}s, St{\'e}phane and Knopp, Sebastian and Bitar, Abdoul and Yugma, Claude},
  journal={European Journal of Operational Research},
  volume={296},
  number={1},
  pages={87--100},
  year={2022},
  publisher={Elsevier}
}

@article{Brucker1990,
	author = {Brucker, P. and Schlie, R.},
	journal = {Computing},
	number = {4},
	pages = {369--375},
	title = {Job-shop scheduling with multi-purpose machines},
    volume = {45},
	year = {1990},
	}

@article{hurink1994tabu,
  title={Tabu search for the job-shop scheduling problem with multi-purpose machines},
  author={Hurink, Johann and Jurisch, Bernd and Thole, Monika},
  journal={Operations-Research-Spektrum},
  volume={15},
  number={4},
  pages={205--215},
  year={1994},
  publisher={Springer}
}

@article{KACEM2002245,
title = {Pareto-optimality approach for flexible job-shop scheduling problems: hybridization of evolutionary algorithms and fuzzy logic},
journal = {Mathematics and Computers in Simulation},
volume = {60},
number = {3},
pages = {245-276},
year = {2002},
note = {Intelligent Forecasting, Fault Diagnosis, Scheduling, and Control},
issn = {0378-4754},
doi = {https://doi.org/10.1016/S0378-4754(02)00019-8},
author = {Imed Kacem and Slim Hammadi and Pierre Borne},
}

@techreport{behnke,
  author      = "Behnke, D. and Geiger, M. J.",
  year        = 2012,
  title       = "{Test Instances for the Flexible Job Shop Scheduling Problem with Work Centers}",
  type        = "Technical Report",
  number      = "RR 12-01-01",
  institution = "Lehrstuhl f{\"u}r Betriebswirtschaftslehre, insbes. Logistik-Management, Helmut-Schmidt-Universit{\"a}t",
}

@techreport{chambers,
  author      = "Chambers, J. B. and Barnes, J. W.",
  year        = 1996,
  title       = "{Flexible Job Shop Scheduling by Tabu Search}",
  type        = "Technical Report Series",
  number      = "ORP96-09",
  institution = "Graduate Program in Operations Research and Industrial Engineering, The University of Texas at Austin",
  address     = "Austin, TX",
}

@techreport{dauzereperes1994solving,
  author      = "Dauz{\`e}re-P{\'e}r{\`e}s, S. and Paulli, J.",
  year        = 1994,
  title       = "{Solving the General Multiprocessor Job-Shop Scheduling Problem}",
  type        = "Technical Report",
  institution = "Rotterdam School of Management, Erasmus Universiteit Rotterdam",
}

@article{brandimarte1993routing,
  title={Routing and scheduling in a flexible job shop by tabu search},
  author={Brandimarte, Paolo},
  journal={Annals of Operations research},
  volume={41},
  number={3},
  pages={157--183},
  year={1993},
  publisher={Springer}
}

@misc{zhou2026learning,
  title={A Learning Method with Gap-Aware Generation for Heterogeneous DAG Scheduling},
  author={Zhou, Ruisong and Zou, Haijun and Zhou, Li and Sun, Chumin and Wen, Zaiwen},
  eprint={2603.23249},
  archivePrefix={arXiv},
  year={2026}
}

@misc{schulman2017proximal,
  title={Proximal policy optimization algorithms},
  author={Schulman, John and Wolski, Filip and Dhariwal, Prafulla and Radford, Alec and Klimov, Oleg},
  year={2017},
      eprint={1707.06347},
      archivePrefix={arXiv},
}

@book{sutton2018reinforcement,
  title={Reinforcement learning: An introduction},
  author={Sutton, Richard S and Barto, Andrew G},
  year={2018},
  publisher={MIT press}
}

@inproceedings{da2019industrial,
  title={Industrial size job shop scheduling tackled by present day CP solvers},
  author={Da Col, Giacomo and Teppan, Erich C},
  booktitle={International Conference on Principles and Practice of Constraint Programming},
  pages={144--160},
  year={2019},
  organization={Springer}
}

@article{de2026literature,
  title={A literature review on deep reinforcement learning for machine scheduling problems},
  author={de Puiseau, Constantin Waubert and Ercan, Furkan and Peters, Jannik and Brune, Marvin and Tercan, Hasan and Prinz, Christopher and Meisen, Tobias and Kuhlenk{\"o}tter, Bernd},
  journal={Journal of Manufacturing Systems},
  volume={85},
  pages={96--126},
  year={2026},
  publisher={Elsevier}
}

@article{xu2025learn,
  title={Learn to optimise for job shop scheduling: a survey with comparison between genetic programming and reinforcement learning.},
  author={Xu, Meng and Mei, Yi and Zhang, Fangfang and Zhang, Mengjie},
  journal={Artif. Intell. Rev.},
  volume={58},
  number={6},
  pages={160},
  year={2025}
}

\onecolumn
\renewcommand{\thefigure}{\arabic{figure}}
\renewcommand{\thetable}{\arabic{table}}
\setcounter{figure}{2}
\setcounter{table}{3}
\setcounter{equation}{3}
\setcounter{section}{0}
\renewcommand{\thesection}{\Alph{section}}
\setcounter{secnumdepth}{3}
\makeatletter
\renewcommand\subsubsection{\@startsection{subsubsection}{3}{\z@}{-6pt plus -2pt minus -1pt}{3pt plus 2pt minus 1pt}{\normalsize\bfseries\raggedright}}
\makeatother
\counterwithin{theorem}{section}
\counterwithin{assumption}{section}
\counterwithin{definition}{section}
\counterwithin{proposition}{section}
\mathtoolsset{showonlyrefs}
\vbox{
\vskip 0.25in
\vskip -\parskip\centering
{\LARGE\bf Local Correction Mitigates Neural Constructive Suboptimality}\\
\vskip 0.1in
{\LARGE\bf in Flexible Job-Shop Scheduling (Appendix)}
\vskip 0.29in
\vskip -\parskip
}
\section{Problem Formulation}
Using the notation in Section~2 of the main paper, we define the processing
interval of operation $O_{ij}$ under $x=(\mu,\nu)$ as
\[
I_x(O_{ij})
:=
\bigl[
\nu(O_{ij}),
\nu(O_{ij})+p_{ij,\mu(O_{ij})}
\bigr),
\]
and let
\[
\Ocal_k(\mu)
:=
\{O_{ij}\in\Ocal:\mu(O_{ij})=k\}
\]
denote the set of operations assigned to machine $k$. The FJSP can
then be written as the following optimization problem:
\begin{subequations}
\label{eq:complete-fjsp}
\begin{align}
\min_{x=(\mu,\nu)} \quad
& f(x)
  :=\max_{O_{ij}\in\Ocal}
  \bigl\{\nu(O_{ij})+p_{ij,\mu(O_{ij})}\bigr\}
  \label{eq:fjsp-objective} \\
\st \quad
& \mu(O_{ij})\in\Mcal_{ij},
&& \forall O_{ij}\in\Ocal,
  \label{eq:fjsp-compatibility} \\
& \nu(O_{ij})\geq 0,
&& \forall O_{ij}\in\Ocal,
  \label{eq:fjsp-nonnegative} \\
& \nu(O_{i+1,j})\geq
  \nu(O_{ij})+p_{ij,\mu(O_{ij})},
&& \forall j\in\Jcal,\ i=1,\ldots,n_j-1,
  \label{eq:fjsp-precedence} \\
& I_x(O)\cap I_x(O')=\emptyset,
&& \forall O,O'\in\Ocal_k(\mu),O\ne O',\,k\in\Mcal.
  \label{eq:fjsp-disjunction}
\end{align}
\end{subequations}
Here constraint~\eqref{eq:fjsp-compatibility} enforces
operation-machine compatibility, while
constraint~\eqref{eq:fjsp-nonnegative} restricts every start time to
be nonnegative. Constraint~\eqref{eq:fjsp-precedence} preserves the
prescribed operation order within each job.
Constraint~\eqref{eq:fjsp-disjunction} requires the processing
intervals of any two operations assigned to the same machine to be
disjoint, thereby preventing machine conflicts. Processing is nonpreemptive because each operation occupies
its assigned machine over one continuous interval of machine-dependent
length. Together, these constraints define the feasible set $\Xcal$. The objective function~\eqref{eq:fjsp-objective} is the makespan, defined as the maximum completion time among all operations.

\section{Implementation Details}
\newcommand{\missing}[1]{\textbf{\ensuremath{[\![}\,#1\,\ensuremath{]\!]}}} \subsection{Evaluation Datasets}

We evaluate on two synthetic distributions, SD1 and SD2, that are widely adopted in recent studies of learning-based approaches to the FJSP~\citep{wang2023flexible,xiao2026resched}. For each distribution, we consider six scales given by $10\times5$, $15\times10$, $20\times5$, $20\times10$, $30\times10$, and $40\times10$. Here, an $n\times m$ instance contains $n$ jobs and $m$ machines. At each scale, the test set contains 100 instances. For an $n\times m$ instance, $|\Mcal_{ij}|$ is sampled uniformly from the integers in $[1,m]$. In SD1, the number of operations in each job is sampled uniformly from the integers in $[0.8m,1.2m]$. An operation-level mean $\bar p_{ij}$ is sampled from $\operatorname{Unif}(1,20)$, followed by $p_{ijk}\sim\operatorname{Unif}(0.8\bar p_{ij},1.2\bar p_{ij})$ for every $M_k\in\Mcal_{ij}$. The variation in job length and compatibility yields heterogeneous routing structures. In SD2, every job contains exactly $m$ operations and every $p_{ijk}$ is sampled uniformly from the integers in $[1,99]$. Its broader range of processing times intensifies imbalance in machine loads and makes assignment decisions more consequential. 

The standard benchmarks represent diverse structural characteristics of FJSP instances. Brandimarte instances combine machine-dependent processing times with varying degrees of routing flexibility~\citep{brandimarte1993routing}. The edata, rdata, and vdata sets proposed by Hurink et al. progressively increase the number of eligible machines per operation, ranging from limited partial flexibility to broad operation-level flexibility~\citep{hurink1994tabu}. The instances of Dauz\`ere-P\'er\`es and Paulli represent multi-purpose-machine systems with dense operation sequences and heterogeneous eligibility sets~\citep{dauzereperes1994solving}. The Chambers and Barnes instances introduce replication and bottleneck structures with targeted machine flexibility~\citep{chambers}. The Kacem instances use total flexibility, under which every operation can be assigned to every machine, while retaining machine-dependent processing times~\citep{KACEM2002245}. The Behnke and Geiger instances organize similar machines into work centers and impose compulsory initial and final work centers~\citep{behnke}. Their structured eligibility sets and larger job counts test whether a policy can generalize beyond independently sampled operation--machine relations. Together, these families cover partial flexibility, total flexibility, multi-purpose machines, and work-center-based production structures. 

Following the convention commonly adopted in recent studies~\citep{wang2023flexible,xiao2026resched}, we use \texttt{mk1}–\texttt{mk10} from Brandimarte and \texttt{la01}–\texttt{la40} from each of the edata, rdata, and vdata sets of Hurink et al. For Chambers and Barnes, we use the seti instances, which are derived from \texttt{la40} by replicating selected machines. We use the complete collections of Dauz\`ere-P\'er\`es and Paulli, Kacem, and Behnke and Geiger. The resulting benchmark collection contains 219 instances. For more details about these instances, see~\citet{behnke} and the references therein. 
\subsection{Baselines}
\paragraph{CP-SAT.} CP-SAT~\cite{da2019industrial} is a constraint programming solver in Google OR-Tools that integrates techniques from Boolean satisfiability. For synthetic instances, we directly report the results provided in the official repository of DANIEL. For benchmark instances, we set the number of workers to 8 and the time limit to 1800 seconds for each instance.
\paragraph{Priority dispatch rules.}
We compare against four priority dispatch rules, including FIFO, SPT, MORNR, and MWKR. FIFO selects the operation with the earliest ready time and assigns it to the compatible machine with the earliest availability. SPT selects the feasible operation--machine pair with the shortest processing time. MORNR prioritizes the job with the largest number of remaining operations, whereas MWKR prioritizes the job with the greatest remaining processing workload. For MORNR and MWKR, an immediately available compatible machine is selected whenever possible. Otherwise, the compatible machine with the earliest availability is selected. We implement these rules based on the open-source implementation released by~\citet{song2022flexible} and follow its original hyperparameter settings. Top-PDR reports the lowest aggregate makespan achieved by the four rules on each evaluated dataset.
\paragraph{Neural constructive methods.} We compare LoCo against representative neural constructive methods, including HGNN~\cite{song2022flexible}, DOAGNN~\citep{zhao2025DOAGNN}, DANIEL~\citep{wang2023flexible}, and ReSched~\citep{xiao2026resched}. Among them, DANIEL and ReSched are state-of-the-art methods, and we therefore apply LoCo to both methods. All four methods provide open-source implementations and trained models. We directly evaluate the trained models provided in their official source code repositories on the considered datasets. Since the official DOAGNN repository does not provide models trained on the SD1 or SD2 distributions, we evaluate DOAGNN only on the standard benchmark instances. We further compare LoCo with two alternative training paradigms, including behavior cloning (BC) and SLIM~\citep{corsini2024selflabeling}. For a fair comparison, both paradigms are used to train the DANIEL architecture. The details of each baseline are given below.
\begin{itemize}
    \item \textbf{HGNN} models the scheduling state as a heterogeneous graph in which operations and machines are represented as distinct node types. It learns their representations by aggregating information associated with operation precedence and operation–machine compatibility.
    \item \textbf{DOAGNN} adopts a decoupled disjunctive-graph formulation to represent operation precedence and machine-related constraints. This formulation enables the policy to learn operation representations from different scheduling relations separately.
    \item \textbf{DANIEL} employs a dual-attention mechanism to jointly learn operation and machine representations. Its operation-message and machine-message attention mechanisms capture the dynamic interactions between operations and machines during schedule construction.
    \item \textbf{ReSched} represents each scheduling state as a remaining subproblem using four essential features. It employs a Transformer-based architecture that combines self-attention over operations with cross-attention between operations and machines.
    \item \textbf{BC}
    converts CP-SAT reference schedules into DANIEL's sequential action representation. Let $\mathcal{D}_{\mathrm{BC}}$ denote the resulting set of state--action pairs. The policy is trained by minimizing the cross-entropy loss
    \begin{equation}
        \min_{\theta}
        \mathcal{L}_{\mathrm{BC}}(\theta)
        =
        -\frac{1}{|\mathcal{D}_{\mathrm{BC}}|}
        \sum_{(s,a)\in\mathcal{D}_{\mathrm{BC}}}
        \log \pi_{\theta}(a\mid s).
    \end{equation}

    \item \textbf{SLIM}
    follows the self-labeling procedure of \citet{corsini2024selflabeling}. At each update, it generates $B$ new instances and samples $K$ trajectories from the current policy for each instance. For instance $i$, let $\mathcal{T}_i=\{\tau_i^{(1)},\ldots,\tau_i^{(K)}\}$ denote the sampled trajectories. The trajectory with the lowest makespan is selected as $\tau_i^\star=\arg\min_{\tau\in\mathcal{T}_i} f(\tau)$, where $f(\tau)$ denotes the makespan of the schedule constructed by $\tau$. Writing the selected trajectory as $\tau_i^\star=((s_{i,t},a_{i,t}))_{t=1}^{T_i}$, the self-labeled dataset is constructed as $\mathcal{D}_{\mathrm{SL}}=\bigcup_{i=1}^{B}\{(s_{i,t},a_{i,t})\}_{t=1}^{T_i}$. The policy is trained by solving
    \begin{equation}
        \min_{\theta}
        \mathcal{L}_{\mathrm{SL}}(\theta)
        =
        -\frac{1}{|\mathcal{D}_{\mathrm{SL}}|}
        \sum_{(s,a)\in\mathcal{D}_{\mathrm{SL}}}
        \log \pi_{\theta}(a\mid s).
    \end{equation}
    We set $B=64$ and $K=64$, and use Adam with a learning rate of $3\times10^{-4}$ for 100 epochs.
\end{itemize}

\subsection{LoCo}
\subsubsection{Potential-Based Process Analysis}
The potential-based statistics in Figure 1 of the main paper are obtained from construction trajectories generated by ReSched. For the two synthetic datasets, SD2 \(10\times5\) and \(20\times5\), we use rejection sampling to select instances that can be solved to optimality by CP-SAT within 60 seconds. For benchmark instances, we consider all construction states along the trajectories without applying tail labeling. In both cases, we impose a time limit of 60 seconds on each restricted subproblem and include only states for which the restricted subproblems associated with all feasible actions are solved to proven optimality.

We also perform the potential-based analysis on DANIEL to assess whether the observed patterns depend on the underlying architecture. On SD2 \(10\times5\) and \(20\times5\), positive potential gaps occur in only 14.86\% and 13.99\% of the selected actions, respectively, while the largest 50\% of positive potential increments account for 83.11\% and 81.07\% of the total increases. Similar patterns are observed on benchmark instances, where only 6.07\% of the selected actions have positive potential gaps and the largest 50\% of positive increments account for 78.14\% of the total increases. These results suggest a consistent pattern across backbones: most decisions preserve the potential, while a small fraction account for most of the potential increases.
\subsubsection{Process Supervision Data}

Each process supervision dataset is constructed from 500 generated instances at a given distribution and scale. A greedy trajectory of the reference policy is first obtained for every instance, after which its states are visited in reverse order. At a state $s$, applying a feasible action $a\in\Acal(s)$ assigns the selected operation to the machine specified by $a$ and fixes its start time according to the transition $\Tcal(s,a)$. The resulting partial schedule $x_{\Tcal(s,a)}$ therefore fixes the machine assignments and start times of all operations dispatched so far. To compute $\Phi(x_{\Tcal(s,a)})$, CP-SAT preserves these fixed operation intervals and the machine availability implied by them. It then assigns and schedules all remaining operations subject to operation--machine compatibility, job precedence, and machine disjunction. The optimal makespan of this restricted completion is recorded as $\Phi(x_{\Tcal(s,a)})$. Each restricted completion is assigned a time limit of 5 seconds. A state is retained only when the restricted completion for every feasible action is certified optimal. Reverse traversal stops at the first state for which at least one action is not certified. 

We report representative labeling statistics across the six training settings in Table~\ref{tab:labeling-statistics}. The average labeling time ranges from 1.46 to 6.63 minutes per trajectory. Since CPU resources are relatively inexpensive and widely available, labeling can be readily parallelized across trajectories. With 128 CPU cores and two cores per task, the estimated wall-clock time for labeling 500 trajectories ranges from approximately 11 to 52 minutes. State coverage ranges from 42.5\% to 98.2\%, reflecting varying degrees of bias toward later construction states. On SD1 \(15\times10\), for example, the median cutoff position is 63.8\% of the trajectory. Despite such a bias, PIPS still improves early-stage decisions, as demonstrated in Appendix C.4.

\begin{table}[t]
    \centering
    \small
    \setlength{\tabcolsep}{4pt}
    \begin{tabular}{lrrrrrr}
        \toprule
        & \multicolumn{3}{c}{SD1}
        & \multicolumn{3}{c}{SD2} \\
        \cmidrule(lr){2-4}
        \cmidrule(lr){5-7}
        Metric
        & $10\times5$ & $20\times5$ & $15\times10$
        & $10\times5$ & $20\times5$ & $15\times10$ \\
        \midrule
        \multicolumn{7}{l}{\textit{Labeling cost}} \\
        Total solver calls
        & 92,817 & 312,348 & 143,470
        & 106,606 & 242,679 & 159,122 \\
        Calls solved to optimality
        & 89,481 & 306,056 & 140,644
        & 104,134 & 237,383 & 157,121 \\
        Optimal solve rate (\%)
        & 96.4 & 98.0 & 98.0
        & 97.7 & 97.8 & 98.7 \\
        Average labeling time (min)
        & 1.47 & 6.63 & 1.46
        & 1.53 & 5.17 & 4.56 \\
        \midrule
        \multicolumn{7}{l}{\textit{Labeling coverage}} \\
        Total states
        & 24,974 & 49,967 & 74,941
        & 25,000 & 50,000 & 75,000 \\
        Labeled states
        & 21,524 & 30,541 & 31,852
        & 24,543 & 28,944 & 48,962 \\
        State coverage (\%)
        & 86.2 & 61.1 & 42.5
        & 98.2 & 57.9 & 65.3 \\
        Median cutoff index
        & 6 & 38 & 94
        & 2 & 42 & 52 \\
        Median cutoff position (\%)
        & 12.5 & 38.0 & 63.8
        & 4.1 & 42.4 & 34.9 \\
        \bottomrule
    \end{tabular}
    \caption{Labeling statistics across different training
    distributions and problem scales.
    Optimal solve rate and state coverage denote the
    percentages of solver calls returning proven optimal
    solutions and trajectory states successfully labeled,
    respectively.
    Average labeling time is measured per trajectory.
    The cutoff index refers to the construction-step
    index, counted from the beginning of the trajectory,
    of the first state that cannot be fully labeled
    during reverse traversal.
    The cutoff position is the cutoff index normalized
    by the trajectory length and expressed as a percentage.
    Median cutoff index and median cutoff position are
    computed over trajectories with labeling failures.}
    \label{tab:labeling-statistics}
\end{table}

\subsubsection{PIPS}

The initial parameters of $\pi_\theta$ are set equal to those of the reference policy $\pi_{\mathrm{ref}}$. The policy is then optimized with AdamW using a learning rate of $10^{-4}$, weight decay of $10^{-4}$, a batch size of 128, and a random seed of 2026. The target temperature $\tau$ is chosen between 0.1 and 1.5 to control the concentration of the target distribution $\rho_{\tau}$ induced by the potential values. The anchor coefficient is set to $\beta=1$ by default. The downweighting coefficient $\alpha_+$ for $s\in\mathcal{S}^+$ is set to $|\mathcal{S}^-|/|\mathcal{S}^+|$, so that $\mathcal{S}^+$ and $\mathcal{S}^-$ receive equal total weight in $\mathcal{L}_{\mathrm{gap}}$. Training lasts between 50 and 200 epochs according to the problem scale and convergence behavior, with 100 or 150 epochs used in most cases. The training time ranges from approximately 40 minutes to 11 hours.

\subsubsection{GGCR}

GGCR follows the same framework across backbones, while allowing the verifier and refiner to be instantiated according to the architecture of the underlying policy. The verifier $q_\phi(s,a)$ is implemented as a lightweight MLP that maps compact features of the current state and proposed action to a scalar verification score. The refiner $\kappa_\psi$ can either reuse the actor architecture of the backbone or employ a separate scoring network over state-action features. We choose between these two parameterizations based on their empirical performance for each backbone. In our implementation, DANIEL uses an actor-based refiner, whereas ReSched uses an MLP. The verification threshold $\lambda$ is selected on the validation set.

\paragraph{DANIEL.}

The DANIEL verifier takes a 70-dimensional representation of the current state and proposed action. Its features summarize policy probability and action rank, candidate set entropy and probability margins, processing times and machine eligibility, job progress and remaining workload, machine availability and load, and dispatch timing. The verifier is parameterized by an MLP with two hidden layers of width 192, ReLU activations, dropout of $0.15$, and a scalar sigmoid output. It is trained for 200 epochs using class-balanced binary cross-entropy and AdamW, with a learning rate of $5\times10^{-4}$, weight decay of $10^{-4}$, and a batch size of 512.

The DANIEL refiner reuses the DANIEL actor architecture and is initialized from the corresponding trained policy. It is trained on all retained states using a target temperature of $\tau=0.1$ and a refiner anchor coefficient of $\beta_r=0.1$. Optimization uses AdamW for 200 epochs, with a learning rate of $10^{-4}$, weight decay of $10^{-4}$, a batch size of 128, and global gradient-norm clipping at one.

\paragraph{ReSched.}

The ReSched verifier takes a 70-dimensional feature vector representing the current state and proposed action. Its features summarize policy probability, processing requirements, job progress, machine load, and dispatch timing. The verifier is parameterized by an MLP with three hidden layers of width 192, ReLU activations, dropout of $0.15$, and a scalar sigmoid output. It is trained for 16 epochs using class-weighted binary cross-entropy and AdamW, with a learning rate of $8\times10^{-4}$, weight decay of $10^{-4}$, and a batch size of 512.

The ReSched refiner assigns a score to each feasible action using a 46-dimensional action-level feature vector. These features include policy probability and rank, processing duration, job and machine readiness, candidate-set uncertainty, projected completion and delay, remaining workload, slack, and blocking risk. The scoring network has two hidden layers of width 128, ReLU activations, and dropout of $0.05$. It is trained on the retained state-action supervision to favor lower-gap corrective alternatives. Optimization uses AdamW for 100 epochs, with a learning rate of $10^{-3}$, weight decay of $10^{-4}$, and a batch size of 32.

Across the evaluated problem sizes, training a verifier takes approximately 1--3 minutes, while training a refiner takes approximately 30--90 minutes for either backbone.

\subsection{Evaluation and Computing Environment}

We report average runtime and relative gap as the evaluation metrics. For a schedule $x$ with objective value $f(x)$ and reference value $f_{\mathrm{ref}}$, the relative gap is defined as $\mathrm{Gap}:=100\bigl(f(x)-f_{\mathrm{ref}}\bigr)/f_{\mathrm{ref}}$. For each synthetic instance, $f_{\mathrm{ref}}$ is the best objective value obtained across all evaluated methods. For each benchmark instance, $f_{\mathrm{ref}}$ is the best-known objective value. Results for each synthetic dataset are averaged over 100 instances, while results for each benchmark family are averaged over the selected instances in that family. All experiments are conducted on a computing cluster with NVIDIA GeForce RTX 4090 GPUs (24 GB) and Intel Xeon Platinum 8458P CPUs (512 GB) running at up to 3.80 GHz. The operating system is Ubuntu 22.04. 

\section{Additional Experiments}
\subsection{Hyperparameter Study}

\begin{figure}[ht]
    \centering
    \begin{minipage}[t]{0.485\textwidth}
        \centering
        \includegraphics[width=\linewidth]{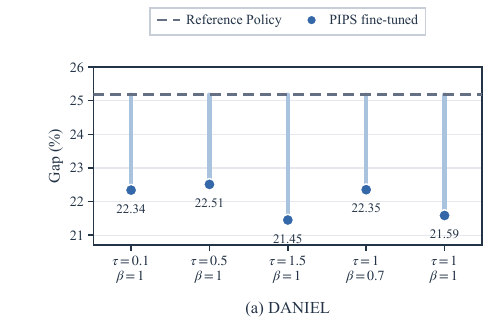}
    \end{minipage}\hfill
    \begin{minipage}[t]{0.485\textwidth}
        \centering
        \includegraphics[width=\linewidth]{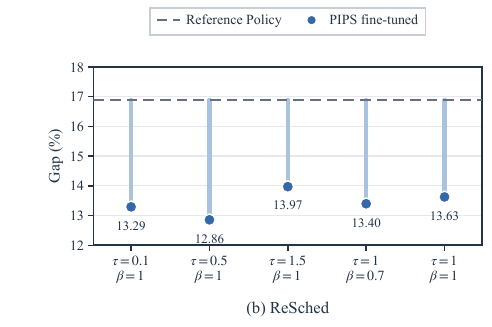}
    \end{minipage}
    \caption{Results for DANIEL and ReSched after PIPS fine-tuning with five settings of the target sharpness parameter $\tau$ and the anchor coefficient $\beta$. Training and evaluation are conducted on SD2 $10 \times 5$, with greedy decoding used for evaluation. Dashed lines denote the corresponding reference values, whereas circles mark the final gaps obtained under each $(\tau,\beta)$ setting.}
    \label{fig:hyperparameter-sensitivity}
\end{figure}

\begin{figure}[!ht]
    \centering
    \includegraphics[width=\textwidth]{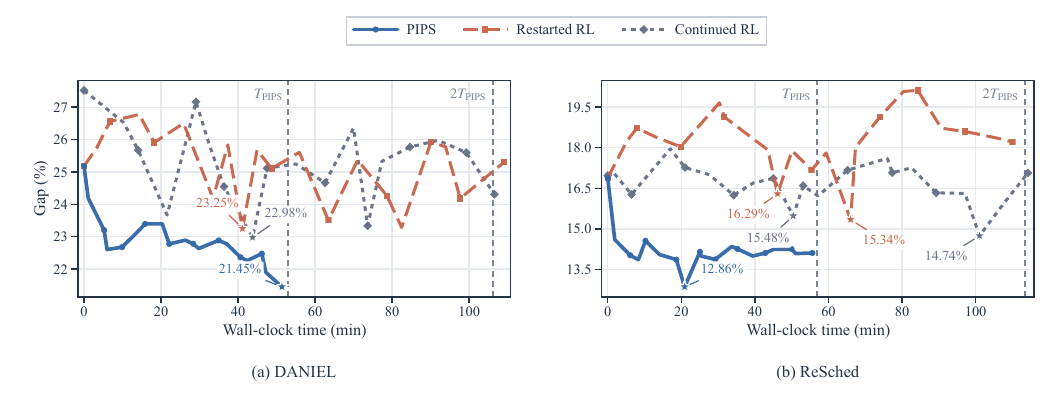}
    \caption{Test gap versus training time on SD2 $10 \times 5$. All methods are evaluated with greedy decoding using a common test dataset from the same distribution. PIPS is compared with Restarted RL, which continues training the provided policy using its original RL method with a newly initialized optimizer, and Continued RL, which extends an independent RL run while preserving its optimizer state. For each reference policy, $T_{\mathrm{PIPS}}$ denotes the training time used by PIPS.}
    \label{fig:pips-budget}
\end{figure}

We assess the sensitivity of PIPS to the target sharpness parameter $\tau$ and the anchor coefficient $\beta$ on SD2 $10 \times 5$. In the experiments, five pairs of $(\tau,\beta)$ are examined. As shown in Figure~\ref{fig:hyperparameter-sensitivity}, PIPS improves upon the corresponding reference policy for every examined pair. The gap for DANIEL decreases from $25.18\%$ to values between $21.45\%$ and $22.51\%$, while the gap for ReSched decreases from $16.89\%$ to values between $12.86\%$ and $13.97\%$.
These results indicate limited sensitivity of PIPS within the considered ranges and show that the improvement is not confined to a narrow hyperparameter choice.

\subsection{Controlling for Additional Training Time}
To determine whether the improvement achieved by PIPS can also be obtained by extending the training time of the original RL method, we compare PIPS with two additional RL training procedures for both DANIEL and ReSched. Note that the original RL training method is PPO for DANIEL and REINFORCE for ReSched. \emph{Restarted RL} resumes training from the provided policy while retaining the original RL objective. Because the corresponding optimizer state is unavailable, its optimizer state is reinitialized. \emph{Continued RL} extends an independent RL training run beyond its original training budget while retaining the optimizer state. For Continued RL, elapsed time includes only the additional training conducted after the original training budget has been completed. All methods are trained on SD2 $10 \times 5$ instances and evaluated using greedy decoding on the same test dataset. The remaining experimental choices follow those reported for DANIEL and ReSched. We define $T_{\mathrm{PIPS}}$ as the training time used by PIPS. Restarted RL and Continued RL are each trained for approximately $2T_{\mathrm{PIPS}}$.

Figure~\ref{fig:pips-budget} shows that extending the training time of the original RL methods does not recover the improvement achieved by PIPS, even when the available training time is increased to approximately $2T_{\mathrm{PIPS}}$. For training times up to $T_{\mathrm{PIPS}}$, the gaps obtained with PIPS are generally lower than those obtained with Restarted RL and Continued RL for both DANIEL and ReSched. Within this interval, the lowest gap obtained with PIPS decreases to $21.45\%$ for DANIEL and $12.86\%$ for ReSched. The corresponding lowest gaps obtained with Restarted RL and Continued RL decrease to $23.25\%$ and $22.98\%$ for DANIEL, and to $16.29\%$ and $15.48\%$ for ReSched. For DANIEL, extending RL training to $2T_{\mathrm{PIPS}}$ does not further reduce the lowest gap for either method. For ReSched, the minima decrease to $15.34\%$ and $14.74\%$, respectively, but neither attains the level reached by PIPS. Thus, even the best RL result within twice the PIPS budget remains 1.53 percentage points above PIPS for DANIEL and 1.89 percentage points above PIPS for ReSched.

\begin{figure}[!t]
    \centering
    \includegraphics[width=\textwidth]{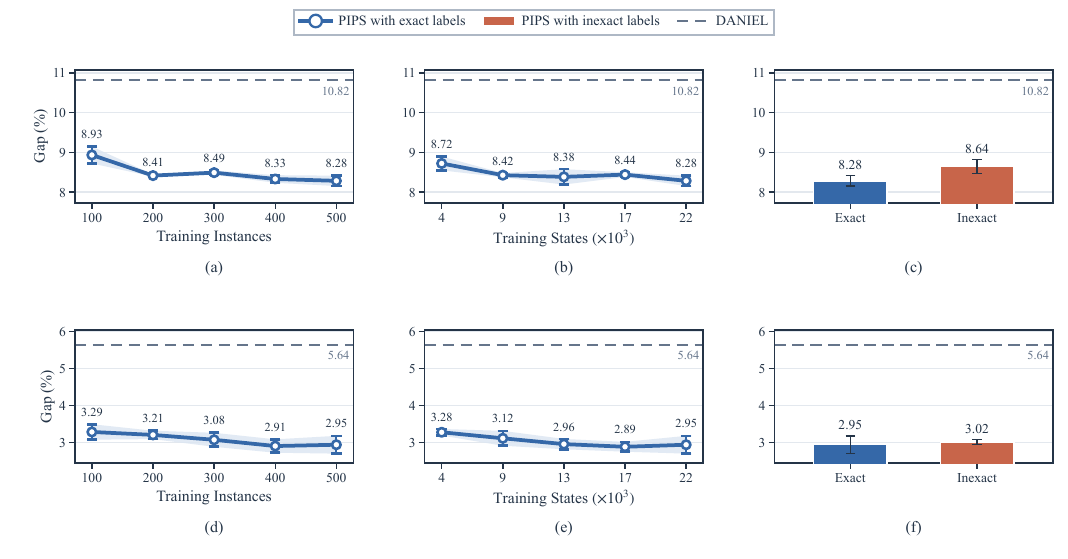}
    \caption{Performance of PIPS under varying amounts and sources of process supervision on SD1. Panels (a) and (d) vary the number of training instances. Panels (b) and (e) vary the number of labeled states by retaining $20\%$, $40\%$, $60\%$, $80\%$, or $100\%$ of the states contained in the complete dataset. Panels (c) and (f) compare exact potential values computed by CP-SAT with approximate potential values estimated from complete schedules sampled from the reference policy. The top row reports in-distribution results on SD1 $10 \times 5$, whereas the bottom row reports out-of-distribution results averaged across SD1 $20 \times 10$, $30 \times 10$, and $40 \times 10$. The dashed horizontal lines indicate the gaps achieved by the original DANIEL policy. Markers and bars report means over three seeds. Shaded regions and error bars denote standard deviations.}
    \label{fig:data-efficiency}
\end{figure}
\subsection{Data Efficiency of Process Supervision}
Constructing the process supervision dataset with exact potential values may appear costly because labeling each state requires an exact solver to solve many restricted scheduling subproblems associated with its feasible actions. Here we explore three strategies for enhancing the efficiency of dataset construction.
\begin{itemize}
    \item \textbf{Reduce the number of training instances or states.} The number of restricted scheduling subproblems increases with both the number of training instances and the number of states to be labeled. Reducing either quantity therefore decreases the computational cost required to construct the process supervision dataset.
    \item \textbf{Provide the CP solver with solution hints.} A solution hint supplies tentative variable assignments that guide a CP solver toward a promising region of the feasible set. The restricted scheduling subproblems associated with nearby states and alternative actions share substantial scheduling structure, so a complete schedule obtained for one subproblem may provide useful guidance for another. One possible strategy is therefore to reuse complete schedules across related subproblems as solution hints and allow the solver to adjust assignments that are incompatible with the current problem.
    \item \textbf{Approximate potential values using sampled complete schedules.} A trained reference policy offers a computationally efficient alternative to solving the restricted scheduling problems with an exact solver. Starting from each successor state $\mathcal{T}(s,a)$, the reference policy can rapidly generate multiple feasible complete schedules, whose objective values provide upper bounds for the potential value for the partial schedule at that state. We denote the smallest sampled objective value by $\widehat{\Phi}(x_{\mathcal{T}(s,a)})$ and use it to approximate the exact potential value. The approximate potential gaps are then computed using $\widehat{\Phi}$.
\end{itemize}

Panels (a), (b), (d), and (e) of Figure~\ref{fig:data-efficiency} first quantify how the amount of process supervision affects the performance of PIPS. Across all the evaluated settings, performance degrades moderately as fewer training instances or states are labeled. On SD1 $10 \times 5$, using 100 training instances yields a gap of $8.93\%$, compared with $10.82\%$ for the original DANIEL policy and $8.28\%$ when all 500 instances are used. The smallest instance subset therefore retains approximately $74.3\%$ of the improvement obtained with the complete dataset. Similarly, using only $20\%$ of the labeled states yields a gap of $8.72\%$ and retains approximately $82.7\%$ of the corresponding improvement. The same tendency is observed under out-of-distribution (OOD) evaluation on larger-scale SD1 instances, where the smallest instance and state subsets retain approximately $87.2\%$ and $87.5\%$ of the improvement achieved with complete supervision. Taken together, these results demonstrate the data efficiency of PIPS, as even limited process supervision yields a clear improvement over the reference policy.

Panels (c) and (f) of Figure~\ref{fig:data-efficiency} further compare exact potential values computed by CP-SAT with approximate potential values obtained from complete schedules sampled from the reference policy. On SD1 $10 \times 5$, using approximate potential values increases the gap from $8.28\%$ to $8.64\%$ while retaining $85.8\%$ of the improvement over DANIEL. Under OOD evaluation, the gap increases from $2.95\%$ to $3.02\%$ while retaining $97.2\%$ of the improvement. In summary, the approximation introduces only a modest performance difference. These results suggest that potential values estimated from sampled complete schedules preserve most of the benefit of process supervision while improving the efficiency of dataset construction.

\subsection{Effects of Process Supervision Data Distribution}
LoCo constructs a single process supervision dataset through tail labeling and uses it to train both PIPS and GGCR. While computationally efficient, this design may introduce discrepancies between the distributions of training and generation states. In this subsection, we investigate the impact of these discrepancies, focusing on the generalization of PIPS to earlier construction states under tail-labeling bias and the effectiveness of GGCR under distribution shift after PIPS.

We first evaluate the ability of PIPS to improve decisions throughout the construction process. Using DANIEL as the backbone, we compare the reference policy trained on SD1 \(15\times10\) with the corresponding policy after fine-tuning with PIPS. For each policy, we divide its complete greedy trajectories into three stages of approximately equal length and compute the proportion of incorrect decisions at each stage. As reported in Table~\ref{tab:stage-wise-error}, PIPS reduces the error rate from 13.52\% to 11.37\% in the early stage, a reduction comparable to that in the middle stage, where the error rate decreases from 15.19\% to 13.00\%. Such an improvement is achieved even though only 4.94\% of the early states in the training trajectories are labeled. These results indicate that the benefits of process supervision extend beyond the construction stages from which most labels are collected.

We next evaluate the effectiveness of reusing the original process supervision dataset for training GGCR. Using ReSched as the backbone, we collect process supervision from trajectories generated before and after fine-tuning with PIPS on the same training instances and train GGCR separately on the two datasets. In both the in-distribution and cross-scale evaluations (Table~\ref{tab:distribution-shift}), the gap between the two GGCR variants is less than 0.40 percentage points at each scale, which is small compared with the improvement each achieves over ReSched. This supports reusing the original process supervision dataset for GGCR, saving the cost of collecting new supervision after PIPS.

\begin{table}[t]
    \centering
    \begin{tabular}{lrrr}
        \toprule
        & \multicolumn{3}{c}{Proportion of incorrect decisions} \\
        \cmidrule(lr){2-4}
        Policy & Early & Middle & Late \\
        \midrule
        Reference & 13.52\% & 15.19\% & 11.03\% \\
        PIPS      & 11.37\% & 13.00\% & 10.60\% \\
        \bottomrule
    \end{tabular}
    \caption{Error rates across construction stages
    before and after fine-tuning with PIPS.}
    \label{tab:stage-wise-error}
\end{table}

\begin{table}[t]
    \centering
    \renewcommand{\arraystretch}{1.48}
    \begin{tabular}{@{}lcccc@{}}
        \toprule
        & & & \multicolumn{2}{c}{GGCR supervision source} \\
        \cmidrule(lr){4-5}
        Evaluation & Scale & ReSched & Reference trajectories & Post-PIPS trajectories \\
        \midrule
        \multirow{2}{*}{In-distribution} & \(10\times5\) & 16.89 & 11.33 & 11.13 \\
         & \(20\times5\) & 10.24 & 6.36 & 6.41 \\
        \midrule
        \multirow{3}{*}{Cross-scale} & \(20\times10\) & 17.57 & 13.31 & 12.92 \\
         & \(30\times10\) & 9.49 & 6.29 & 5.93 \\
         & \(40\times10\) & 6.93 & 4.19 & 3.99 \\
        \bottomrule
    \end{tabular}
    \caption{Greedy relative gaps (\%) on SD2 for ReSched and GGCR trained with supervision from trajectories generated before or after fine-tuning ReSched with PIPS. The cross-scale tests use models trained on SD2 \(10\times5\).}
    \label{tab:distribution-shift}
\end{table}

\FloatBarrier
\section{Theoretical Results}
\label{sec:theoretical-results}

\subsection{Definitions and Organization}
\label{sec:notation-and-organization}

\subsubsection{Definitions}
\label{sec:notation}

We recall some standard definitions and notation. For a finite set $I$, its cardinality is denoted by $|I|$, and
$\mathbb{R}^{I}$ denotes the space of real vectors indexed by $I$. For a
positive integer $n$, we write
$$
[n]:=\{1,\ldots,n\}.
$$
The indicator of an event $E$ is denoted by $\ind\{E\}$. The probability
simplex over a finite set $I$ is
$$
\Delta_I
:=
\left\{
p\in\mathbb{R}^{I}:
p_i\ge 0\ \text{for all }i\in I,\ 
\sum_{i\in I}p_i=1
\right\}.
$$
For $p\in(0,1)$, let $\operatorname{Ber}(p)$ denote the Bernoulli distribution
on $\{0,1\}$ that assigns probability $p$ to $1$ and probability $1-p$ to $0$.
For $p,q\in\Delta_I$, the Kullback--Leibler divergence from $p$ to $q$ is
$$
\KL(p\Vert q)
:=
\sum_{i\in I}p_i\log\frac{p_i}{q_i}.
$$
In particular, for $p,q\in(0,1)$,
$$
\KL
\bigl(
\operatorname{Ber}(p)
\Vert
\operatorname{Ber}(q)
\bigr)
=
p\log\frac{p}{q}
+
(1-p)\log\frac{1-p}{1-q}.
$$
The logistic function is denoted by
$$
\sigma(z):=\frac{e^z}{1+e^z},
\qquad z\in\mathbb{R},
$$
and its inverse is
$$
\logit(p)
:=
\log\frac{p}{1-p},
\qquad p\in(0,1).
$$

We will also introduce notation for the asymptotic behavior of functions as
their argument tends to zero.
\begin{definition}[Asymptotic notation]
\label{def:asymptotic-notation}
Let $f$ and $g$ be nonnegative real-valued functions defined on
$(0,\varepsilon_0)$ for some $\varepsilon_0>0$, and suppose that $g(q)>0$ for
all sufficiently small $q>0$. We use the following definitions:
\begin{enumerate}
  \item $f(q)=O(g(q))$ as $q\downarrow 0$ if there exist $M>0$ and
  $\varepsilon\in(0,\varepsilon_0)$ such that
  $$
  f(q)\le M g(q)
  \qquad
  \text{for every }q\in(0,\varepsilon).
  $$

  \item $f(q)=\Omega(g(q))$ as $q\downarrow 0$ if there exist $m>0$ and
  $\varepsilon\in(0,\varepsilon_0)$ such that
  $$
  f(q)\ge m g(q)
  \qquad
  \text{for every }q\in(0,\varepsilon).
  $$

  \item $f(q)=\Theta(g(q))$ as $q\downarrow 0$ if
  $$
  f(q)=O(g(q))
  \quad\text{and}\quad
  f(q)=\Omega(g(q))
  $$
  as $q\downarrow 0$.
\end{enumerate}
\end{definition}

We write
$$
f(q)\ge \exp\bigl(\Omega(g(q))\bigr)
$$
if there exist $c,C,\varepsilon>0$ such that
$$
f(q)\ge C\bigl(e^{c g(q)}-1\bigr)
\qquad
\text{for every }q\in(0,\varepsilon).
$$
We write
$$
f(q)=\exp\bigl(\Theta(g(q))\bigr)
$$
if $f(q)>0$ for all sufficiently small $q$ and
$$
\log f(q)=\Theta(g(q)).
$$
\subsubsection{Preliminaries}
The following identities will be used repeatedly.
\begin{lemma}[Logistic and softmax identities]
\label{lem:logistic-softmax-identities}
The following statements hold.
\begin{enumerate}
  \item If $q=\sigma(y)$, then
  \begin{equation}
    \frac{dq}{dy}=q(1-q).
    \label{eq:logistic-derivative}
  \end{equation}

  \item Let $I$ be a finite set and let
  \begin{equation}
    \pi_i(z)
    :=
    \frac{e^{z_i}}{\sum_{j\in I}e^{z_j}},
    \qquad i\in I,
    \label{eq:softmax-definition}
  \end{equation}
  be the softmax distribution associated with $z\in\mathbb{R}^{I}$. Then
  \begin{equation}
    \frac{\partial\pi_i}{\partial z_j}
    =
    \pi_i
    \bigl(
    \ind\{i=j\}-\pi_j
    \bigr).
    \label{eq:softmax-derivative}
  \end{equation}
  Consequently, along any differentiable logit trajectory $z(t)$,
  \begin{equation}
    \dot{\pi}_i
    =
    \pi_i
    \left(
    \dot z_i-\sum_{j\in I}\pi_j\dot z_j
    \right).
    \label{eq:softmax-trajectory}
  \end{equation}

  \item Let $\rho\in(0,1)$ and write $p=\sigma(z)$. Then
  \begin{equation}
    \frac{d}{dz}
    \KL
    \bigl(
    \operatorname{Ber}(\rho)
    \Vert
    \operatorname{Ber}(\sigma(z))
    \bigr)
    =p-\rho.
    \label{eq:forward-kl-derivative}
  \end{equation}
\end{enumerate}
\end{lemma}

\begin{proof}
To prove~\eqref{eq:logistic-derivative}, direct differentiation gives
\begin{equation}
  \frac{dq}{dy}
  =
  \frac{e^y}{(1+e^y)^2}
  =
  \frac{e^y}{1+e^y}\frac{1}{1+e^y}
  =q(1-q).
\end{equation}

For~\eqref{eq:softmax-derivative}, the quotient rule yields
\begin{align}
  \frac{\partial\pi_i}{\partial z_j}
  &=\frac{
    \ind\{i=j\}e^{z_i}\sum_{k\in I}e^{z_k}
    -e^{z_i}e^{z_j}
  }{
    \left(\sum_{k\in I}e^{z_k}\right)^2
  }\\
  &=\pi_i\bigl(\ind\{i=j\}-\pi_j\bigr).
\end{align}
Equation~\eqref{eq:softmax-trajectory} then follows from the chain rule.

To prove~\eqref{eq:forward-kl-derivative}, expand the Bernoulli KL divergence
as
\begin{equation}
  \KL
  \bigl(
  \operatorname{Ber}(\rho)
  \Vert
  \operatorname{Ber}(p)
  \bigr)
  =
  \rho\log\frac{\rho}{p}
  +(1-\rho)\log\frac{1-\rho}{1-p}.
\end{equation}
Differentiating with respect to $p$ gives
\begin{equation}
  -\frac{\rho}{p}+\frac{1-\rho}{1-p}
  =\frac{p-\rho}{p(1-p)}.
\end{equation}
Since $dp/dz=p(1-p)$ by~\eqref{eq:logistic-derivative}, the chain rule
proves~\eqref{eq:forward-kl-derivative}.
\end{proof}
\subsubsection{A two-stage model for the construction MDP}\label{app:sec:two-stage-model}
For analytical convenience, we reduce the general construction MDP to a simplified two-stage model. Consider a construction state $s_0$ with feasible action set $\mathcal{A}(s_0)$. The potential gap partitions the feasible actions into
\begin{equation}
    \mathcal{A}^{\star}(s_0)
    :=
    \left\{
        a\in\mathcal{A}(s_0):
        \Delta(s_0,a)=0
    \right\},
    \qquad
    \mathcal{A}^{+}(s_0)
    :=
    \left\{
        a\in\mathcal{A}(s_0):
        \Delta(s_0,a)>0
    \right\}.
    \label{app:eq:action-partition}
\end{equation}
Actions in $\mathcal{A}^{\star}(s_0)$ attain the smallest potential value among the successors of $s_0$, whereas actions in $\mathcal{A}^{+}(s_0)$ increase the potential value. Both sets at state $s_0$ are assumed to be nonempty. 

The first stage retains only this distinction between the two action classes. Let $L$ denote the event that the policy selects an action in $\mathcal{A}^{\star}(s_0)$, and let $R$ denote the event that it selects an action in $\mathcal{A}^+(s_0)$. The corresponding probabilities are 
\begin{equation*}
    \xi:=\sum_{a\in\mathcal{A}^{\star}(s_0)} \pi_{\theta}(a\mid s_0),\qquad 1-\xi:=\sum_{a\in\mathcal{A}^+(s_0)} \pi_{\theta}(a\mid s_0).
\end{equation*}

Conditional on selecting $C\in\{L,R\}$, the second stage collects all subsequent decisions into a finite set $\mathcal{A}_C$ of complete continuations. Each $i\in\mathcal{A}_C$ represents a rollout from the successor state reached after selecting $C$ to a complete schedule. Let $\pi_i^C$ denote the conditional probability of continuation $i$, given that branch $C$ is selected. We write $\pi^C
    :=
    \bigl(\pi_i^C\bigr)_{i\in\mathcal{A}_C}
    \in\Delta_{\mathcal{A}_C}$. 
For $i\in\mathcal{A}_L$ and $j\in\mathcal{A}_R$, let $\ell_i$ and $m_j$ denote the trajectory-level rewards associated with the complete schedules produced by the corresponding continuations. We adopt the maximization convention, so these rewards are the negative objective values of the resulting schedules.

The conditional expected rewards following $L$ and $R$ are therefore
\begin{equation}
    V_L(\pi^L)
    :=
    \sum_{i\in\mathcal{A}_L}
    \pi_i^L \ell_i,
    \qquad
    V_R(\pi^R)
    :=
    \sum_{j\in\mathcal{A}_R}
    \pi_j^R m_j.
    \label{app:eq:branch-values}
\end{equation}
Combining the two branches gives the expected return
\begin{equation}
    V(\xi,\pi^L,\pi^R)
    :=
    \xi V_L(\pi^L)
    +
    (1-\xi)V_R(\pi^R).
    \label{app:eq:two-stage-objective}
\end{equation}

The model summarizes the intermediate decisions by the conditional distributions over complete continuations. This allows the analysis to focus on the interaction between the probability of selecting a local action and the probability of obtaining a favorable continuation, without accounting for all dependencies in the original construction MDP.

\subsubsection{Organization}
\label{sec:organization}
The remainder of this section is organized as follows.
Section~\ref{sec:binary-model} specializes the two-stage model to a binary
setting and compares the continuous-time and discrete-time dynamics of PG and
PIPS through their hitting times.
Section~\ref{sec:multi-action-model} extends the analysis of the expected
return to finite continuation action sets and proves an exponential lower
bound under persistent branch value dominance, meaning that the value of the
right branch remains uniformly above the conditional value of the actions in
$\mathcal{B}$ until the target probability is reached.
Section~\ref{sec:persistent-dominance-static-conditions} gives static
sufficient conditions, stated in terms of rewards and initial conditional
distributions, that guarantee such dominance throughout the relevant time
interval.

\paragraph{Relation to Theorem~1 in the main paper.}
Theorem~1 in the main paper is a concise restatement of
Theorem~\ref{thm:binary-separation} below. In particular,
the quantity $q_0$ in Theorem~1 corresponds to the initial
conditional probability $q(0)=p(0)=q_0$ assigned to the
locally optimal action $a^\star$ in the binary two-stage model,
and the target probability level $\bar q$ satisfies
condition~\eqref{eq:comparison-level}. The two
continuous-time conclusions in Theorem~1 follow from
Theorem~\ref{thm:expected-return-hitting-time} together with
Corollary~\ref{cor:larger-fixed-threshold} for policy gradient
and from Theorem~\ref{thm:forward-kl-hitting-time} for PIPS.
The corresponding discrete-time conclusions follow from
Theorems~\ref{thm:discrete-pg-lower-bound}
and~\ref{thm:discrete-pips-hitting-bound}, respectively.
Together, these results establish
Theorem~\ref{thm:binary-separation} and hence prove
Theorem~1 of the main paper. Beyond this proof,
Theorem~\ref{thm:multi-action-hitting-time} further extends
the exponential lower bound for policy gradient to finite
continuation action sets, and
Theorem~\ref{thm:persistent-dominance-from-initial-data}
provides static sufficient conditions for the branch value
dominance required by
Theorem~\ref{thm:multi-action-hitting-time}.

\subsection{Binary Two-Stage Model}
\label{sec:binary-model}

\subsubsection{Mathematical model, assumptions, and main result}
\label{sec:binary-main-result}

The following binary specialization provides a minimal setting for analyzing how the probability of entering a branch affects
the evolution of its conditional continuation probability.

\begin{definition}[Binary two-stage model]
\label{def:binary-two-stage-model}
At the first stage, the model selects $L$ with probability $\xi\in(0,1)$ and
$R$ with probability $1-\xi$. Conditional on selecting $L$, it selects
$a^\star$ with probability $q\in(0,1)$ and $b$ with probability $1-q$, and
branch $R$ terminates immediately. The trajectory-level rewards are
$r(L,a^\star)=r_1$, $r(L,b)=r_2$, and $r(R)=r_3$. The probabilities are
parameterized by $\xi=\sigma(x)$ and $q=\sigma(y)$ for $x,y\in\mathbb{R}$.
The initial point is $(\xi_0,q_0)\in(0,1)^2$, with corresponding logits
$x_0:=\logit(\xi_0)$ and $y_0:=\logit(q_0)$. Equivalently,
$\xi_0=\sigma(x_0)$ and $q_0=\sigma(y_0)$.
\end{definition}
\begin{remark}
The model in Definition~\ref{def:binary-two-stage-model} is a binary specialization of the two-stage model introduced in Section~\ref{app:sec:two-stage-model}. The continuation set following $L$ is restricted to $\mathcal{A}_L=\{a^\star,b\}$,
where $a^\star$ denotes an optimal continuation and $b$ denotes a nonoptimal continuation. Their conditional probabilities are $q$ and $1-q$, respectively. The continuations following $R$ are represented by a single outcome, so that $\mathcal{A}_R=\{a^R\}$.
Setting $\ell_{a^\star}=r_1$, $\ell_b=r_2$, and $m_{a^R}=r_3$ gives
$V_L(q)=q r_1+(1-q)r_2$ and $V_R=r_3$, which yields the expected return
in~\eqref{eq:binary-expected-return}.
\end{remark}
The analysis is carried out under the following reward ordering and
initialization condition.
\begin{assumption}[Rewards and initialization]
\label{ass:rewards-and-initialization}
The following conditions hold.
\begin{enumerate}
  \item The rewards satisfy
  \begin{equation}
    r_1>r_3>r_2.
    \label{eq:reward-ordering}
  \end{equation}

  \item Set $d_1:=r_1-r_2$, $d_2:=r_3-r_2$, and
  $q^\dagger:=d_2/(2d_1)$. The initial probabilities $(\xi_0,q_0)$ satisfy
  \begin{equation}
    0<\xi_0\le\bar\xi<1,
    \qquad
    0<q_0<q^\dagger,
    \label{eq:initial-probability-assumption}
  \end{equation}
  where $\xi_0$ and $\bar\xi$ are independent of $q_0$.
\end{enumerate}
\end{assumption}

Define the tipping probability $Q^\star:=d_2/d_1$. Assumption~\ref{ass:rewards-and-initialization}
implies $d_1>d_2>0$, $Q^\star\in(0,1)$,
$q^\dagger=Q^\star/2$, and $0<q_0<q^\dagger<Q^\star$. The expected return can
then be written as
\begin{equation}
  V(\xi,q)
  :=\xi\bigl(qr_1+(1-q)r_2\bigr)+(1-\xi)r_3
  =r_3+d_1\xi(q-Q^\star).
\label{eq:binary-expected-return}
\end{equation}
Thus, $Q^\star$ is the unique continuation probability at which branches $L$
and $R$ have equal conditional expected rewards. That is, branch $L$ has a
lower conditional expected reward than branch $R$ when $q<Q^\star$, and branch
$R$ is therefore preferable.

\begin{remark}[Interpretation of Assumption~\ref{ass:rewards-and-initialization}]
The reward ordering $r_1>r_3>r_2$
captures the distinction between the best continuation available after a local action and its expected return under the current policy. Branch $L$ admits the optimal continuation with reward $r_1$, but it may also be followed by a less favorable continuation with reward $r_2$. Branch $R$ cannot attain the optimal reward $r_1$, while its reward $r_3$ may exceed that of the unfavorable continuation following $L$. Consequently, when $q$ is small, branch $L$ may have a lower conditional expected reward despite admitting the best continuation. This is a typical situation in constructive decision processes.

The condition $q_0<q^\dagger=Q^\star/2$ describes an initialization in which the optimal continuation following $L$ has small conditional probability. Such a regime is natural in a constructive MDP, since realizing an optimal complete continuation may require several subsequent decisions to be selected jointly. Since $q^{\dagger}<Q^{\star}$, the condition also places the initial point strictly below the probability at which branches $L$ and $R$ have equal conditional expected rewards.
\end{remark}

We now relate the binary model to the optimization problems underlying policy gradient (PG) and PIPS. PG maximizes the expected return. Using the logit parameterization in Definition~\ref{def:binary-two-stage-model}, the associated maximization problem is
\begin{equation}
  \max_{(x,y)\in\mathbb{R}^2}
  \widetilde V(x,y)
  :=
  V\bigl(\sigma(x),\sigma(y)\bigr)
  =
  r_3+\sigma(x)\bigl(d_1\sigma(y)-d_2\bigr).
  \label{eq:pg-problem}
\end{equation}
PIPS instead minimizes a forward KL divergence between a target distribution and the policy distribution. Let $s_c$ denote the state reached after selecting $L$. Under Assumption~\ref{ass:rewards-and-initialization}, $q_0<q^\dagger<1/2$, so the initial policy assigns more probability to $b$ than to $a^\star$. It follows that $s_c\in\mathcal{S}^{-}$. Let $\rho:=\rho_\tau(a^\star\mid s_c)\in(0,1)$ be the target probability assigned to $a^\star$ at $s_c$. At $s_c$, the policy assigns probabilities $\sigma(z)$ and $1-\sigma(z)$ to $a^\star$ and $b$, respectively. We assume that $z$ parameterizes only this distribution, so changes in $z$ do not affect the policy at other states. The term contributed by $s_c$ to the gap alignment loss in PIPS is $\zeta_c\KL\bigl(\operatorname{Ber}(\rho)\Vert\operatorname{Ber}(\sigma(z))\bigr)$, where $\zeta_c>0$ is a constant. Moreover, since $s_c\in\mathcal{S}^{-}$, the anchor loss contains no term associated with $s_c$, and all remaining terms are constant with respect to $z$. The minimization with respect to $z$ is therefore captured by
\begin{equation}
  \min_{z\in\mathbb{R}}
  \mathcal{L}_c(z)
  :=
  \KL
  \bigl(
  \operatorname{Ber}(\rho)
  \Vert
  \operatorname{Ber}(\sigma(z))
  \bigr).
  \label{eq:kl-problem}
\end{equation}

For PG, let $\eta_{\mathrm{pg}}>0$ denote the step size. The continuous-time
gradient flow starts from $(x_0,y_0)$ and satisfies
\begin{equation}
  \begin{alignedat}{2}
    \dot x
    &=
    \eta_{\mathrm{pg}}
    \frac{\partial\widetilde V}{\partial x}
    (x,y),
    &\qquad x(0)&=x_0,\\
    \dot y
    &=
    \eta_{\mathrm{pg}}
    \frac{\partial\widetilde V}{\partial y}
    (x,y),
    &\qquad y(0)&=y_0.
  \end{alignedat}
  \label{eq:pg-gradient-flow-definition}
\end{equation}
The probability trajectories induced by this flow are
$\xi(t):=\sigma(x(t))$ and $q(t):=\sigma(y(t))$.

For PIPS, let $\eta_{\mathrm{pips}}>0$ denote the step size and set $z_0:=y_0$.
The induced probability trajectory is $p(t):=\sigma(z(t))$, which gives
$p(0)=q_0$. The continuous-time gradient flow satisfies
\begin{equation}
  \dot z
  =-\eta_{\mathrm{pips}}\mathcal{L}_c'(z)
  =\eta_{\mathrm{pips}}(\rho-p),
  \qquad
  z(0)=z_0.
  \label{eq:pips-gradient-flow-definition}
\end{equation}

The discrete-time PG iteration starts from $(x_0,y_0)$ and is given by
\begin{equation}
  \begin{aligned}
    x_{k+1}
    &=
    x_k
    +
    \eta_{\mathrm{pg}}
    \frac{\partial\widetilde V}{\partial x}
    (x_k,y_k),\\
    y_{k+1}
    &=
    y_k
    +
    \eta_{\mathrm{pg}}
    \frac{\partial\widetilde V}{\partial y}
    (x_k,y_k).
  \end{aligned}
  \label{eq:pg-exact-gradient-iterations}
\end{equation}
The associated probability iterates are $\xi_k:=\sigma(x_k)$ and
$q_k:=\sigma(y_k)$. 

The discrete-time PIPS iteration starts from $z_0=y_0$. With
$p_k:=\sigma(z_k)$, it is given by
\begin{equation}
  z_{k+1}
  =z_k-\eta_{\mathrm{pips}}\mathcal{L}_c'(z_k)
  =z_k+\eta_{\mathrm{pips}}(\rho-p_k).
  \label{eq:pips-exact-gradient-iteration}
\end{equation}

The analysis concerns the time or the number of iterations required for these dynamics to increase the probability assigned to the locally optimal continuation $a^{\star}$ from $q_0$ to a prescribed target probability level. This motivates the following definition.
\begin{definition}[Hitting times and hitting iterations]
\label{def:hitting-times}
For a target probability $\widehat q>q_0$, define
\begin{equation}
  \begin{aligned}
    T_{\mathrm{PG}}(\widehat q)
    &:=
    \inf
    \left\{
    t\ge 0:
    q(t)\ge\widehat q
    \right\},\\
    T_{\mathrm{PIPS}}(\widehat q)
    &:=
    \inf
    \left\{
    t\ge 0:
    p(t)\ge\widehat q
    \right\},
  \end{aligned}
  \label{eq:continuous-hitting-times}
\end{equation}
and
\begin{equation}
  \begin{aligned}
    N_{\mathrm{PG}}(\widehat q)
    &:=
    \inf
    \left\{
    k\ge 0:
    q_k\ge\widehat q
    \right\},\\
    N_{\mathrm{PIPS}}(\widehat q)
    &:=
    \inf
    \left\{
    k\ge 0:
    p_k\ge\widehat q
    \right\}.
  \end{aligned}
  \label{eq:discrete-hitting-iterations}
\end{equation}
The infimum of the empty set is $+\infty$.
\end{definition}

The following theorem is the main result of this subsection
and is the formal version of Theorem~1 in the main paper.
\begin{theorem}[Hitting times for the binary dynamics]
\label{thm:binary-separation}
Suppose that Assumption~\ref{ass:rewards-and-initialization} holds and that
\begin{equation}
  q^\dagger<Q^\star<\bar q<\rho<1,
  \label{eq:comparison-level}
\end{equation}
where $q^\dagger:=d_2/(2d_1)$,
$Q^\star:=d_2/d_1$, and
$\rho:=\rho_\tau(a^\star\mid s_c)$ denotes the probability
assigned to $a^\star$ by the target distribution used in PIPS
at the state $s_c$ reached after selecting $L$.
As $q_0\downarrow0$, the time required for the PG probability $q(t)$ to reach
$\bar q$ grows at least exponentially in $1/q_0$, whereas the time required
for the PIPS probability $p(t)$ to reach $\bar q$ grows logarithmically in
$1/q_0$. More precisely, the continuous-time hitting times satisfy
\begin{equation}
  \begin{aligned}
    T_{\mathrm{PG}}(\bar q)
    &\ge
    \exp
    \left(
    \Omega\left(\frac{1}{q_0}\right)
    \right),
    &\qquad
    T_{\mathrm{PIPS}}(\bar q)
    &=
    \Theta
    \left(
    \log\frac{1}{q_0}
    \right),
  \end{aligned}
  \label{eq:continuous-binary-separation}
\end{equation}
whereas the corresponding discrete-time hitting iterations satisfy
\begin{equation}
  \begin{aligned}
    N_{\mathrm{PG}}(\bar q)
    &\ge
    \exp
    \left(
    \Omega\left(\frac{1}{q_0}\right)
    \right),
    &\qquad
    N_{\mathrm{PIPS}}(\bar q)
    &=
    \Theta
    \left(
    \log\frac{1}{q_0}
    \right).
  \end{aligned}
  \label{eq:discrete-binary-separation}
\end{equation}
\end{theorem}

The continuous-time bounds are established in
Section~\ref{sec:continuous-time-analysis}. Their discrete-time counterparts
are established in Section~\ref{sec:discrete-time-analysis}. More precisely,
Corollary~\ref{cor:larger-fixed-threshold} gives the continuous-time lower
bound for PG, while Theorem~\ref{thm:forward-kl-hitting-time} gives the
continuous-time bound for PIPS. Theorem~\ref{thm:discrete-pg-lower-bound}
gives the discrete-time lower bound for PG, while
Theorem~\ref{thm:discrete-pips-hitting-bound} gives the discrete-time bound
for PIPS. Together, these results establish Theorem~\ref{thm:binary-separation}.

\subsubsection{Continuous-time analysis}
\label{sec:continuous-time-analysis}

We first derive the gradient flow associated with problem~\eqref{eq:pg-problem}.

\begin{proposition}[Expected-return gradient flow]
\label{prop:expected-return-gradient-flow}
Gradient ascent for problem~\eqref{eq:pg-problem} satisfies
\begin{equation}
  \begin{aligned}
    \dot x
    &=
    \eta_{\mathrm{pg}}
    \xi(1-\xi)
    (d_1q-d_2),\\
    \dot y
    &=
    \eta_{\mathrm{pg}}
    d_1\xi q(1-q).
  \end{aligned}
  \label{eq:pg-logit-dynamics}
\end{equation}
The induced probability dynamics are
\begin{equation}
  \begin{aligned}
    \dot\xi
    &=
    \eta_{\mathrm{pg}}
    \bigl[\xi(1-\xi)\bigr]^2
    (d_1q-d_2),\\
    \dot q
    &=
    \eta_{\mathrm{pg}}
    d_1\xi
    \bigl[q(1-q)\bigr]^2.
  \end{aligned}
  \label{eq:pg-probability-dynamics}
\end{equation}
For every initial point $(\xi_0,q_0)\in(0,1)^2$, the probability system in
equation~\eqref{eq:pg-probability-dynamics} has a unique global solution
satisfying
\begin{equation}
  \xi(t),q(t)\in(0,1)
  \qquad
  \text{for all }t\ge 0.
  \label{eq:pg-global-solution-range}
\end{equation}
Moreover, $q$ is strictly increasing, and $\xi$ is strictly decreasing
whenever $q<Q^\star$.
\end{proposition}

\begin{proof}
Equation~\eqref{eq:binary-expected-return} gives
\begin{equation}
  \frac{\partial V}{\partial\xi}=d_1q-d_2,
  \qquad
  \frac{\partial V}{\partial q}=d_1\xi.
\end{equation}
Applying the chain rule and~\eqref{eq:logistic-derivative}, we obtain
\begin{align}
  \frac{\partial\widetilde V}{\partial x}
  &=(d_1q-d_2)\xi(1-\xi),\\
  \frac{\partial\widetilde V}{\partial y}
  &=d_1\xi q(1-q).
\end{align}
Substitution into~\eqref{eq:pg-gradient-flow-definition} proves
\eqref{eq:pg-logit-dynamics}. A further application of
\eqref{eq:logistic-derivative} gives~\eqref{eq:pg-probability-dynamics}.

The logit vector field in~\eqref{eq:pg-logit-dynamics} is smooth and bounded.
It therefore has a unique global solution, and finite logits imply
\eqref{eq:pg-global-solution-range}. Since $d_1>0$ and
$\xi,q\in(0,1)$, the second equation in~\eqref{eq:pg-probability-dynamics}
gives $\dot q>0$. If $q<Q^\star=d_2/d_1$, then $d_1q-d_2<0$, and the first
equation gives $\dot\xi<0$.
\end{proof}

Proposition~\ref{prop:expected-return-gradient-flow} shows that $\xi$ decreases
before $q$ reaches $Q^\star$. Since $\dot q$ is proportional to $\xi$, the
decreasing probability $\xi$ of entering $L$ slows the increase of $q$.

\begin{theorem}[Expected-return hitting time]
\label{thm:expected-return-hitting-time}
Suppose that Assumption~\ref{ass:rewards-and-initialization} holds. For
$q\in(0,1)$, define
\begin{equation}
  H(q)
  :=
  -\frac{1}{q}
  +
  \frac{1}{1-q}
  +
  2\log\frac{q}{1-q},
  \qquad
  U^\dagger
  :=
  \frac{H(q^\dagger)-H(q_0)}{d_1},
  \label{eq:h-function-and-u-dagger}
\end{equation}
and
\begin{equation}
  \kappa_{\mathrm{dec}}
  :=
  \frac{d_2}{2}(1-\bar\xi),
  \qquad
  o_0
  :=
  \frac{\xi_0}{1-\xi_0}.
  \label{eq:kappa-dec-and-o0}
\end{equation}
Then the time required by the PG flow to reach $q^\dagger$ satisfies the
two-sided estimate
\begin{equation}
  \frac{1}{\eta_{\mathrm{pg}}}
  \left[
    U^\dagger+
    \frac{e^{\kappa_{\mathrm{dec}}U^\dagger}-1}
    {\kappa_{\mathrm{dec}}o_0}
  \right]
  \le T_{\mathrm{PG}}(q^\dagger)
  \le
  \frac{1}{\eta_{\mathrm{pg}}}
  \left[
    U^\dagger+
    \frac{e^{d_2U^\dagger}-1}{d_2o_0}
  \right].
  \label{eq:pg-hitting-time-bounds}
\end{equation}
In particular, as $q_0\downarrow0$,
\begin{equation}
  U^\dagger
  =
  \frac{1}{d_1q_0}
  +
  O
  \left(
  \log\frac{1}{q_0}
  \right),
  \qquad
  T_{\mathrm{PG}}(q^\dagger)
  =
  \exp
  \left(
  \Theta\left(\frac{1}{q_0}\right)
  \right).
  \label{eq:pg-hitting-time-asymptotics}
\end{equation}
\end{theorem}

\begin{proof}
Introduce the effective time accumulated on the left branch,
\begin{equation}
  U(t):=\eta_{\mathrm{pg}}\int_0^t\xi(s)\,ds.
  \label{eq:pg-effective-time}
\end{equation}
Because $\xi(t)\in(0,1)$ at every finite time,
$\dot U(t)=\eta_{\mathrm{pg}}\xi(t)>0$. Hence $U$ is strictly increasing on
every finite interval and can be used as a new time coordinate. The change
of variables leads to a system in the effective time coordinate. We denote
its solution by $q(U)$ and $x(U)$, with $q(0)=q_0$ and $x(0)=x_0$, and set
$\xi(U)=\sigma(x(U))$. Dividing the second equation
in~\eqref{eq:pg-probability-dynamics} by $\dot U$ gives
\begin{equation}
  \frac{dq}{dU}=d_1q^2(1-q)^2.
  \label{eq:pg-effective-q-flow}
\end{equation}
Direct differentiation of $H$ yields
\begin{equation}
  H'(q)
  =
  \frac{1}{q^2}
  +\frac{1}{(1-q)^2}
  +\frac{2}{q}
  +\frac{2}{1-q}
  =\frac{1}{q^2(1-q)^2}.
  \label{eq:pg-h-derivative}
\end{equation}
It follows from~\eqref{eq:pg-effective-q-flow} and
\eqref{eq:pg-h-derivative} that
\begin{equation}
  H(q(U))=H(q_0)+d_1U.
  \label{eq:pg-h-linear-effective-time}
\end{equation}
Since $d_1>0$ and $q(U)\in(0,1)$,
\eqref{eq:pg-effective-q-flow} shows that $q(U)$ is strictly increasing.
Moreover, \eqref{eq:pg-h-derivative} shows that $H$ is strictly increasing
on $(0,1)$. Applying $H$ to both sides of $q(U)=q^\dagger$ and using
\eqref{eq:pg-h-linear-effective-time}, this condition is equivalent to
\begin{equation}
  H(q_0)+d_1U=H(q^\dagger).
\end{equation}
Its unique solution is $U=U^\dagger$, where $U^\dagger$ is defined in
\eqref{eq:h-function-and-u-dagger}. Thus,
$q(U)<q^\dagger$ for $U<U^\dagger$ and
$q(U^\dagger)=q^\dagger$.

Dividing the first equation in~\eqref{eq:pg-logit-dynamics} by $\dot U$
gives the evolution of $x$ in the effective time coordinate:
\begin{equation}
  \frac{dx}{dU}=-(1-\xi)(d_2-d_1q).
  \label{eq:pg-effective-x-flow}
\end{equation}
For $0\le U\le U^\dagger$, the monotonicity of $q(U)$ implies
$q_0\le q(U)\le q^\dagger$. Consequently,
\begin{equation}
  \frac{d_2}{2}
  =d_2-d_1q^\dagger
  \le d_2-d_1q(U)
  \le d_2.
  \label{eq:pg-reward-drift-range}
\end{equation}
Moreover, \eqref{eq:pg-effective-x-flow} and
\eqref{eq:pg-reward-drift-range} show that $x$, and hence
$\xi=\sigma(x)$, is nonincreasing on this interval. Thus
$\xi(U)\le\xi_0\le\bar\xi$, and
\begin{equation}
  -d_2
  \le\frac{dx}{dU}
  \le-\kappa_{\mathrm{dec}},
  \qquad
  x_0-d_2U
  \le x(U)
  \le x_0-\kappa_{\mathrm{dec}}U.
  \label{eq:pg-effective-x-bounds}
\end{equation}

Define $t(U)$ on $[0,U^\dagger]$ by $t(0)=0$ and
\begin{equation}
  \frac{dt}{dU}
  =\frac{1}{\eta_{\mathrm{pg}}\xi(U)}
  =\frac{1+e^{-x(U)}}{\eta_{\mathrm{pg}}}.
  \label{eq:pg-time-conversion}
\end{equation}
Here we used $\xi(U)=\sigma(x(U))$ and $e^{x_0}=o_0$.
The two bounds in~\eqref{eq:pg-effective-x-bounds} therefore give
\begin{equation}
  \frac{1}{\eta_{\mathrm{pg}}}
  \left(1+\frac{e^{\kappa_{\mathrm{dec}}U}}{o_0}\right)
  \le
  \frac{dt}{dU}
  \le
  \frac{1}{\eta_{\mathrm{pg}}}
  \left(1+\frac{e^{d_2U}}{o_0}\right).
\end{equation}
Integrating the lower inequality over $[0,U^\dagger]$ yields
\begin{align}
  t(U^\dagger)
  &=\int_0^{U^\dagger}\frac{dt}{dU}\,dU\\
  &\ge
  \frac{1}{\eta_{\mathrm{pg}}}
  \int_0^{U^\dagger}
  \left(1+\frac{e^{\kappa_{\mathrm{dec}}U}}{o_0}\right)dU\\
  &=
  \frac{1}{\eta_{\mathrm{pg}}}
  \left[
  U^\dagger
  +\frac{e^{\kappa_{\mathrm{dec}}U^\dagger}-1}
  {\kappa_{\mathrm{dec}}o_0}
  \right].
\end{align}
Similarly, integration of the upper inequality gives
\begin{align}
  t(U^\dagger)
  &\le
  \frac{1}{\eta_{\mathrm{pg}}}
  \int_0^{U^\dagger}
  \left(1+\frac{e^{d_2U}}{o_0}\right)dU\\
  &=
  \frac{1}{\eta_{\mathrm{pg}}}
  \left[
  U^\dagger
  +\frac{e^{d_2U^\dagger}-1}{d_2o_0}
  \right].
\end{align}
In particular, $t(U^\dagger)$ is finite. Since
$dt/dU>0$, the map $U\mapsto t(U)$ is strictly increasing and has an
inverse $U(t)$ on $[0,t(U^\dagger)]$. Define $\widetilde q(t):=q(U(t))$ and $\widetilde x(t):=x(U(t))$. The equations~\eqref{eq:pg-effective-q-flow} and
\eqref{eq:pg-effective-x-flow} in the effective time coordinate, together
with~\eqref{eq:pg-time-conversion}, show that
$(\widetilde q(t),\widetilde x(t))$ satisfies the original logit system
with the prescribed initial point. By uniqueness, it coincides with the
original trajectory. For $t<t(U^\dagger)$, the strict monotonicity of $t(U)$ implies
$U(t)<U^\dagger$, and therefore
$\widetilde q(t)=q(U(t))<q^\dagger$. At $t=t(U^\dagger)$, we have
$\widetilde q(t(U^\dagger))=q(U^\dagger)=q^\dagger$. Since the reconstructed trajectory coincides with the original trajectory,
the preceding two relations show that its first hitting time of $q^\dagger$
is $t(U^\dagger)$, that is,
$t(U^\dagger)=T_{\mathrm{PG}}(q^\dagger)$. Substitution into the preceding
two bounds proves~\eqref{eq:pg-hitting-time-bounds}.

Finally, the definition of $H$ gives
\begin{equation}
  H(q_0)
  =-\frac{1}{q_0}+2\log q_0+O(1)
  \qquad\text{as }q_0\downarrow0.
\end{equation}
Recalling the definition of $U^\dagger$ in
\eqref{eq:h-function-and-u-dagger}, and noting that $q^\dagger$ is
independent of $q_0$, we obtain
\begin{equation}
  U^\dagger
  =\frac{1}{d_1q_0}
  +\frac{2}{d_1}\log\frac{1}{q_0}
  +O(1).
  \label{eq:pg-u-dagger-asymptotic}
\end{equation}
This proves the first relation in~\eqref{eq:pg-hitting-time-asymptotics}.
The logarithms of the lower and upper bounds in
\eqref{eq:pg-hitting-time-bounds} are, respectively,
$\kappa_{\mathrm{dec}}U^\dagger+O(1)$ and
$d_2U^\dagger+O(\log U^\dagger)$. Both are
$\Theta(1/q_0)$, which proves the second relation.
\end{proof}

The lower bound extends to every larger target level.

\begin{corollary}
\label{cor:larger-fixed-threshold}
For every target level $\bar q\in[q^\dagger,1)$,
\begin{equation}
  T_{\mathrm{PG}}(\bar q)
  \ge
  T_{\mathrm{PG}}(q^\dagger)
  \ge
  \frac{1}{\eta_{\mathrm{pg}}}
  \left[
  U^\dagger
  +
  \frac{
  e^{\kappa_{\mathrm{dec}}U^\dagger}-1
  }{
  \kappa_{\mathrm{dec}}o_0
  }
  \right].
  \label{eq:larger-threshold-lower-bound}
\end{equation}
Consequently, the time required for $q(t)$ to reach the tipping probability $Q^{\star}$, or any larger target probability, is at least $\exp\left(\Omega\left(1/q_0\right)\right)$.

\end{corollary}

We next consider the gradient flow associated with problem~\eqref{eq:kl-problem}.

\begin{proposition}[Forward-KL gradient flow]
\label{prop:forward-kl-gradient-flow}
Let $p(t):=\sigma(z(t))$ denote the probability induced by $z(t)$. The gradient
flow in $z$ for problem~\eqref{eq:kl-problem} is
\begin{equation}
  \dot z
  =-\eta_{\mathrm{pips}}\mathcal{L}_c'(z)
  =\eta_{\mathrm{pips}}(\rho-p).
  \label{eq:pips-logit-dynamics}
\end{equation}
For every initial point $z_0\in\mathbb{R}$, this scalar differential equation
with $z(0)=z_0$ has a unique global solution. The induced probability
trajectory satisfies
\begin{equation}
  \dot p
  =\eta_{\mathrm{pips}}p(1-p)(\rho-p).
  \label{eq:pips-probability-dynamics}
\end{equation}
If $p(0)=q_0<\rho$, then $p(t)$ is strictly increasing and $p(t)$ converges to $\rho$ as $t\to\infty$.
\end{proposition}

\begin{proof}
Expanding the Bernoulli KL divergence gives
\begin{equation}
  \mathcal{L}_c(z)
  =
  \rho\log\frac{\rho}{p}
  +(1-\rho)\log\frac{1-\rho}{1-p}.
\end{equation}
By~\eqref{eq:forward-kl-derivative},
$\mathcal{L}_c'(z)=p-\rho$, which proves
\eqref{eq:pips-logit-dynamics}. Multiplication by
$dp/dz=p(1-p)$ gives~\eqref{eq:pips-probability-dynamics}.

The vector field in~\eqref{eq:pips-logit-dynamics} is smooth and bounded,
so the solution is unique and global. If $p<\rho$, then $\dot z>0$. The
point $p=\rho$ is an equilibrium, and uniqueness prevents a trajectory
starting below it from crossing it. Hence $p$ is strictly increasing and
bounded above by $\rho$, and therefore converges to some
$p_\infty\le\rho$. If $p_\infty<\rho$, then $\dot z$ is eventually bounded
below by a positive constant, which would imply $z(t)\to+\infty$ and
$p(t)\to1$. This contradiction shows that $p_\infty=\rho$.
\end{proof}

\begin{theorem}[Forward-KL hitting time]
\label{thm:forward-kl-hitting-time}
Suppose that $0<q_0<\bar q<\rho<1$, and define
\begin{equation}
  D(q_0,\bar q)
  :=
  \logit(\bar q)
  -
  \logit(q_0).
  \label{eq:logit-distance}
\end{equation}
Then the hitting time $T_{\mathrm{PIPS}}(\bar q)$ is finite and satisfies
\begin{equation}
  T_{\mathrm{PIPS}}(\bar q)
  =
  \frac{1}{\eta_{\mathrm{pips}}}
  \int_{q_0}^{\bar q}
  \frac{dp}{
  p(1-p)(\rho-p)
  }.
  \label{eq:pips-hitting-time-integral}
\end{equation}
Equivalently,
\begin{equation}
    T_{\mathrm{PIPS}}(\bar q)
    =
    \frac{1}{\eta_{\mathrm{pips}}}
    \Bigg[
    \frac{1}{\rho}
    \log\frac{\bar q}{q_0}
    +
    \frac{1}{1-\rho}
    \log\frac{1-\bar q}{1-q_0}
    -
    \frac{1}{\rho(1-\rho)}
    \log\frac{\rho-\bar q}{\rho-q_0}
    \Bigg].
  \label{eq:pips-hitting-time-closed-form}
\end{equation}
Moreover,
\begin{equation}
  \frac{
  D(q_0,\bar q)
  }{
  \eta_{\mathrm{pips}}\rho
  }
  \le
  T_{\mathrm{PIPS}}(\bar q)
  \le
  \frac{
  D(q_0,\bar q)
  }{
  \eta_{\mathrm{pips}}(\rho-\bar q)
  }.
  \label{eq:pips-hitting-time-bounds}
\end{equation}
In particular,
\begin{equation}
  T_{\mathrm{PIPS}}(\bar q)
  =
  \frac{1}{
  \eta_{\mathrm{pips}}\rho
  }
  \log\frac{1}{q_0}
  +
  O(1)
  =
  \Theta
  \left(
  \log\frac{1}{q_0}
  \right).
  \label{eq:pips-hitting-time-asymptotics}
\end{equation}
\end{theorem}

\begin{proof}
Proposition~\ref{prop:forward-kl-gradient-flow} shows that $p$ increases to
$\rho$, so it reaches $\bar q<\rho$ exactly once. Separating variables in
\eqref{eq:pips-probability-dynamics} gives
\eqref{eq:pips-hitting-time-integral}. The integrand is continuous and
positive on $[q_0,\bar q]$, which also proves that the hitting time is
finite. The partial-fraction identity
\begin{equation}
  \frac{1}{p(1-p)(\rho-p)}
  =
  \frac{1}{\rho p}
  -\frac{1}{(1-\rho)(1-p)}
  +\frac{1}{\rho(1-\rho)(\rho-p)}
  \label{eq:pips-partial-fractions}
\end{equation}
and direct integration yield~\eqref{eq:pips-hitting-time-closed-form}.

The two-sided estimate can also be obtained directly from the logit
dynamics. Before the hit, $p\in[q_0,\bar q]$, and hence
\begin{equation}
  \eta_{\mathrm{pips}}(\rho-\bar q)
  \le\dot z
  \le\eta_{\mathrm{pips}}\rho.
\end{equation}
The logit travels the distance $D(q_0,\bar q)$, which proves
\eqref{eq:pips-hitting-time-bounds}. Finally,
\begin{equation}
  D(q_0,\bar q)
  =
  \log\frac{1}{q_0}
  +\logit(\bar q)
  +\log(1-q_0)
  =\log\frac{1}{q_0}+O(1).
\end{equation}
The first term in~\eqref{eq:pips-hitting-time-closed-form} has coefficient
$1/(\eta_{\mathrm{pips}}\rho)$, while the remaining terms are bounded as
$q_0\downarrow0$. This proves~\eqref{eq:pips-hitting-time-asymptotics}.
\end{proof}

The difference in asymptotic order between the PG and PIPS hitting times is caused by the factors multiplying their respective logit dynamics. Under PG, the
second-stage logit gradient is multiplied by both the branch probability
$\xi$ and the logistic factor $q(1-q)$. During the same interval in which
$q$ moves toward the target probability, PG also decreases $\xi$, the
probability of entering the relevant branch. As a result, a given increment
of effective time accumulated on the left branch requires an increasing
amount of ordinary optimization time. Under PIPS, by contrast, the KL
gradient with respect to the second-stage logit is proportional to
$\rho-p$ and is multiplied by neither $\xi$ nor a logistic probability
factor. The hitting time is therefore governed only by the logit distance
from the initial probability $q_0$ to the target probability.

\subsubsection{Discrete-time analysis}
\label{sec:discrete-time-analysis}

Evaluating the derivatives in
Proposition~\ref{prop:expected-return-gradient-flow} gives the exact-gradient
iterations for problem~\eqref{eq:pg-problem}:
\begin{equation}
  \begin{aligned}
    x_{k+1}
    &=
    x_k
    +
    \eta_{\mathrm{pg}}
    \xi_k(1-\xi_k)(d_1q_k-d_2),\\
    y_{k+1}
    &=
    y_k
    +
    \eta_{\mathrm{pg}}
    d_1\xi_kq_k(1-q_k),
  \end{aligned}
  \label{eq:pg-explicit-discrete-iterations}
\end{equation}

\begin{theorem}[Discrete expected-return lower bound]
\label{thm:discrete-pg-lower-bound}
Under Assumption~\ref{ass:rewards-and-initialization}, define
\begin{equation}
  \bar o
  :=
  \frac{\bar\xi}{1-\bar\xi},
  \qquad
  \kappa_{\mathrm{dec}}
  :=
  \frac{d_2}{2}(1-\bar\xi).
  \label{eq:bar-o-and-kappa-dec}
\end{equation}
Then,
\begin{equation}
  N_{\mathrm{PG}}(q^\dagger)
  \ge
  \frac{
  \displaystyle
  \exp
  \left[
  \frac{\kappa_{\mathrm{dec}}}{d_1}
  \left(
  \frac{1}{q_0}-\frac{1}{q^\dagger}
  \right)
  \right]
  -1
  }{
  \displaystyle
  \kappa_{\mathrm{dec}}
  \eta_{\mathrm{pg}}
  \bar o
  e^{\kappa_{\mathrm{dec}}\eta_{\mathrm{pg}}\bar\xi}
  }.
  \label{eq:discrete-pg-lower-bound}
\end{equation}
Consequently, $N_{\mathrm{PG}}(q^\dagger)=\exp
  \left(\Omega\left(1/q_0\right)\right)$ as $q_0\downarrow0$.
\end{theorem}

\begin{proof}
We first show that the hitting iteration is finite. Suppose, to the contrary,
that $N_{\mathrm{PG}}(q^\dagger)=+\infty$, and define
\begin{equation}
  U_k
  :=
  \eta_{\mathrm{pg}}\sum_{j=0}^{k-1}\xi_j.
  \label{eq:discrete-pg-effective-clock}
\end{equation}
Since $d_1q_k-d_2\ge-d_2$ and $1-\xi_k\le1$,
\begin{equation}
  x_{k+1}-x_k
  \ge-\eta_{\mathrm{pg}}d_2\xi_k,
  \qquad
  x_k\ge x_0-d_2U_k.
  \label{eq:discrete-pg-x-lower-bound}
\end{equation}
Since $U_k$ is nondecreasing, suppose that
$U_k\to U_\infty<+\infty$. Then, by definition,
$\sum_{k=0}^{\infty}\xi_k=U_\infty/\eta_{\mathrm{pg}}<+\infty$.
However, \eqref{eq:discrete-pg-x-lower-bound} gives
$x_k\ge x_0-d_2U_\infty$, and thus
$\xi_k=\sigma(x_k)\ge\sigma(x_0-d_2U_\infty)>0$ for every $k$,
contradicting the convergence of $\sum_k\xi_k$.
Hence $U_k$ is unbounded and, being nondecreasing, satisfies
$U_k\to+\infty$. Before a hit,
$q_0\le q_k<q^\dagger$, because every increment of $y_k$ in
\eqref{eq:pg-explicit-discrete-iterations} is positive. It follows that
\begin{equation}
  y_{k+1}-y_k
  \ge
  \eta_{\mathrm{pg}}d_1\xi_kq_0(1-q^\dagger).
\end{equation}
Summation and $U_k\to+\infty$ imply $y_k\to+\infty$ and hence
$q_k\to1$, contradicting $q_k<q^\dagger$. Thus
$N:=N_{\mathrm{PG}}(q^\dagger)<\infty$.

We next bound from below the effective time required to reach $q^\dagger$.
Let
\begin{equation}
  r_k:=e^{y_k}=\frac{q_k}{1-q_k},
  \qquad
  r^\dagger:=\frac{q^\dagger}{1-q^\dagger},
\end{equation}
and set
$\alpha_k:=\eta_{\mathrm{pg}}d_1\xi_kq_k(1-q_k)$. The second iteration in
\eqref{eq:pg-explicit-discrete-iterations} gives
$r_{k+1}=r_ke^{\alpha_k}$. Since $1-e^{-a}\le a$ for $a\ge0$,
\begin{align}
  \frac{1}{r_k}-\frac{1}{r_{k+1}}
  &=\frac{1-e^{-\alpha_k}}{r_k}
  \le\frac{\alpha_k}{r_k}
  =\eta_{\mathrm{pg}}d_1\xi_k(1-q_k)^2
  \le\eta_{\mathrm{pg}}d_1\xi_k.
\end{align}
Summing from $k=0$ to $N-1$ and using $r_N\ge r^\dagger$ gives
\begin{equation}
  U_N
  \ge
  \frac{1}{d_1}
  \left(
  \frac{1}{q_0}-\frac{1}{q^\dagger}
  \right).
  \label{eq:discrete-pg-effective-time-lower-bound}
\end{equation}

For every $k<N$, we have $q_k<q^\dagger$. Thus $x_{k+1}<x_k$,
$\xi_k\le\xi_0\le\bar\xi$, and
\begin{equation}
  x_{k+1}-x_k
  \le
  -\kappa_{\mathrm{dec}}\eta_{\mathrm{pg}}\xi_k.
\end{equation}
Consequently,
\begin{equation}
  x_k\le x_0-\kappa_{\mathrm{dec}}U_k,
  \qquad
  \xi_k
  \le e^{x_k}
  \le\bar o e^{-\kappa_{\mathrm{dec}}U_k}.
\end{equation}
Moreover,
$U_{k+1}-U_k=\eta_{\mathrm{pg}}\xi_k
\le\eta_{\mathrm{pg}}\bar\xi$. Applying
$e^a-1\le ae^a$ for $a\ge0$, we obtain
\begin{align}
  e^{\kappa_{\mathrm{dec}}U_{k+1}}
  -e^{\kappa_{\mathrm{dec}}U_k}
  &=
  e^{\kappa_{\mathrm{dec}}U_k}
  \left(
  e^{\kappa_{\mathrm{dec}}(U_{k+1}-U_k)}-1
  \right)\\
  &\le
  \kappa_{\mathrm{dec}}\eta_{\mathrm{pg}}
  e^{\kappa_{\mathrm{dec}}\eta_{\mathrm{pg}}\bar\xi}
  e^{\kappa_{\mathrm{dec}}U_k}\xi_k\\
  &\le
  \kappa_{\mathrm{dec}}\eta_{\mathrm{pg}}\bar o
  e^{\kappa_{\mathrm{dec}}\eta_{\mathrm{pg}}\bar\xi}.
\end{align}
Summing over $0\le k<N$, using
\eqref{eq:discrete-pg-effective-time-lower-bound}, and solving for $N$
proves~\eqref{eq:discrete-pg-lower-bound}. The asserted asymptotic lower
bound follows from
$1/q_0-1/q^\dagger=1/q_0+O(1)$.
\end{proof}

Since $\bar q>q^\dagger$,
\begin{equation}
  N_{\mathrm{PG}}(\bar q)
  \ge
  N_{\mathrm{PG}}(q^\dagger),
  \label{eq:comparison-level-discrete-lower-bound}
\end{equation}
and the same exponential lower bound holds at the target probability level $\bar q$.

We now analyze the PIPS iteration in
equation~\eqref{eq:pips-exact-gradient-iteration}.

\begin{theorem}[Discrete forward-KL hitting bound]
\label{thm:discrete-pips-hitting-bound}
The hitting iteration $N_{\mathrm{PIPS}}(\bar q)$ is finite and satisfies
\begin{equation}
  \left\lceil
  \frac{
  D(q_0,\bar q)
  }{
  \eta_{\mathrm{pips}}\rho
  }
  \right\rceil
  \le
  N_{\mathrm{PIPS}}(\bar q)
  \le
  \left\lceil
  \frac{
  D(q_0,\bar q)
  }{
  \eta_{\mathrm{pips}}(\rho-\bar q)
  }
  \right\rceil.
  \label{eq:discrete-pips-hitting-bounds}
\end{equation}
Consequently, $N_{\mathrm{PIPS}}(\bar q)=\Theta\left(\log(1/q_0)\right)$ as $q_0\downarrow 0$.
\end{theorem}

\begin{proof}
At every iteration preceding the hit,
\eqref{eq:pips-exact-gradient-iteration} gives
\begin{equation}
  \eta_{\mathrm{pips}}(\rho-\bar q)
  <z_{k+1}-z_k
  \le\eta_{\mathrm{pips}}\rho.
  \label{eq:discrete-pips-increment-bounds}
\end{equation}
Let
\begin{equation}
  n
  :=
  \left\lceil
  \frac{D(q_0,\bar q)}
  {\eta_{\mathrm{pips}}(\rho-\bar q)}
  \right\rceil.
\end{equation}
If no hit occurred in the first $n$ iterations, the strict lower bound in
\eqref{eq:discrete-pips-increment-bounds} would imply
$z_n-z_0>D(q_0,\bar q)$, a contradiction. Thus the hitting iteration is
finite and does not exceed $n$. Conversely, at the hitting iteration, the
sum of the preceding increments must cover the distance $D(q_0,\bar q)$,
while each increment is at most $\eta_{\mathrm{pips}}\rho$. This proves the
lower bound in~\eqref{eq:discrete-pips-hitting-bounds}. Finally,
$D(q_0,\bar q)=\log(1/q_0)+O(1)$ by the proof of
Theorem~\ref{thm:forward-kl-hitting-time}, which proves the stated
asymptotic estimate.
\end{proof}

\subsection{Multi-Action Two-Stage Model}
\label{sec:multi-action-model}

\subsubsection{Mathematical model, assumptions, and main result}
\label{sec:multi-action-main-result}

We extend the binary model by allowing each branch to have an arbitrary finite
set of actions at the second stage.

\begin{definition}[Multi-action two-stage model]
\label{def:multi-action-two-stage-model}
At the first stage, the model selects $L$ with probability $\xi\in(0,1)$ and
$R$ with probability $1-\xi$. Conditional on selecting $L$, it chooses an
action from a finite set
$\mathcal{A}_L=\mathcal{G}\mathbin{\dot\cup}\mathcal{B}$, where the nonempty
sets $\mathcal{G}$ and $\mathcal{B}$ contain the good and bad actions,
respectively. For each
$i\in\mathcal{A}_L$, let $\ell_i\in\mathbb{R}$ denote its reward and let
$\pi_i^L:=\Pr(i\mid L)$ denote the conditional probability of selecting $i$
given $L$. Conditional on selecting $R$, the model chooses an action from a
nonempty finite set $\mathcal{A}_R$. For each $j\in\mathcal{A}_R$, let
$m_j\in\mathbb{R}$ denote its reward and let
$\pi_j^R:=\Pr(j\mid R)$ denote the conditional probability of selecting $j$
given $R$. Let
$\pi^L:=(\pi_i^L)_{i\in\mathcal{A}_L}\in\Delta_{\mathcal{A}_L}$ and
$\pi^R:=(\pi_j^R)_{j\in\mathcal{A}_R}\in\Delta_{\mathcal{A}_R}$ denote the
conditional action distributions on the two branches. The probabilities
$\xi$, $\pi^L$, and $\pi^R$ are parameterized by
\begin{equation}
  \xi=\sigma(x),
  \qquad
  \pi_i^L
  =
  \frac{e^{z_i}}{\sum_{k\in\mathcal{A}_L}e^{z_k}},
  \qquad
  \pi_j^R
  =
  \frac{e^{w_j}}{\sum_{k\in\mathcal{A}_R}e^{w_k}},
  \label{eq:multi-action-parameterization}
\end{equation}
where $x\in\mathbb{R}$,
$z\in\mathbb{R}^{\mathcal{A}_L}$, and
$w\in\mathbb{R}^{\mathcal{A}_R}$.
\end{definition}

The conditional expected rewards of the two branches are
\begin{equation}
  L(\pi^L)
  :=
  \sum_{i\in\mathcal{A}_L}\pi_i^L\ell_i,
  \qquad
  R(\pi^R)
  :=
  \sum_{j\in\mathcal{A}_R}\pi_j^R m_j.
  \label{eq:multi-action-branch-values}
\end{equation}
The total expected return is
\begin{equation}
  V(\xi,\pi^L,\pi^R)
  :=
  \xi L(\pi^L)+(1-\xi)R(\pi^R).
  \label{eq:multi-action-expected-return}
\end{equation}
Using the parameterization in~\eqref{eq:multi-action-parameterization}, define
\begin{equation}
  \widetilde V(x,z,w)
  :=
  V\bigl(\sigma(x),\pi^L(z),\pi^R(w)\bigr).
  \label{eq:multi-action-logit-objective}
\end{equation}
Let $\eta_{\mathrm{pg}}>0$, $x_0\in\mathbb{R}$,
$z_0\in\mathbb{R}^{\mathcal{A}_L}$, and
$w_0\in\mathbb{R}^{\mathcal{A}_R}$.
The continuous-time gradient flow starts from $(x_0,z_0,w_0)$ and satisfies
\begin{equation}
  \begin{alignedat}{2}
    \dot x
    &=
    \eta_{\mathrm{pg}}
    \frac{\partial\widetilde V}{\partial x}(x,z,w),
    &\qquad x(0)&=x_0,\\
    \dot z
    &=
    \eta_{\mathrm{pg}}
    \nabla_z\widetilde V(x,z,w),
    &\qquad z(0)&=z_0,\\
    \dot w
    &=
    \eta_{\mathrm{pg}}
    \nabla_w\widetilde V(x,z,w),
    &\qquad w(0)&=w_0.
  \end{alignedat}
  \label{eq:multi-action-gradient-flow-definition}
\end{equation}
The corresponding probability trajectories are
$\xi(t):=\sigma(x(t))$, $\pi^L(t):=\pi^L(z(t))$, and
$\pi^R(t):=\pi^R(w(t))$. We write $\xi_0:=\xi(0)$ and
$L(t):=L(\pi^L(t))$, $R(t):=R(\pi^R(t))$.

The total conditional probability of the good actions is
\begin{equation}
  Q(t)
  :=
  \sum_{i\in\mathcal{G}}\pi_i^L(t).
  \label{eq:good-action-probability}
\end{equation}
Whenever $0<Q(t)<1$, define the conditional distributions within
$\mathcal{G}$ and $\mathcal{B}$ by
\begin{equation}
  g_i(t)
  :=
  \frac{\pi_i^L(t)}{Q(t)},
  \quad i\in\mathcal{G},
  \qquad
  b_i(t)
  :=
  \frac{\pi_i^L(t)}{1-Q(t)},
  \quad i\in\mathcal{B},
  \label{eq:conditional-good-and-bad-probabilities}
\end{equation}
and let
\begin{equation}
  G_v(t)
  :=
  \sum_{i\in\mathcal{G}}g_i(t)\ell_i,
  \qquad
  B(t)
  :=
  \sum_{i\in\mathcal{B}}b_i(t)\ell_i.
  \label{eq:conditional-good-and-bad-values}
\end{equation}
Then
\begin{equation}
  L(t)
  =
  B(t)+Q(t)\bigl(G_v(t)-B(t)\bigr).
  \label{eq:multi-action-left-decomposition}
\end{equation}
Finally, define the range of the rewards in the left branch by
\begin{equation}
  D_L
  :=
  \max_{i\in\mathcal{A}_L}\ell_i
  -
  \min_{i\in\mathcal{A}_L}\ell_i.
  \label{eq:left-reward-range}
\end{equation}

The following conditions impose an ordering on the rewards in the left branch
and the initial probabilities of the bad actions.

\begin{assumption}[Rewards and initialization]
\label{ass:multi-action-rewards-and-initialization}
The following conditions hold.
\begin{enumerate}
  \item The rewards in the left branch are not all equal, and the good rewards
  dominate the bad rewards:
  \begin{equation}
    D_L>0,
    \qquad
    \min_{i\in\mathcal{G}}\ell_i
    \ge
    \max_{j\in\mathcal{B}}\ell_j.
    \label{eq:good-reward-dominance}
  \end{equation}

  \item For any $i,j\in\mathcal{B}$ with $\ell_i<\ell_j$, the initial conditional
  probabilities of the bad actions satisfy
  \begin{equation}
    b_i(0)\le b_j(0).
    \label{eq:bad-initial-probability-ordering}
  \end{equation}
\end{enumerate}
\end{assumption}

For a target probability level $\bar Q>Q(0)$, we consider the first time at
which the total probability of the good actions reaches $\bar Q$. The main
result gives an exponential lower bound on this time when the right branch
remains more favorable than the bad actions in the left branch.

\begin{theorem}[Hitting time for the multi-action dynamics]
\label{thm:multi-action-hitting-time}
Suppose that Assumption~\ref{ass:multi-action-rewards-and-initialization}
holds. Let $Q_0:=Q(0)$ and $\mu>0$, and let $\bar Q$ satisfy
\begin{equation}
  0<Q_0<\bar Q<\min\left\{1,\frac{\mu}{D_L}\right\}.
  \label{eq:multi-action-target-level}
\end{equation}
Define
\begin{equation}
  \tau_\star
  :=
  \inf\{t\ge0:Q(t)\ge\bar Q\},
  \qquad
  \lambda
  :=
  \mu-D_L\bar Q>0,
  \qquad
  c_\lambda
  :=
  \lambda(1-\xi_0)^2.
  \label{eq:multi-action-hitting-time-and-margin}
\end{equation}
Assume that
\begin{equation}
  R(t)-B(t)\ge\mu,
  \qquad
  \text{for every }t\in[0,\tau_\star).
  \label{eq:multi-action-separation}
\end{equation}
Then
\begin{equation}
  \tau_\star
  \ge
  \frac{1}{\eta_{\mathrm{pg}}c_\lambda\xi_0}
  \left[
    \exp\left\{
      \frac{c_\lambda}{2D_L}
      \left(
        \frac{1}{Q_0}-\frac{1}{\bar Q}
      \right)
    \right\}
    -1
  \right].
  \label{eq:multi-action-hitting-time-lower-bound}
\end{equation}
Moreover, consider a sequence of trajectories whose initial good action
probabilities $(Q_0^{(n)})_{n\ge1}$ satisfy $Q_0^{(n)}\downarrow0$. Suppose
that every trajectory in the sequence satisfies
condition~\eqref{eq:multi-action-separation}. Denote the corresponding
hitting times by $(\tau_\star^{(n)})_{n\ge1}$. Then
\begin{equation}
  \liminf_{n\to\infty}
  Q_0^{(n)}\log\tau_\star^{(n)}
  \ge
  \frac{\lambda(1-\xi_0)^2}{2D_L}
  >0.
  \label{eq:multi-action-hitting-time-asymptotics}
\end{equation}
Consequently, along this sequence,
$\tau_\star^{(n)}\ge
\exp\bigl(\Omega(1/Q_0^{(n)})\bigr)$ as $n\to\infty$.
\end{theorem}

\begin{remark}[Relation to the binary model]
The binary model in Section~\ref{sec:binary-model} is recovered from the
multi-action model as the special case
\begin{equation*}
  \mathcal{G}=\{a^\star\},
  \qquad
  \mathcal{B}=\{b\},
  \qquad
  \mathcal{A}_R=\{a^R\},
\end{equation*}
with
$\ell_{a^\star}=r_1$, $\ell_b=r_2$, and $m_{a^R}=r_3$.
Under this identification,
\begin{equation*}
  Q(t)=q(t),
  \qquad
  G_v(t)=r_1,
  \qquad
  B(t)=r_2,
  \qquad
  R(t)=r_3,
  \qquad
  D_L=r_1-r_2.
\end{equation*}
Thus, the reward condition~\eqref{eq:good-reward-dominance} reduces to
$r_1>r_2$, while the persistent dominance
condition~\eqref{eq:multi-action-separation} reduces to
$r_3-r_2\ge\mu$. The binary ordering $r_1>r_3>r_2$ additionally places the
single right-branch continuation between the good and bad continuations in
terms of reward. In the binary model, the tipping probability is $Q^\star=(r_3-r_2)/(r_1-r_2)$. In the multi-action model, $\mu$ is a lower bound on $R(t)-B(t)$, whereas
$D_L$ is an upper bound on $G_v(t)-B(t)$. Consequently,
$\mu/D_L$ plays the role of a conservative tipping probability, and the
restriction $\bar Q<\mu/D_L$ in~\eqref{eq:multi-action-target-level}
ensures that the right branch remains preferable before the hit. Under the
exact binary specialization, taking $\mu=r_3-r_2$ gives
$\mu/D_L=Q^\star$. Theorem~\ref{thm:multi-action-hitting-time} therefore
extends the same mechanism as the binary analysis: while the
good-continuation probability is small, the right branch is favored,
$\xi$ decreases, and the growth of $Q$ is suppressed. This yields the
analogous PG lower bound
$\tau_\star\ge\exp\bigl(\Omega(1/Q_0)\bigr)$ as $Q_0\downarrow0$.
\end{remark}

The result follows from the gradient identities and two estimates for the
evolution of $Q$. We state these ingredients next.

\subsubsection{Analysis of the multi-action dynamics}
\label{sec:multi-action-analysis}

\begin{proposition}[Gradient flow for the multi-action model]
\label{prop:multi-action-gradient-flow}
The logit dynamics in~\eqref{eq:multi-action-gradient-flow-definition} are
\begin{align}
  \dot x
  &=
  \eta_{\mathrm{pg}}\xi(1-\xi)(L-R),
  \label{eq:multi-action-root-logit-dynamics}\\
  \dot z_i
  &=
  \eta_{\mathrm{pg}}\xi\pi_i^L(\ell_i-L),
  \qquad i\in\mathcal{A}_L,
  \label{eq:multi-action-left-logit-dynamics}\\
  \dot w_j
  &=
  \eta_{\mathrm{pg}}(1-\xi)\pi_j^R(m_j-R),
  \qquad j\in\mathcal{A}_R.
  \label{eq:multi-action-right-logit-dynamics}
\end{align}
The induced probability dynamics are
\begin{align}
  \dot\xi
  &=
  \eta_{\mathrm{pg}}\xi^2(1-\xi)^2(L-R),
  \label{eq:multi-action-root-probability-dynamics}\\
  \dot\pi_i^L
  &=
  \eta_{\mathrm{pg}}\xi\pi_i^L
  \left[
    \pi_i^L(\ell_i-L)
    -
    \sum_{k\in\mathcal{A}_L}(\pi_k^L)^2(\ell_k-L)
  \right],
  \qquad i\in\mathcal{A}_L,
  \label{eq:multi-action-left-probability-dynamics}\\
  \dot\pi_j^R
  &=
  \eta_{\mathrm{pg}}(1-\xi)\pi_j^R
  \left[
    \pi_j^R(m_j-R)
    -
    \sum_{k\in\mathcal{A}_R}(\pi_k^R)^2(m_k-R)
  \right],
  \qquad j\in\mathcal{A}_R.
  \label{eq:multi-action-right-probability-dynamics}
\end{align}
For every finite initial logit vector
$(x_0,z_0,w_0)\in
\mathbb{R}\times\mathbb{R}^{\mathcal{A}_L}\times
\mathbb{R}^{\mathcal{A}_R}$, the system
\eqref{eq:multi-action-root-logit-dynamics},
\eqref{eq:multi-action-left-logit-dynamics}, and
\eqref{eq:multi-action-right-logit-dynamics} has a unique global solution.
Moreover,
\begin{equation}
  \xi(t)\in(0,1),
  \qquad
  \pi_i^L(t)>0,
  \qquad
  \pi_j^R(t)>0
  \label{eq:multi-action-interiority}
\end{equation}
for every $t\ge0$, $i\in\mathcal{A}_L$, and $j\in\mathcal{A}_R$.
\end{proposition}

\begin{proof}
Differentiating~\eqref{eq:multi-action-expected-return} with respect to its
three probability arguments gives
\begin{equation}
  \frac{\partial V}{\partial\xi}=L-R,
  \qquad
  \frac{\partial V}{\partial\pi_k^L}=\xi\ell_k,
  \qquad
  \frac{\partial V}{\partial\pi_k^R}=(1-\xi)m_k.
  \label{eq:multi-action-probability-derivatives}
\end{equation}
The logistic derivative in~\eqref{eq:logistic-derivative} therefore yields
\begin{equation}
  \frac{\partial\widetilde V}{\partial x}
  =\xi(1-\xi)(L-R),
\end{equation}
which proves~\eqref{eq:multi-action-root-logit-dynamics}. For each
$i\in\mathcal{A}_L$, the softmax derivative in
\eqref{eq:softmax-derivative} gives
\begin{align}
  \frac{\partial\widetilde V}{\partial z_i}
  &=
  \xi\sum_{k\in\mathcal{A}_L}
  \ell_k\pi_k^L
  \bigl(\ind\{k=i\}-\pi_i^L\bigr)\\
  &=\xi\pi_i^L(\ell_i-L).
\end{align}
The same calculation on the right branch gives
$\partial\widetilde V/\partial w_j=(1-\xi)\pi_j^R(m_j-R)$.
Substitution into~\eqref{eq:multi-action-gradient-flow-definition} proves
\eqref{eq:multi-action-left-logit-dynamics} and
\eqref{eq:multi-action-right-logit-dynamics}.

Applying~\eqref{eq:logistic-derivative} to the root logit gives
\eqref{eq:multi-action-root-probability-dynamics}. For each
$i\in\mathcal{A}_L$, equation~\eqref{eq:softmax-trajectory} gives
\begin{align}
  \dot\pi_i^L
  &=
  \pi_i^L
  \left(
  \dot z_i-
  \sum_{k\in\mathcal{A}_L}\pi_k^L\dot z_k
  \right)\\
  &=
  \eta_{\mathrm{pg}}\xi\pi_i^L
  \left[
  \pi_i^L(\ell_i-L)
  -
  \sum_{k\in\mathcal{A}_L}(\pi_k^L)^2(\ell_k-L)
  \right],
\end{align}
which is~\eqref{eq:multi-action-left-probability-dynamics}. The calculation
for the right branch is identical and proves
\eqref{eq:multi-action-right-probability-dynamics}.

The logit vector field is smooth, and each coordinate is bounded by a
constant depending only on $\eta_{\mathrm{pg}}$ and the finite reward sets.
No logit can therefore diverge in finite time, and the standard continuation
theorem for ordinary differential equations gives a unique global solution.
At every finite time, the softmax of a finite logit vector has strictly
positive components, which proves~\eqref{eq:multi-action-interiority}.
\end{proof}

In particular, $Q(t)\in(0,1)$ at every finite time, so the quantities in
\eqref{eq:conditional-good-and-bad-probabilities} and
\eqref{eq:conditional-good-and-bad-values} are well defined along the flow.

The initialization ordering in
Assumption~\ref{ass:multi-action-rewards-and-initialization} is preserved by
the gradient flow.

\begin{lemma}[Ordering of the bad actions]
\label{lem:bad-action-ordering}
Under Assumption~\ref{ass:multi-action-rewards-and-initialization}, for every
pair $i,j\in\mathcal{B}$ satisfying $\ell_i<\ell_j$, the conditional probabilities
satisfy
\begin{equation}
  b_i(t)\le b_j(t)
  \qquad
  \text{for every }t\ge0.
  \label{eq:bad-probability-ordering}
\end{equation}
Consequently,
\begin{equation}
  C_B(t)
  :=
  \sum_{i\in\mathcal{B}}b_i(t)^2\bigl(\ell_i-B(t)\bigr)
  \ge0,
  \qquad t\ge0.
  \label{eq:nonnegative-bad-covariance}
\end{equation}
\end{lemma}

\begin{proof}
For $i,j\in\mathcal{B}$, define
$h_{ij}(t):=\log(\pi_j^L(t)/\pi_i^L(t))$. From
\eqref{eq:multi-action-left-probability-dynamics},
\begin{equation}
  \dot h_{ij}(t)
  =
  \eta_{\mathrm{pg}}\xi(t)
  \left[
  \pi_j^L(t)(\ell_j-L(t))
  -\pi_i^L(t)(\ell_i-L(t))
  \right].
\end{equation}
Consider any $i,j\in\mathcal{B}$ with $\ell_i<\ell_j$. The initial ordering
in~\eqref{eq:bad-initial-probability-ordering} is equivalent to
$\pi_i^L(0)\le\pi_j^L(0)$. At a boundary point where
$\pi_i^L=\pi_j^L$, the preceding derivative becomes
\begin{equation}
  \dot h_{ij}
  =
  \eta_{\mathrm{pg}}\xi\pi_i^L(\ell_j-\ell_i)>0.
\end{equation}
Thus the vector field points strictly toward the region
$\pi_i^L\le\pi_j^L$ at its boundary, and the ordering cannot be reversed.
Since $b_i=\pi_i^L/(1-Q)$ for every $i\in\mathcal{B}$,
\eqref{eq:bad-probability-ordering} follows.

Finally, the identity
\begin{equation}
  C_B
  =
  \frac{1}{2}
  \sum_{i,j\in\mathcal{B}}
  b_i b_j(b_i-b_j)(\ell_i-\ell_j)
\end{equation}
follows by expansion. Each summand is nonnegative by
\eqref{eq:bad-probability-ordering}, which proves
\eqref{eq:nonnegative-bad-covariance}.
\end{proof}

This ordering yields the required upper bound on the growth of $Q$.

\begin{lemma}[Growth of the good action probability]
\label{lem:good-action-probability-growth}
Under Assumption~\ref{ass:multi-action-rewards-and-initialization},
\begin{equation}
  \dot Q(t)
  \le
  2\eta_{\mathrm{pg}}D_L\xi(t)Q(t)^2,
  \qquad t\ge0.
  \label{eq:quadratic-good-action-growth}
\end{equation}
\end{lemma}

\begin{proof}
Define
\begin{equation}
  A_G
  :=
  \sum_{i\in\mathcal{G}}(\pi_i^L)^2(\ell_i-L),
  \qquad
  A_B
  :=
  \sum_{i\in\mathcal{B}}(\pi_i^L)^2(\ell_i-L).
\end{equation}
Summing~\eqref{eq:multi-action-left-probability-dynamics} over
$i\in\mathcal{G}$ gives
\begin{equation}
  \dot Q
  =
  \eta_{\mathrm{pg}}\xi
  \bigl[A_G-Q(A_G+A_B)\bigr]
  =
  \eta_{\mathrm{pg}}\xi
  \bigl[(1-Q)A_G-QA_B\bigr].
  \label{eq:multi-action-good-mass-decomposition}
\end{equation}
Since $|\ell_i-L|\le D_L$ and
$\sum_{i\in\mathcal{G}}(\pi_i^L)^2\le Q^2$,
\begin{equation}
  A_G\le D_LQ^2.
  \label{eq:multi-action-good-sum-bound}
\end{equation}
For $i\in\mathcal{B}$, write $\pi_i^L=(1-Q)b_i$. By
\eqref{eq:multi-action-left-decomposition},
\begin{align}
  A_B
  &=(1-Q)^2
  \sum_{i\in\mathcal{B}}b_i^2
  \left[
  (\ell_i-B)-Q(G_v-B)
  \right]\\
  &=(1-Q)^2
  \left[
  C_B
  -Q(G_v-B)\sum_{i\in\mathcal{B}}b_i^2
  \right]\\
  &\ge-D_LQ.
  \label{eq:multi-action-bad-sum-bound}
\end{align}
Here we used Lemma~\ref{lem:bad-action-ordering}, the reward dominance in
\eqref{eq:good-reward-dominance}, and
$0\le G_v-B\le D_L$. Substitution of
\eqref{eq:multi-action-good-sum-bound} and
\eqref{eq:multi-action-bad-sum-bound} into
\eqref{eq:multi-action-good-mass-decomposition} yields
\begin{equation}
  \dot Q
  \le
  \eta_{\mathrm{pg}}D_L\xi
  \bigl[(1-Q)Q^2+Q^2\bigr]
  \le
  2\eta_{\mathrm{pg}}D_L\xi Q^2,
\end{equation}
as claimed.
\end{proof}

We are now ready to prove Theorem~\ref{thm:multi-action-hitting-time}.

\begin{proof}[Proof of Theorem~\ref{thm:multi-action-hitting-time}]
If $\tau_\star=+\infty$, the bound in
\eqref{eq:multi-action-hitting-time-lower-bound} is immediate. Suppose
therefore that $\tau_\star<+\infty$. For every $t\in[0,\tau_\star)$,
equations~\eqref{eq:multi-action-left-decomposition} and
\eqref{eq:multi-action-separation} give
\begin{equation}
  R(t)-L(t)
  =R(t)-B(t)-Q(t)\bigl(G_v(t)-B(t)\bigr)
  \ge
  \mu-D_L\bar Q
  =\lambda.
\end{equation}
It follows from~\eqref{eq:multi-action-root-probability-dynamics} that
\begin{equation}
  \dot\xi
  \le
  -\eta_{\mathrm{pg}}\lambda\xi^2(1-\xi)^2.
\end{equation}
In particular, $\xi(t)\le\xi_0$ before the hitting time. Hence
\begin{equation}
  \dot\xi
  \le
  -\eta_{\mathrm{pg}}c_\lambda\xi^2,
  \qquad
  \xi(t)
  \le
  \frac{\xi_0}
  {1+\eta_{\mathrm{pg}}c_\lambda\xi_0t}.
  \label{eq:multi-action-root-decay}
\end{equation}
Consequently, for every $t<\tau_\star$,
\begin{equation}
  \eta_{\mathrm{pg}}\int_0^t\xi(s)\,ds
  \le
  \frac{1}{c_\lambda}
  \log
  \bigl(1+\eta_{\mathrm{pg}}c_\lambda\xi_0t\bigr).
  \label{eq:multi-action-root-time-upper-bound}
\end{equation}

Lemma~\ref{lem:good-action-probability-growth} gives
\begin{equation}
  \frac{d}{dt}\frac{1}{Q(t)}
  =-\frac{\dot Q(t)}{Q(t)^2}
  \ge-2\eta_{\mathrm{pg}}D_L\xi(t).
\end{equation}
The trajectory is continuous, so the definition of the first hitting time
implies $Q(\tau_\star)=\bar Q$. Integration up to $\tau_\star$ yields
\begin{equation}
  \eta_{\mathrm{pg}}
  \int_0^{\tau_\star}\xi(s)\,ds
  \ge
  \frac{1}{2D_L}
  \left(
  \frac{1}{Q_0}-\frac{1}{\bar Q}
  \right).
  \label{eq:multi-action-root-time-lower-bound}
\end{equation}
By continuity, \eqref{eq:multi-action-root-time-upper-bound} also holds at
$t=\tau_\star$. Combining it with
\eqref{eq:multi-action-root-time-lower-bound} and solving for $\tau_\star$ proves
\eqref{eq:multi-action-hitting-time-lower-bound}.

For the sequence in the statement, apply
\eqref{eq:multi-action-hitting-time-lower-bound} to the $n$th trajectory.
Set
\begin{equation}
  a_n
  :=
  \frac{c_\lambda}{2D_L}
  \left(
  \frac{1}{Q_0^{(n)}}-\frac{1}{\bar Q}
  \right).
\end{equation}
Then $a_n\to+\infty$, and
\begin{align}
  Q_0^{(n)}\log\tau_\star^{(n)}
  &\ge
  Q_0^{(n)}
  \left[
    -\log(\eta_{\mathrm{pg}}c_\lambda\xi_0)
    +\log(e^{a_n}-1)
  \right]
  \\
  &=
  Q_0^{(n)}
  \left[
    -\log(\eta_{\mathrm{pg}}c_\lambda\xi_0)
    +a_n
    +\log(1-e^{-a_n})
  \right]
  \\
  &=
  Q_0^{(n)}a_n+o(1)
  \\
  &=
  \frac{c_\lambda}{2D_L}
  \left(
    1-\frac{Q_0^{(n)}}{\bar Q}
  \right)
  +o(1).
\end{align}
Taking the lower limit and using
$c_\lambda=\lambda(1-\xi_0)^2$ proves
\eqref{eq:multi-action-hitting-time-asymptotics} and its stated
consequence.
\end{proof}

Persistent branch value dominance as stated
in~\eqref{eq:multi-action-separation} follows from a condition involving only
the initial value of the right branch and the rewards of the actions in
$\mathcal{B}$.

\begin{corollary}[Sufficient condition for persistent branch value dominance]
\label{cor:multi-action-separation}
Let
\begin{equation}
  M_B
  :=
  \max_{i\in\mathcal{B}}\ell_i.
  \label{eq:largest-bad-reward}
\end{equation}
Along the gradient flow,
\begin{equation}
  \dot R(t)
  =
  \eta_{\mathrm{pg}}(1-\xi(t))
  \sum_{j\in\mathcal{A}_R}
  \pi_j^R(t)^2\bigl(m_j-R(t)\bigr)^2
  \ge0.
  \label{eq:right-branch-value-monotonicity}
\end{equation}
Hence, if
\begin{equation}
  R(0)\ge M_B+\mu,
  \label{eq:initial-separation-condition}
\end{equation}
then $R(t)-B(t)\ge\mu$ for every $t\ge0$, and
Theorem~\ref{thm:multi-action-hitting-time} applies whenever its remaining
conditions hold. In particular, condition~\eqref{eq:initial-separation-condition}
is satisfied if
\begin{equation}
  \min_{j\in\mathcal{A}_R}m_j
  \ge
  M_B+\mu.
  \label{eq:right-reward-separation-condition}
\end{equation}
\end{corollary}

\begin{proof}
Substituting~\eqref{eq:multi-action-right-probability-dynamics} into
$\dot R=\sum_{j\in\mathcal{A}_R}m_j\dot\pi_j^R$ gives
\begin{align}
  \dot R
  &=
  \eta_{\mathrm{pg}}(1-\xi)
  \left[
  \sum_{j\in\mathcal{A}_R}
  m_j(\pi_j^R)^2(m_j-R)
  -R\sum_{j\in\mathcal{A}_R}
  (\pi_j^R)^2(m_j-R)
  \right]\\
  &=
  \eta_{\mathrm{pg}}(1-\xi)
  \sum_{j\in\mathcal{A}_R}
  (\pi_j^R)^2(m_j-R)^2
  \ge0,
\end{align}
which proves~\eqref{eq:right-branch-value-monotonicity}. Since $B(t)$ is a
convex combination of the bad rewards, $B(t)\le M_B$. Therefore,
\eqref{eq:initial-separation-condition} implies
$R(t)-B(t)\ge\mu$ for every $t\ge0$. Finally,
\eqref{eq:right-reward-separation-condition} implies
$R(0)\ge M_B+\mu$, because $R(0)$ is a convex combination of the
rewards in the right branch.
\end{proof}

\subsection{Static Sufficient Conditions for Persistent Branch Value
Dominance~\eqref{eq:multi-action-separation}}
\label{sec:persistent-dominance-static-conditions}

\subsubsection{Main result}
\label{sec:persistent-dominance-main-result}

The trajectory premise~\eqref{eq:multi-action-separation} is central to
Theorem~\ref{thm:multi-action-hitting-time}: it requires
$R(t)-B(t)\ge\mu$ at every time before $Q(t)$ reaches $\bar Q$. This is a
strong premise because it refers to the unknown trajectory of the gradient
flow over the entire interval $[0,\tau_\star)$. The purpose of this section is to
derive static sufficient conditions for~\eqref{eq:multi-action-separation}.
Unlike the trajectory premise, the new conditions are determined by the
rewards, the initial conditional distributions, and an auxiliary ODE
initialized at time zero. They can therefore be verified without knowing that
trajectory.

Throughout this subsection, we consider the multi-action model of
Section~\ref{sec:multi-action-model} and suppose that
Assumption~\ref{ass:multi-action-rewards-and-initialization} holds.

\begin{assumption}[Relation between the branch rewards]
\label{ass:branch-reward-relation}
The sets $\mathcal{B}$ and $\mathcal{A}_R$ have the same cardinality $d$.
After relabeling both sets by $[d]$, the rewards of the actions in
$\mathcal{B}$ satisfy
\begin{equation}
  \ell_1\le\ell_2\le\cdots\le\ell_d,
  \label{eq:ordered-left-rewards}
\end{equation}
and there exist $a>0$, $c\in\mathbb{R}$, and
$e=(e_i)_{i=1}^d\in\mathbb{R}^d$ such that
\begin{equation}
  m_i=a\ell_i+c+e_i,
  \qquad i\in[d].
  \label{eq:affine-reward-relation}
\end{equation}
\end{assumption}

We introduce the quantities needed to state the result. Under the common
indexing in Assumption~\ref{ass:branch-reward-relation}, recall from
Section~\ref{sec:multi-action-model} that
$b(t):=(b_i(t))_{i\in[d]}$ and
$\pi^R(t):=(\pi_i^R(t))_{i\in[d]}$ are the conditional action distributions
on $\mathcal{B}$ and $\mathcal{A}_R$, respectively. Let
$u_+:=\max\{u,0\}$ and define
\begin{equation}
  \begin{aligned}
    M_B
    &:=
    \max_{i\in\mathcal{B}}\ell_i
    =\ell_d,
    &\qquad
    B_0
    &:=
    B(0)
    =
    \sum_{i\in\mathcal{B}}b_i(0)\ell_i,\\
    D_B
    &:=
    \max_{i\in\mathcal{B}}\ell_i
    -
    \min_{i\in\mathcal{B}}\ell_i
    =M_B-\ell_1.
  \end{aligned}
  \label{eq:branch-relation-basic-constants}
\end{equation}
Thus, $D_B$ is the reward range over $\mathcal{B}$. Define further
\begin{align}
  \varepsilon_{\mathrm{init}}
  &:=\lVert\pi^R(0)-b(0)\rVert_1,
  &
  \varepsilon_-
  &:=\max_{i\in[d]}(-e_i)_+,
  &
  \varepsilon_{\mathrm{osc}}
  &:=\max_{i\in[d]}e_i-\min_{i\in[d]}e_i.
  \label{eq:branch-relation-error-constants}
\end{align}
The minimum reward difference associated with the affine part of
\eqref{eq:affine-reward-relation} is
\begin{equation}
  \Gamma_{\mathrm{aff}}
  :=
  \min_{y\in[B_0,M_B]}\bigl\{(a-1)y+c\bigr\}.
  \label{eq:affine-reward-margin}
\end{equation}

For $r=(r_i)_{i=1}^d\in\mathbb{R}^d$ and $p\in\Delta_{[d]}$, let
\begin{equation}
  \overline r(p)
  :=
  \sum_{i=1}^d p_i r_i,
  \qquad
  f_i^r(p)
  :=
  p_i
  \left[
    p_i\bigl(r_i-\overline r(p)\bigr)
    -
    \sum_{k=1}^d p_k^2\bigl(r_k-\overline r(p)\bigr)
  \right].
  \label{eq:auxiliary-vector-field}
\end{equation}
Write $\ell:=(\ell_i)_{i=1}^d$, and let $\overline b$ solve
\begin{equation}
  \frac{d\overline b}{du}
  =
  f^\ell(\overline b),
  \qquad
  \overline b(0)=b(0).
  \label{eq:auxiliary-b-flow}
\end{equation}
Its expected reward is denoted by
\begin{equation}
  \overline B(u)
  :=
  \sum_{i=1}^d\overline b_i(u)\ell_i.
  \label{eq:auxiliary-b-value}
\end{equation}

Set $L_B:=6D_B$. For $u,z\ge0$ and $\bar Q\in(0,1)$, define
\begin{align}
  d_B(u;\bar Q)
  &:=
  \begin{cases}
    \displaystyle
    \min\left\{
      2,
      \frac{2\bar QD_L}{L_B}
      \bigl(e^{L_Bu}-1\bigr)
    \right\},
    & L_B>0,\\[1.1ex]
    \min\{2,2\bar QD_Lu\},
    & L_B=0,
  \end{cases}
  \label{eq:left-distribution-error}\\
  E_B(u;\bar Q)
  &:=
  \frac{D_B}{2}d_B(u;\bar Q),
  \label{eq:left-value-error}\\
  d_R(z)
  &:=
  \begin{cases}
    \displaystyle
    \min\left\{
      2,
      e^{L_Bz}\varepsilon_{\mathrm{init}}
      +
      \frac{2\varepsilon_{\mathrm{osc}}}{aL_B}
      \bigl(e^{L_Bz}-1\bigr)
    \right\},
    & L_B>0,\\[1.1ex]
    \min\left\{
      2,
      \varepsilon_{\mathrm{init}}
      +
      \frac{2\varepsilon_{\mathrm{osc}}}{a}z
    \right\},
    & L_B=0,
  \end{cases}
  \label{eq:right-distribution-error}\\
  E_R(z)
  &:=
  \varepsilon_-
  +
  \frac{aD_B}{2}d_R(z).
  \label{eq:right-value-error}
\end{align}
These quantities depend only on the rewards, the initial conditional
distributions, and the prescribed value of $\bar Q$.

\begin{theorem}[Persistent branch value dominance]
\label{thm:persistent-dominance-from-initial-data}
Suppose that Assumptions~\ref{ass:multi-action-rewards-and-initialization}
and~\ref{ass:branch-reward-relation} hold. Let
\begin{equation}
  0<\mu<\delta<\Gamma_{\mathrm{aff}},
  \qquad
  0<\bar Q<\min\left\{1,\frac{\mu}{D_L}\right\},
  \qquad
  \lambda:=\mu-D_L\bar Q>0.
  \label{eq:dominance-margins}
\end{equation}
Let $\xi_0:=\xi(0)$, and suppose that
\begin{equation}
  a\frac{1-\xi_0}{\xi_0}\ge1.
  \label{eq:initial-clock-condition}
\end{equation}
Assume that there exists $Z\ge0$ such that
\begin{align}
  a\overline B(Z)+c-E_R(Z)
  &\ge
  M_B+\delta,
  \label{eq:large-clock-dominance}\\
  \sup_{0\le u\le Z}
  \bigl\{E_B(u;\bar Q)+E_R(u)\bigr\}
  &\le
  \Gamma_{\mathrm{aff}}-\delta.
  \label{eq:bounded-clock-errors}
\end{align}
If $Q_0:=Q(0)\in(0,\bar Q)$, then
\begin{equation}
  R(t)-B(t)\ge\mu,
  \qquad
  0\le t<\tau_\star,
  \qquad
  \tau_\star
  :=
  \inf\{t\ge0:Q(t)\ge\bar Q\}.
  \label{eq:persistent-dominance-conclusion}
\end{equation}
Consequently,
\begin{equation}
  \tau_\star
  \ge
  \frac{1}{
    \eta_{\mathrm{pg}}
    \lambda(1-\xi_0)^2\xi_0
  }
  \left[
    \exp\left\{
      \frac{\lambda(1-\xi_0)^2}{2D_L}
      \left(
        \frac{1}{Q_0}-\frac{1}{\bar Q}
      \right)
    \right\}
    -1
  \right].
  \label{eq:dominance-hitting-time-lower-bound}
\end{equation}

Moreover, suppose that the conditions above hold with common constants along
a sequence of initial points satisfying $Q_0^{(n)}\downarrow0$. If
$\tau_\star^{(n)}$ denotes the corresponding hitting time, then
\begin{equation}
  \liminf_{n\to\infty}
  Q_0^{(n)}\log\tau_\star^{(n)}
  \ge
  \frac{\lambda(1-\xi_0)^2}{2D_L}
  >0.
  \label{eq:dominance-hitting-time-asymptotics}
\end{equation}
In particular,
$\tau_\star^{(n)}\ge
\exp\bigl(\Omega(1/Q_0^{(n)})\bigr)$ as $n\to\infty$.
\end{theorem}

The proof uses two comparisons with the auxiliary flow
in~\eqref{eq:auxiliary-b-flow}. We state them below.

\subsubsection{Properties of the auxiliary flow}
\label{sec:auxiliary-flow-properties}

The vector field in~\eqref{eq:auxiliary-vector-field} is uniformly
Lipschitz continuous on the simplex.

\begin{lemma}[Lipschitz continuity of the auxiliary vector field]
\label{lem:auxiliary-vector-field-lipschitz}
For $r\in\mathbb{R}^d$, let
\begin{equation}
  D_r
  :=
  \max_{i\in[d]}r_i-\min_{i\in[d]}r_i.
  \label{eq:auxiliary-reward-range}
\end{equation}
Then
\begin{equation}
  \lVert f^r(p)-f^r(q)\rVert_1
  \le
  6D_r\lVert p-q\rVert_1,
  \qquad
  p,q\in\Delta_{[d]}.
  \label{eq:auxiliary-vector-field-lipschitz}
\end{equation}
Moreover, $\Delta_{[d]}$ is invariant under the ODE system
$p'=f^r(p)$.
\end{lemma}

\begin{proof}
Adding a common constant to all entries of $r$ leaves $f^r$ unchanged.
We may therefore assume that $0\le r_i\le D_r$ for every $i\in[d]$.
For $p\in\Delta_{[d]}$, define
\begin{equation}
  A_i(p)
  :=
  p_i^2\bigl(r_i-\overline r(p)\bigr),
  \qquad
  S(p)
  :=
  \sum_{i=1}^d A_i(p).
  \label{eq:auxiliary-field-decomposition}
\end{equation}
Then $f^r(p)=A(p)-pS(p)$. Since $p-q$ has zero coordinate sum, the
total variation bound gives
\begin{equation}
  \bigl|\overline r(p)-\overline r(q)\bigr|
  \le
  \frac{D_r}{2}\lVert p-q\rVert_1.
  \label{eq:auxiliary-mean-difference}
\end{equation}
Moreover,
$\sum_{i=1}^d|p_i^2-q_i^2|\le2\lVert p-q\rVert_1$ and
$\sum_{i=1}^d q_i^2\le1$. It follows that
\begin{align}
  \lVert A(p)-A(q)\rVert_1
  &\le
  D_r\sum_{i=1}^d|p_i^2-q_i^2|
  +
  \sum_{i=1}^d q_i^2
  \bigl|\overline r(p)-\overline r(q)\bigr|\nonumber\\
  &\le
  \frac{5D_r}{2}\lVert p-q\rVert_1.
  \label{eq:auxiliary-A-lipschitz}
\end{align}
Consequently,
\begin{equation}
  |S(p)-S(q)|
  \le
  \frac{5D_r}{2}\lVert p-q\rVert_1,
  \qquad
  |S(p)|\le D_r.
  \label{eq:auxiliary-S-bounds}
\end{equation}
Using $\lVert q\rVert_1=1$, we obtain
\begin{align}
  \lVert pS(p)-qS(q)\rVert_1
  &\le
  |S(p)|\lVert p-q\rVert_1
  +
  |S(p)-S(q)|\lVert q\rVert_1\nonumber\\
  &\le
  \frac{7D_r}{2}\lVert p-q\rVert_1.
  \label{eq:auxiliary-product-bound}
\end{align}
Combining~\eqref{eq:auxiliary-A-lipschitz}
and~\eqref{eq:auxiliary-product-bound} proves
\eqref{eq:auxiliary-vector-field-lipschitz}.

It remains to verify invariance of the simplex. From
\eqref{eq:auxiliary-vector-field},
\begin{equation}
  \sum_{i=1}^d f_i^r(p)=0,
  \qquad
  f_i^r(p)=0\quad\text{whenever }p_i=0.
  \label{eq:auxiliary-simplex-invariance}
\end{equation}
Thus the sum of the coordinates remains equal to one, and no coordinate can
leave the nonnegative orthant. Hence $\Delta_{[d]}$ is invariant.
\end{proof}

It follows that system~\eqref{eq:auxiliary-b-flow} has a unique solution
for all $u\ge0$. The next lemma describes the evolution of
$\overline B$.

\begin{lemma}[Expected reward along the auxiliary flow]
\label{lem:auxiliary-b-value}
Suppose that
Assumption~\ref{ass:multi-action-rewards-and-initialization} holds. Then the
ordering
\begin{equation}
  \ell_i<\ell_j
  \quad\Longrightarrow\quad
  \overline b_i(u)\le\overline b_j(u)
  \label{eq:auxiliary-ordering}
\end{equation}
is preserved for every $u\ge0$, and
\begin{equation}
  \overline B'(u)
  =
  \sum_{i=1}^d
  \overline b_i(u)^2
  \bigl(\ell_i-\overline B(u)\bigr)^2
  \ge0.
  \label{eq:auxiliary-value-derivative}
\end{equation}
Moreover,
\begin{equation}
  B_0\le\overline B(u)\le M_B,
  \qquad
  \overline B'(u)
  \ge
  \frac{\bigl(M_B-\overline B(u)\bigr)^2}{d^2},
  \qquad u\ge0.
  \label{eq:auxiliary-value-bounds}
\end{equation}
Consequently, $\overline B(u)\uparrow M_B$ as $u\to\infty$.
In particular, for every $\beta<M_B$, there exists a finite effective time
$u_\beta\ge0$ such that $\overline B(u)\ge\beta$ for every
$u\ge u_\beta$.
\end{lemma}

\begin{proof}
The vector field $f^\ell$ is induced by the auxiliary logit system
\begin{equation}
  \frac{d\zeta_i}{du}
  =
  \overline b_i\bigl(\ell_i-\overline B\bigr),
  \qquad i\in[d].
  \label{eq:auxiliary-logit-system}
\end{equation}
Here, $\zeta_i = \log\overline b_i$. Hence, for $\ell_i<\ell_j$,
\begin{equation}
  \frac{d}{du}
  \log\frac{\overline b_j}{\overline b_i}
  =
  \overline b_j\bigl(\ell_j-\overline B\bigr)
  -
  \overline b_i\bigl(\ell_i-\overline B\bigr).
  \label{eq:auxiliary-log-ratio}
\end{equation}
At a first crossing at which $\overline b_i=\overline b_j$, the right-hand
side of~\eqref{eq:auxiliary-log-ratio} is
$\overline b_i(\ell_j-\ell_i)>0$. Therefore the ordering cannot be
violated, which proves~\eqref{eq:auxiliary-ordering}.

Let
\begin{equation}
  S_\ell(u)
  :=
  \sum_{i=1}^d
  \overline b_i(u)^2
  \bigl(\ell_i-\overline B(u)\bigr).
  \label{eq:auxiliary-value-sum}
\end{equation}
Using~\eqref{eq:auxiliary-vector-field} and
$\sum_{i=1}^d\overline b_i\ell_i=\overline B$, we obtain
\begin{align}
  \overline B'(u)
  &=
  \sum_{i=1}^d
  \ell_i\overline b_i
  \left[
    \overline b_i\bigl(\ell_i-\overline B\bigr)-S_\ell
  \right]\nonumber\\
  &=
  \sum_{i=1}^d
  \overline b_i^2
  \bigl(\ell_i-\overline B\bigr)^2.
  \label{eq:auxiliary-value-identity-proof}
\end{align}
This proves~\eqref{eq:auxiliary-value-derivative}; in particular,
$B_0\le\overline B(u)\le M_B$.

Among the indices satisfying $\ell_i=M_B$, choose one for which
$\overline b_i(u)$ is maximal. By~\eqref{eq:auxiliary-ordering}, its
probability is at least that of every action with reward strictly below
$M_B$. It is therefore a largest coordinate of $\overline b(u)$ and is at
least $1/d$. Its contribution to
\eqref{eq:auxiliary-value-derivative} yields
\begin{equation}
  \overline B'(u)
  \ge
  \frac{\bigl(M_B-\overline B(u)\bigr)^2}{d^2}.
  \label{eq:auxiliary-value-lower-proof}
\end{equation}

Let $z(u):=M_B-\overline B(u)$. If $z(0)>0$, then, whenever $z(u)>0$,
\begin{equation}
  \frac{d}{du}\frac{1}{z(u)}
  =
  \frac{\overline B'(u)}{z(u)^2}
  \ge
  \frac{1}{d^2}.
  \label{eq:auxiliary-gap-reciprocal}
\end{equation}
Consequently,
\begin{equation}
  0\le z(u)
  \le
  \frac{z(0)}{1+uz(0)/d^2}
  \longrightarrow0.
  \label{eq:auxiliary-gap-decay}
\end{equation}
If $z(0)=0$, the same conclusion is immediate. Thus
$\overline B(u)\uparrow M_B$. The assertion concerning $u_\beta$ follows
from this convergence.
\end{proof}

\subsubsection{Perturbation estimates}
\label{sec:dominance-perturbation-estimates}

Define the two time changes
\begin{equation}
  U_B(t)
  :=
  \eta_{\mathrm{pg}}
  \int_0^t\xi(s)\bigl(1-Q(s)\bigr)\,ds,
  \qquad
  U_R(t)
  :=
  \eta_{\mathrm{pg}}
  \int_0^t\bigl(1-\xi(s)\bigr)\,ds.
  \label{eq:conditional-time-changes}
\end{equation}
The first estimate compares the conditional distribution on $\mathcal{B}$
with $\overline b$.
For convenience, recall from~\eqref{eq:left-distribution-error}
and~\eqref{eq:left-value-error} that
\begin{align*}
  d_B(u;\bar Q)
  &=
  \begin{cases}
    \displaystyle
    \min\left\{
      2,
      \frac{2\bar QD_L}{L_B}\bigl(e^{L_Bu}-1\bigr)
    \right\},
    & L_B>0,\\[1.1ex]
    \min\{2,2\bar QD_Lu\},
    & L_B=0,
  \end{cases}\\
  E_B(u;\bar Q)
  &=
  \frac{D_B}{2}d_B(u;\bar Q).
\end{align*}

\begin{lemma}[Perturbation estimate for the left branch]
\label{lem:left-branch-perturbation}
Let $T>0$ and suppose that $Q(t)\le\bar Q$ for every $t\in[0,T]$.
Then, for every $t\in[0,T]$,
\begin{equation}
  \lVert b(t)-\overline b(U_B(t))\rVert_1
  \le
  d_B(U_B(t);\bar Q),
  \qquad
  B(t)
  \le
  \overline B(U_B(t))
  +
  E_B(U_B(t);\bar Q).
  \label{eq:left-branch-perturbation}
\end{equation}
\end{lemma}

\begin{proof}
Define
\begin{equation}
  B_2
  :=
  \sum_{i\in\mathcal{B}}b_i^2,
  \qquad
  A_G
  :=
  \sum_{i\in\mathcal{G}}(\pi_i^L)^2(\ell_i-L),
  \qquad
  A_B
  :=
  \sum_{i\in\mathcal{B}}(\pi_i^L)^2(\ell_i-L).
  \label{eq:left-perturbation-auxiliary-sums}
\end{equation}
For $i\in\mathcal{B}$, the identity
$\pi_i^L=(1-Q)b_i$ and the quotient rule give
\begin{equation}
  \dot b_i
  =
  \frac{\dot\pi_i^L+b_i\dot Q}{1-Q}.
  \label{eq:left-conditional-quotient-rule}
\end{equation}
By~\eqref{eq:multi-action-left-probability-dynamics},
\begin{align}
  \frac{\dot\pi_i^L}{\eta_{\mathrm{pg}}\xi}
  &=
  (1-Q)b_i
  \left[
    (1-Q)b_i(\ell_i-L)-A_G-A_B
  \right],
  \label{eq:left-action-dynamics-rescaled}\\
  \frac{\dot Q}{\eta_{\mathrm{pg}}\xi}
  &=
  (1-Q)A_G-QA_B.
  \label{eq:good-probability-dynamics-rescaled}
\end{align}
Substituting these identities into
\eqref{eq:left-conditional-quotient-rule} and using
$dU_B/dt=\eta_{\mathrm{pg}}\xi(1-Q)$ yields
\begin{equation}
  \frac{db_i}{dU_B}
  =
  b_i^2(\ell_i-L)
  -
  \frac{b_iA_B}{(1-Q)^2}.
  \label{eq:left-flow-before-decomposition}
\end{equation}
All divisions are valid because $\xi(t)>0$ and $Q(t)<1$ at every finite
time.

Equation~\eqref{eq:multi-action-left-decomposition} gives
\begin{equation}
  \ell_i-L
  =
  (\ell_i-B)-Q(G_v-B).
  \label{eq:left-reward-decomposition-proof}
\end{equation}
Moreover, using~\eqref{eq:nonnegative-bad-covariance},
\begin{equation}
  \frac{A_B}{(1-Q)^2}
  =
  C_B-Q(G_v-B)B_2.
  \label{eq:left-A-B-decomposition}
\end{equation}
It follows from~\eqref{eq:left-flow-before-decomposition} that
\begin{equation}
  \frac{db_i}{dU_B}
  =
  f_i^\ell(b)
  -
  Q(G_v-B)b_i(b_i-B_2).
  \label{eq:left-perturbed-auxiliary-flow}
\end{equation}

The reward ordering in~\eqref{eq:good-reward-dominance} implies
$0\le G_v-B\le D_L$. Furthermore,
\begin{equation}
  \sum_{i\in\mathcal{B}}b_i|b_i-B_2|
  \le
  \sum_{i\in\mathcal{B}}b_i(b_i+B_2)
  =
  2B_2
  \le2.
  \label{eq:left-perturbation-norm-bound}
\end{equation}
Therefore, as long as $Q\le\bar Q$, the perturbation term in
\eqref{eq:left-perturbed-auxiliary-flow} has $\ell_1$ norm at most
$2\bar QD_L$. Lemma~\ref{lem:auxiliary-vector-field-lipschitz} and
Gronwall's inequality then give, with $u=U_B(t)$,
\begin{equation}
  \lVert b(t)-\overline b(u)\rVert_1
  \le
  \frac{2\bar QD_L}{L_B}\bigl(e^{L_Bu}-1\bigr)
  \label{eq:left-gronwall-bound}
\end{equation}
when $L_B>0$, and
$\lVert b(t)-\overline b(u)\rVert_1\le2\bar QD_Lu$ when $L_B=0$.
Since the $\ell_1$ distance between two points of the simplex is at most
$2$, the first inequality in~\eqref{eq:left-branch-perturbation} follows.
Finally, the total variation bound gives
\begin{equation}
  \bigl|B(t)-\overline B(u)\bigr|
  \le
  \frac{D_B}{2}
  \lVert b(t)-\overline b(u)\rVert_1,
  \label{eq:left-value-total-variation-bound}
\end{equation}
which proves the second inequality.
\end{proof}

Let $m:=(m_i)_{i=1}^d$, and let $\widetilde\pi^R$ solve
\begin{equation}
  \frac{d\widetilde\pi^R}{dz}
  =
  \frac{1}{a}f^m(\widetilde\pi^R),
  \qquad
  \widetilde\pi^R(0)=\pi^R(0).
  \label{eq:right-auxiliary-flow}
\end{equation}
Define
\begin{equation}
  \widetilde R(z)
  :=
  \sum_{i=1}^d\widetilde\pi_i^R(z)m_i.
  \label{eq:right-auxiliary-value}
\end{equation}
The second estimate compares this flow with $\overline b$.
Recall from~\eqref{eq:right-distribution-error}
and~\eqref{eq:right-value-error} that
\begin{align*}
  d_R(z)
  &=
  \begin{cases}
    \displaystyle
    \min\left\{
      2,
      e^{L_Bz}\varepsilon_{\mathrm{init}}
      +
      \frac{2\varepsilon_{\mathrm{osc}}}{aL_B}
      \bigl(e^{L_Bz}-1\bigr)
    \right\},
    & L_B>0,\\[1.1ex]
    \min\left\{
      2,
      \varepsilon_{\mathrm{init}}
      +
      \frac{2\varepsilon_{\mathrm{osc}}}{a}z
    \right\},
    & L_B=0,
  \end{cases}\\
  E_R(z)
  &=
  \varepsilon_-
  +
  \frac{aD_B}{2}d_R(z).
\end{align*}

\begin{lemma}[Perturbation estimate for the right branch]
\label{lem:right-branch-perturbation}
For every $t,z\ge0$,
\begin{equation}
  \pi^R(t)
  =
  \widetilde\pi^R(aU_R(t)),
  \qquad
  R(t)
  =
  \widetilde R(aU_R(t)),
  \label{eq:right-flow-time-change}
\end{equation}
and
\begin{equation}
  \lVert\widetilde\pi^R(z)-\overline b(z)\rVert_1
  \le
  d_R(z),
  \qquad
  \widetilde R(z)
  \ge
  a\overline B(z)+c-E_R(z).
  \label{eq:right-branch-perturbation}
\end{equation}
Moreover, $\widetilde R$ is nondecreasing on $[0,\infty)$.
\end{lemma}

\begin{proof}
The probability dynamics in
\eqref{eq:multi-action-right-probability-dynamics} can be written as
\begin{equation}
  \dot\pi^R(t)
  =
  \eta_{\mathrm{pg}}\bigl(1-\xi(t)\bigr)f^m\bigl(\pi^R(t)\bigr).
  \label{eq:right-probability-vector-field}
\end{equation}
Since
$d(aU_R)/dt=a\eta_{\mathrm{pg}}(1-\xi)$, the change of variable
$z=aU_R(t)$ transforms~\eqref{eq:right-probability-vector-field} into
the system in~\eqref{eq:right-auxiliary-flow}. Uniqueness of its solution therefore
gives
\begin{equation}
  \pi^R(t)=\widetilde\pi^R(aU_R(t)).
  \label{eq:right-time-change-proof}
\end{equation}
The corresponding identity for $R(t)$ follows from
\eqref{eq:right-auxiliary-value}.

The vector field $f^r$ is linear in $r$ and is unchanged when a common
constant is added to all entries of $r$. Hence
\eqref{eq:affine-reward-relation} implies
\begin{equation}
  \frac{1}{a}f^m
  =
  f^\ell+\frac{1}{a}f^e.
  \label{eq:affine-vector-field-decomposition}
\end{equation}
After adding a common constant to the entries of $e$, we may assume that
$0\le e_i\le\varepsilon_{\mathrm{osc}}$ for every $i\in[d]$.
The decomposition in~\eqref{eq:auxiliary-field-decomposition} then gives
\begin{equation}
  \lVert f^e(p)\rVert_1
  \le
  2\varepsilon_{\mathrm{osc}},
  \qquad p\in\Delta_{[d]}.
  \label{eq:residual-vector-field-bound}
\end{equation}
Indeed, both $\lVert A(p)\rVert_1$ and $|S(p)|$ are at most
$\varepsilon_{\mathrm{osc}}$.

We now compare system~\eqref{eq:right-auxiliary-flow} with
system~\eqref{eq:auxiliary-b-flow}. Their initial distance is
$\varepsilon_{\mathrm{init}}$. By
Lemma~\ref{lem:auxiliary-vector-field-lipschitz},
\eqref{eq:affine-vector-field-decomposition},
\eqref{eq:residual-vector-field-bound}, and Gronwall's inequality,
\begin{equation}
  \lVert\widetilde\pi^R(z)-\overline b(z)\rVert_1
  \le
  e^{L_Bz}\varepsilon_{\mathrm{init}}
  +
  \frac{2\varepsilon_{\mathrm{osc}}}{aL_B}
  \bigl(e^{L_Bz}-1\bigr)
  \label{eq:right-gronwall-bound}
\end{equation}
when $L_B>0$. If $L_B=0$, the right-hand side is replaced by
$\varepsilon_{\mathrm{init}}+2\varepsilon_{\mathrm{osc}}z/a$.
The distance between two points of the simplex is at most $2$, so the first
inequality in~\eqref{eq:right-branch-perturbation} follows.

Next, the total variation bound and the definition of
$\varepsilon_-$ give
\begin{align}
  \widetilde R(z)
  &=
  a\sum_{i=1}^d\widetilde\pi_i^R(z)\ell_i
  +c
  +
  \sum_{i=1}^d\widetilde\pi_i^R(z)e_i\nonumber\\
  &\ge
  a\overline B(z)+c
  -
  \frac{aD_B}{2}
  \lVert\widetilde\pi^R(z)-\overline b(z)\rVert_1
  -
  \varepsilon_-.
  \label{eq:right-value-comparison-proof}
\end{align}
This proves the second inequality in
\eqref{eq:right-branch-perturbation}. Finally, differentiating
\eqref{eq:right-auxiliary-value} along
system~\eqref{eq:right-auxiliary-flow} yields
\begin{equation}
  \frac{d\widetilde R}{dz}
  =
  \frac{1}{a}
  \sum_{i=1}^d
  \widetilde\pi_i^R(z)^2
  \bigl(m_i-\widetilde R(z)\bigr)^2
  \ge0.
  \label{eq:right-auxiliary-value-monotonicity}
\end{equation}
Thus $\widetilde R$ is nondecreasing.
\end{proof}

We now combine the two perturbation estimates to prove the main result.

\begin{proof}[Proof of Theorem~\ref{thm:persistent-dominance-from-initial-data}]
We first compare the time changes in~\eqref{eq:conditional-time-changes}.
Suppose that $R(t)-B(t)\ge\mu$ and $Q(t)\le\bar Q$ on an interval starting
at time zero. By~\eqref{eq:multi-action-left-decomposition},
\begin{equation}
  R(t)-L(t)
  =
  R(t)-B(t)-Q(t)\bigl(G_v(t)-B(t)\bigr)
  \ge
  \mu-D_L\bar Q
  =
  \lambda.
  \label{eq:dominance-value-comparison-proof}
\end{equation}
It follows from~\eqref{eq:multi-action-root-probability-dynamics} that
$\dot\xi(t)<0$ on this interval. Hence $\xi(t)\le\xi_0$, and
condition~\eqref{eq:initial-clock-condition} gives
\begin{equation}
  a\bigl(1-\xi(t)\bigr)
  \ge
  \xi(t).
  \label{eq:dominance-clock-integrand-comparison}
\end{equation}
After integration and using $1-Q(t)\le1$, we obtain
\begin{equation}
  aU_R(t)
  \ge
  \eta_{\mathrm{pg}}
  \int_0^t\xi(s)\,ds
  \ge
  U_B(t).
  \label{eq:dominance-time-change-comparison}
\end{equation}

We next verify the claimed inequality at time zero. Since
$\overline B(0)=B_0$ and $E_B(0;\bar Q)=0$,
Lemma~\ref{lem:right-branch-perturbation} and
condition~\eqref{eq:bounded-clock-errors} imply
\begin{align}
  R(0)-B(0)
  &\ge
  (a-1)B_0+c-E_R(0)\nonumber\\
  &\ge
  \Gamma_{\mathrm{aff}}-E_R(0)
  \ge
  \delta
  >
  \mu.
  \label{eq:dominance-initial-value-proof}
\end{align}
Suppose, to the contrary, that there exists a first time
$t^\dagger<\tau_\star$ such that
$R(t^\dagger)-B(t^\dagger)=\mu$. The preceding time change comparison and
the perturbation estimates are valid on $[0,t^\dagger]$. Set
\begin{equation}
  u:=U_B(t^\dagger).
  \label{eq:dominance-boundary-time-change}
\end{equation}

Assume first that $u\le Z$. By the monotonicity of $\widetilde R$,
\eqref{eq:right-flow-time-change}, and
\eqref{eq:dominance-time-change-comparison},
\begin{equation}
  R(t^\dagger)
  =
  \widetilde R\bigl(aU_R(t^\dagger)\bigr)
  \ge
  \widetilde R(u)
  \ge
  a\overline B(u)+c-E_R(u).
  \label{eq:dominance-first-case-right-bound}
\end{equation}
Lemma~\ref{lem:left-branch-perturbation}, the inclusion
$\overline B(u)\in[B_0,M_B]$, and
condition~\eqref{eq:bounded-clock-errors} then yield
\begin{align}
  R(t^\dagger)-B(t^\dagger)
  &\ge
  (a-1)\overline B(u)+c
  -E_R(u)-E_B(u;\bar Q)\nonumber\\
  &\ge
  \Gamma_{\mathrm{aff}}
  -E_R(u)-E_B(u;\bar Q)
  \ge
  \delta
  >
  \mu,
  \label{eq:dominance-first-case-contradiction}
\end{align}
which contradicts the definition of $t^\dagger$.

Assume now that $u\ge Z$. Then
$aU_R(t^\dagger)\ge u\ge Z$, and therefore
\begin{equation}
  R(t^\dagger)
  \ge
  \widetilde R(Z)
  \ge
  a\overline B(Z)+c-E_R(Z)
  \ge
  M_B+\delta,
  \label{eq:dominance-second-case-right-bound}
\end{equation}
where the last inequality follows from
condition~\eqref{eq:large-clock-dominance}. Since
$B(t^\dagger)\le M_B$, this case also gives
$R(t^\dagger)-B(t^\dagger)\ge\delta>\mu$, which is a contradiction.
Thus~\eqref{eq:persistent-dominance-conclusion} holds.

Applying Theorem~\ref{thm:multi-action-hitting-time} with
$c_\lambda=\lambda(1-\xi_0)^2$ proves
\eqref{eq:dominance-hitting-time-lower-bound}. Applying the asymptotic part of
the same theorem along the sequence in the statement proves
\eqref{eq:dominance-hitting-time-asymptotics} and completes the proof.
\end{proof}

\subsubsection{Consequences of an exact affine relation}
\label{sec:exact-affine-consequences}

When the residuals $e=(e_i)_{i=1}^d$
in~\eqref{eq:affine-reward-relation} vanish, the conditions of
Theorem~\ref{thm:persistent-dominance-from-initial-data} simplify as follows.

\begin{corollary}[Exact affine relation]
\label{cor:exact-affine-relation}
Suppose that $D_L>0$ and the reward
condition~\eqref{eq:good-reward-dominance} holds.
Let $b^0\in\Delta_{[d]}$ and $g^0\in\Delta_{\mathcal{G}}$ be distributions
with strictly positive coordinates, and let $\xi_0\in(0,1)$. Suppose that
\begin{equation}
  \ell_i<\ell_j
  \quad\Longrightarrow\quad
  b_i^0\le b_j^0.
  \label{eq:exact-affine-initial-ordering}
\end{equation}
For each $Q_0\in(0,1)$, consider the initial point given by
\begin{equation}
  \xi(0)=\xi_0,
  \qquad
  \pi_i^L(0)
  =
  \begin{cases}
    Q_0g_i^0,
    & i\in\mathcal{G},\\
    (1-Q_0)b_i^0,
    & i\in\mathcal{B},
  \end{cases}
  \qquad
  \pi_i^R(0)=b_i^0,
  \quad i\in[d].
  \label{eq:exact-affine-initial-points}
\end{equation}
Suppose that there exist $a>0$ and $c\in\mathbb{R}$ such that
\begin{equation}
  m_i=a\ell_i+c,
  \quad i\in[d],
  \qquad
  a\frac{1-\xi_0}{\xi_0}\ge1,
  \qquad
  \Gamma_{\mathrm{aff}}>0.
  \label{eq:exact-affine-conditions}
\end{equation}
Then, for every $0<\mu<\delta<\Gamma_{\mathrm{aff}}$, there exists
\begin{equation}
  0<\bar Q
  <
  \min\left\{1,\frac{\mu}{D_L}\right\}
  \label{eq:exact-affine-target}
\end{equation}
that is independent of $Q_0$ and for which
Theorem~\ref{thm:persistent-dominance-from-initial-data} applies whenever
$0<Q_0<\bar Q$. In particular, if
\begin{equation}
  \tau_\star(Q_0)
  :=
  \inf\{t\ge0:Q(t)\ge\bar Q\},
  \label{eq:exact-affine-hitting-time}
\end{equation}
then
\begin{equation}
  \liminf_{Q_0\downarrow0}
  Q_0\log\tau_\star(Q_0)
  \ge
  \frac{\bigl(\mu-D_L\bar Q\bigr)(1-\xi_0)^2}{2D_L}
  >0.
  \label{eq:exact-affine-hitting-time-asymptotics}
\end{equation}
\end{corollary}

\begin{proof}
The initialization in~\eqref{eq:exact-affine-initial-points} gives
$b(0)=b^0$ and $\pi^R(0)=b^0$. Together with
\eqref{eq:exact-affine-initial-ordering}, this verifies the initialization
ordering in
Assumption~\ref{ass:multi-action-rewards-and-initialization}. Moreover,
$e_i=0$ for every $i\in[d]$, and hence
\begin{equation}
  \varepsilon_-
  =
  \varepsilon_{\mathrm{osc}}
  =
  \varepsilon_{\mathrm{init}}
  =0,
  \qquad
  E_R(z)=0
  \quad\text{for every }z\ge0.
  \label{eq:exact-affine-zero-errors}
\end{equation}
Since $\delta<\Gamma_{\mathrm{aff}}$, evaluating the definition of
$\Gamma_{\mathrm{aff}}$ at $M_B$ gives
\begin{equation}
  aM_B+c>M_B+\delta.
  \label{eq:exact-affine-limit-margin}
\end{equation}
By Lemma~\ref{lem:auxiliary-b-value},
$\overline B(u)\uparrow M_B$. Since $a>0$, there exists $Z\ge0$ such that
\begin{equation}
  a\overline B(Z)+c
  \ge
  M_B+\delta.
  \label{eq:exact-affine-large-time-condition}
\end{equation}
The value of $Z$ depends on $b^0$ and the rewards, but not on $Q_0$.

For this $Z$, the definition of $E_B$ gives
\begin{equation}
  \sup_{0\le u\le Z}E_B(u;\bar Q)
  \longrightarrow0
  \qquad
  \text{as }\bar Q\downarrow0.
  \label{eq:exact-affine-error-limit}
\end{equation}
We may therefore choose $\bar Q$ such that
\begin{equation}
  0<\bar Q<\min\left\{1,\frac{\mu}{D_L}\right\},
  \qquad
  \sup_{0\le u\le Z}E_B(u;\bar Q)
  \le
  \Gamma_{\mathrm{aff}}-\delta.
  \label{eq:exact-affine-error-condition}
\end{equation}
Equations~\eqref{eq:exact-affine-zero-errors},
\eqref{eq:exact-affine-large-time-condition},
and~\eqref{eq:exact-affine-error-condition} verify the hypotheses of
Theorem~\ref{thm:persistent-dominance-from-initial-data} for every
$Q_0\in(0,\bar Q)$. Applying that theorem proves the first assertion.
Finally, taking logarithms in
\eqref{eq:dominance-hitting-time-lower-bound}, multiplying by $Q_0$, and
letting $Q_0\downarrow0$ gives
\eqref{eq:exact-affine-hitting-time-asymptotics}.
\end{proof}

For a common additive shift in the rewards, the preceding conditions have a
particularly simple form.

\begin{corollary}[Common reward shift]
\label{cor:common-reward-shift}
Under the hypotheses and initial points of
Corollary~\ref{cor:exact-affine-relation}, suppose that
\begin{equation}
  m_i=\ell_i+\Delta,
  \quad i\in[d],
  \qquad
  \Delta>0,
  \qquad
  \xi_0\le\frac12.
  \label{eq:common-reward-shift}
\end{equation}
Then $\Gamma_{\mathrm{aff}}=\Delta$, and the conclusion of
Corollary~\ref{cor:exact-affine-relation} holds for every
$0<\mu<\delta<\Delta$.
\end{corollary}

\begin{proof}
Set $a=1$ and $c=\Delta$ in
\eqref{eq:affine-reward-relation}. Then
$\Gamma_{\mathrm{aff}}=\Delta$, and
\begin{equation}
  a\frac{1-\xi_0}{\xi_0}\ge1
  \quad\Longleftrightarrow\quad
  \xi_0\le\frac12.
\end{equation}
The conclusion follows from
Corollary~\ref{cor:exact-affine-relation}.
\end{proof}

\end{document}